\documentclass[11pt,reqno,oneside,letterpaper]{amsart}
\usepackage{amsmath,amssymb,mathtools,booktabs}
\usepackage{ifpdf}
\ifpdf\usepackage{microtype}\fi
\usepackage[unicode,pdfencoding=auto,hidelinks]{hyperref}
\hypersetup{pdftitle={Uniqueness of the Moonshine Vertex Operator Algebra},
 pdfauthor={Chongying Dong, Ziyang Jiang, Naihuan Jing, Li Ren},
 pdfsubject={A proof by quartic interpolation},
 pdfkeywords={vertex operator algebra, moonshine module, Ising vector, Griess algebra, moment problem}}
\allowdisplaybreaks[1]
\numberwithin{equation}{section}
\newtheorem{theorem}{Theorem}[section]
\newtheorem{lemma}[theorem]{Lemma}
\newtheorem{prop}[theorem]{Proposition}
\newtheorem{cor}[theorem]{Corollary}
\newtheorem{criterion}[theorem]{Criterion}
\theoremstyle{definition}

\newtheorem{calculation}[theorem]{Calculation}
\theoremstyle{remark}
\newtheorem{remark}[theorem]{Remark}
\let\C\relax 
\newcommand{\C}{\mathbb C}
\newcommand{\Q}{\mathbb Q}

\newcommand{\one}{\mathbf 1}
\newcommand{\moon}{V^\natural}
\newcommand{\ii}{\mathrm i}
\newcommand{\cA}{\mathcal A}

\newcommand{\cD}{\mathcal D}

\newcommand{\cH}{\mathcal H}
\newcommand{\cI}{\mathcal I}

\newcommand{\cP}{\mathcal P}

\newcommand{\cR}{\mathcal R}
\newcommand{\cS}{\mathcal S}
\newcommand{\cT}{\mathcal T}

\newcommand{\mB}{\mathsf B}
\newcommand{\sg}{\mathfrak S}
\newcommand{\ve}{\varepsilon}
\newcommand{\ZZ}[1]{\mathsf Z_{#1}}
\newcommand{\MM}[1]{\mathsf M_{#1}}

\newcommand{\ssym}[1]{\Sigma_{#1}}
\newcommand{\et}{^{\mathsf t}}
\newcommand{\tp}{^{\top}}

\newcommand{\cyc}{\sum_{\mathrm{cyc}}}
\newcommand{\code}[1]{\texttt{\detokenize{#1}}}
\newcommand{\arxiv}[1]{\href{https://arxiv.org/abs/#1}{\texttt{arXiv:#1}}}
\DeclareMathOperator{\Sym}{Sym}
\DeclareMathOperator{\Tr}{Tr}
\DeclareMathOperator{\tr}{tr}
\DeclareMathOperator{\pr}{pr}
\DeclareMathOperator{\im}{im}
\DeclareMathOperator{\End}{End}
\DeclareMathOperator{\Hom}{Hom}
\DeclareMathOperator{\id}{id}

\DeclareMathOperator{\Spec}{Spec}
\DeclareMathOperator{\Alt}{Alt}

\newcommand{\wt}{\operatorname{wt}}
\newcommand{\Axes}{\mathcal X}
\title[Uniqueness of the Moonshine Vertex Operator Algebra]{Uniqueness of the Moonshine\\ Vertex Operator Algebra}
\author{Chongying Dong}
\address{Department of Mathematics,
University of California, Santa Cruz, CA 95064}
\email{dong@ucsc.edu}

\author{Ziyang Jiang}
\address{Department of Mathematics,
North Carolina State University, Raleigh, NC 27695}
\email{zjiang29@ncsu.edu}

\author{Naihuan Jing}
\address{Department of Mathematics,
North Carolina State University, Raleigh, NC 27695}
\email{jing@ncsu.edu}

\author{Li Ren}
\address{Department of Mathematics,
Sichuan University, Chengdu, 610064, China}
\email{RenL@scu.edu.cn}
\date{December 2026}
\makeatletter
\@ifundefined{subjclassname@2020}{\@namedef{subjclassname@2020}{2020 Mathematics Subject Classification}}{}
\makeatother
\begin{document}
\begin{abstract}
Let \(V\) be a strongly rational holomorphic vertex operator
algebra of central charge \(24\) with \(V_1=0\). We show that
\(V\) contains two mutually commuting simple Virasoro vertex operator
algebras of central charge \(1/2\). It follows by the orbifold
construction that \(V\) is isomorphic to the moonshine module
\(V^\natural\). The proof of the existence of the two Virasoro
vectors uses a restriction theorem for polynomials on \(V_2\).
The argument includes computer-assisted calculations with
contractions of the product on \(V_2\).
\end{abstract}
\maketitle
\raggedbottom

\section{Introduction}\label{sec:intro}

The moonshine module \(\moon\) was constructed by Frenkel, Lepowsky
and Meurman \cite{FLM} from the Leech lattice. It is a holomorphic
vertex operator algebra of central charge \(24\) whose weight one
subspace is zero. Dong \cite{D} showed that every irreducible ordinary
\(\moon\)-module is isomorphic to \(\moon\). Dong, Li and Mason
\cite[Corollary~3.14]{DLM1} proved that \(\moon\) is regular.
We prove the following version of the uniqueness conjecture
in~\cite{FLM}.

Throughout this paper the base field is \(\C\). Recall that a vertex
operator algebra (VOA) \(V\) is of CFT type if
\(V=\bigoplus_{n\geq 0}V_n\) and \(V_0=\C\one\). A simple,
self-contragredient, rational and \(C_2\)-cofinite vertex operator
algebra of CFT type is called strongly rational. Such a vertex operator
algebra is holomorphic if \(V\) is the only irreducible \(V\)-module
up to isomorphism.

\begin{theorem}\label{thm:main}
Let \(V\) be a strongly rational holomorphic VOA of central charge
\(24\). If \(V_1=0\), then \(V\cong\moon\) as a VOA.
\end{theorem}
The corresponding statement for a \(C_2\)-cofinite VOA with a
unique irreducible ordinary module is given in
Corollary~\ref{cor:regular} below.

Dong, Griess and Lam \cite[Theorem~1]{DGL} proved the conjecture
under the additional assumption that \(V_2\) is isomorphic to the
Griess algebra. The case in which \(V\) has a Virasoro frame was
studied in \cite{LYf}. Carpi
and Codogni \cite{CC} have studied the problem using partition functions
on moduli spaces of curves.

For a strongly rational holomorphic vertex operator algebra of central
charge \(24\) with \(V_1\ne 0\), the Lie algebra \(V_1\) plays an
important role in the construction of an inner automorphism whose
orbifold is the Leech lattice vertex operator algebra \cite{MS}.
When \(V_1=0\), how can one construct such an automorphism from
\(V_2\)? We show that \(V\) contains two Ising vectors \(e,f\)
such that \(e_jf=0\) for all \(j\geq0\). The product of their
Miyamoto involutions is the desired automorphism. The existence of
such a pair implies \(V\cong\moon\) by the characterization of
Abe, Lam and Yamada \cite[Theorem~A.1]{ALY}.
We do not assume that the Monster acts on \(V\) or that \(V\) has
a positive definite invariant real form.

We now explain the main difficulty in the proof. Set
\(P=V_2\cap\omega^\perp\), where \(\omega\) is the Virasoro vector
of \(V\). Denote by \(\Axes\) the set of Ising vectors in \(V\).
Each member of \(\Axes\) has the form \(\omega/48+p\) with \(p\in P\).
We will prove that \(\Axes\) is finite. Of course this leaves open
the possibility that there are no Ising vectors in \(V\).

Consider the linear map from \(\Sym^2P\) to \(V_4\) given by the
symmetrized \((-1)\)-product. Its kernel is large. In fact there
is a nonzero space \(Z\) of symmetric tensors of degree four
annihilated by this product on any two factors. The main assertion
we need about the Ising vectors is
\[
  f|_{\Axes}=0,\quad \deg f\le4
          \quad\Longrightarrow\quad (f_4,Z)=0. \tag{*}\label{eq:survive}
\]
Here \(f\) is a polynomial on \(P\), evaluated at the primary
parts of the Ising vectors, and \(f_4\) is its homogeneous part of
degree four. We use the invariant bilinear form to identify \(P\)
with its dual.

The reason for considering the \((-1)\)-product is the following.
For two Ising vectors \(a,b\), the possible values of \((a,b)\)
and \((a,\tau_b a)\) are known, where \(\tau_b\) is the Miyamoto
involution associated to \(b\). If \(a\) commutes with no other
Ising vector, these two numbers give a polynomial in the primary
part of \(b\) which is one at \(a\) and zero elsewhere on \(\Axes\).
By the commutator formula its term of degree four is orthogonal
to \(Z\). If this were true of every \(a\), \eqref{eq:survive}
would imply that \(Z=0\).

We give the proof of the interpolation criterion and the orbifold
argument in Section~\ref{sec:ising}. In Section~\ref{sec:reconstruction}
we reduce \eqref{eq:survive} to a problem of extending multiplication
by a coordinate. The main point is that cancellations between
multiples of the Ising equations can occur in arbitrarily high degree.
A representation of the polynomial ring will control all these
cancellations at once.

Sections~\ref{sec:trace} and~\ref{sec:diagrams} compare the vacuum
functions of \(V\) and \(\moon\) with at most six primary fields
of weight two. In Section~\ref{sec:suppose} we state the three
propositions needed for the extension. A reader interested in how
they imply the main result may proceed directly from their statements
to Sections~\ref{sec:exterior} and~\ref{sec:injectivity}.

The proofs of the three propositions occupy
Sections~\ref{sec:algebra}--\ref{sec:rigid}. We construct a linear
functional first on polynomials of degree at most eight, using
the primary part of an Ising vector in \(\moon\). To extend it one
degree further we study a tensor with one distinguished position.
The two remaining lifting equations have a common solution method
using primary vectors of weight four. In particular the last
injectivity assertion follows from a symmetry in three such vectors.

The proof uses finite calculations over \(\Q\). The contractions,
systems of equations and rank tests are specified where they are
used. Section~\ref{sec:verify} describes how to reproduce the larger
calculations from the definitions.

\section{Quartic interpolation and the orbifold}\label{sec:ising}

\subsection{The finite scheme}
Normalize the invariant symmetric bilinear form by \((\one,\one)=1\)
and write \(Y(a,z)=\sum a_m z^{-m-1}\). On \(B=V_2\) put
\(R_xy=xy=x_1y\). Since \(V_1=0\), skew symmetry and invariance give
commutativity and \((xy,z)=(x,yz)\). The identity is \(\omega/2\), and
\(B=\C\omega\perp P\), with \((\omega,\omega)=12\). For \(x,y\in P\) set
\[
 \mu(x,y)=x*y=xy-(x,y)\omega/6,\quad L_x y=x*y,\quad C(x,y,z)=(x*y,z).
\]
In particular every \(x\in P\) is primary, since
\(L(1)V_2=0\) and \(L(2)x=(\omega,x)\one=0\).
A vector \(b\in B\) is called an Ising vector if it generates a copy
of the simple Virasoro VOA \(L(1/2,0)\) with conformal vector \(b\).
In particular \(b^2=2b\) and
\(2(b,\omega)=(b^2,\omega)=2(b,b)=1/2\).
Put \(b=\omega/48+q\), \(q\in P\), and \(T_j=b_{1-j}\).
Let \(\cI\subset\C[P]\) be the ideal generated by the coordinates of
\begin{equation}\label{eq:ising}
 \begin{split}
 b^2-2b&=0,\qquad (b,b)-1/4=0,\\
 (64T_2^3+93T_3^2-108T_6-264T_4T_2)\one&=0 .
 \end{split}
\end{equation}
The quadratic
equations for the primary part of any Ising vector \(a=\omega/48+p\) are
\begin{equation}\label{eq:primary-axis}
 (p,p)=\rho=47/192,\qquad p*p=hp,\qquad h=23/12 .
\end{equation}
The last equation of \eqref{eq:ising} takes values in \(V_6\) and has
polynomial degree at most three.

\begin{lemma}\label{lem:reduced}
The closed points of \(\C[P]/\cI\) are precisely the primary parts
of the Ising vectors. This ring is a finite product of copies of
\(\C\), possibly the zero ring.
\end{lemma}

\begin{proof}
We have \(b_3b=\one/4,\ b_2b=0,\ b_1b=2b\). By skew symmetry
\(2b_0b=L(-1)b_1b\). The commutator formula now gives the
Virasoro relations for \(L^b_m=b_{m+1}\) at central charge \(1/2\).
Since \(L^b_{-1}b=L(-1)b\), the two translations agree on
the subalgebra generated by \(b\). The last equation kills the
generator of the maximal proper submodule of the vacuum module
\cite[(2.2.3)]{AvEH}. This identifies the generated subalgebra
with \(L(1/2,0)\). Conversely every Ising vector satisfies the equations.

Let \(U_k=L(1/2,k)\), \(k\in\cH=\{0,1/2,1/16\}\). The original
grading makes \(V\) an admissible module for \(U_0\), hence a sum of
the \(U_k\) by rationality \cite[Section 3.1]{LY}. In weight two the
only descendant is the level-two vector \(b\) of the vacuum copy,
since \(V_1=0\). Thus
\begin{equation}\label{eq:ising-spectrum}
 \Spec R_b\subset\{2,0,1/2,1/16\},\qquad \ker(R_b-2)=\C b .
\end{equation}
The differential \(2(R_b-\id)|_P\) of the first equation is injective.
At every closed point Nakayama's lemma therefore makes the local
maximal ideal zero. A finite type algebra over \(\C\) with this property
is reduced and zero dimensional if nonzero. The result follows.
\end{proof}

\subsection{Which pairs suffice?}
For two Ising vectors \(a,b\) let \(\tau_b\) act by \(-1\) on the
\(U_{1/16}\) summands and by \(+1\) on the rest. The Ising fusion
rules \cite{DMZ} imply that \(\tau_b\) is a VOA automorphism,
the Miyamoto involution associated with \(b\) \cite{Mi96}.
To apply fusion for a nonconformal inclusion, decompose into
copies with homogeneous tops. On each copy \(i\), \(L(0)-b_1\)
is a scalar \(d_i\). If \(F(u,z)\) is the field
from copies \(i,j\) projected to copy \(k\), subtraction of the two
grading commutators gives
\[
 zF(b_0u,z)=z\partial_z F(u,z)+(d_i+d_j-d_k)F(u,z).
\]
Consequently \(z^{d_i+d_j-d_k}F(u,z)\) has the intertwining operator
derivative property. The Jacobi identity is inherited, so fusion
applies. The sign fixes \(\omega\) since it fixes \(b\) and its
commuting complement \(\omega-b\).

Consider the commutative algebra generated by \(a/2,b/2\) in \(B\).
For either idempotent the eigenspace of eigenvalue 1 is its own
line. The other eigenvalues \(0,1/4,1/32\) correspond to tops of
the three Ising modules. The fusion rules give the Monster fusion
law. In particular the product of two zero eigenvectors has zero
axis component by invariance. All these assertions pass to the
generated algebra since the eigenspace projections are polynomials
in multiplication by the idempotent. Thus the characteristic zero
classification of two-generated primitive axial algebras of Monster
type applies \cite[Theorem 1.5 and Lemma 10.2]{FMS}.

Put \(u=1024(a,b),\ v=1024(a,\tau_b a)\). The coefficients of
\(a/2\) in the projections of \(b/2,\tau_b(a/2)\) onto its axis
line are \(u/256,v/256\). Indeed the squared length of \(a/2\)
is \(1/16\). This gives the following list, including \(a=b\).
\[
\begin{array}{c|rrrrrrrrr}
 &1A&2A&2B&3A&3C&4A&4B&5A&6A\\ \hline
 u&256&32&0&13&4&8&4&6&5\\
 v&256&256&256&13&4&0&32&6&13
\end{array}
\]
If \(u=0\), the \(2B\) multiplication gives \(ab=0\), so \(b\) is a
highest weight vector of vacuum type for \(a\). In particular
\(a_0b=0\) since \(L(-1)\) kills the top of \(U_0\). Thus \(a_j b=0\)
for \(j\geq0\). If \(v=0\) we have the same conclusion for \(a,\tau_ba\).

For fixed \(a\), the functions \(u,v\) extend to polynomials in \(q\)
of degrees at most one and two. Indeed on \(B\),
\[
 \tau_b=I+\frac{512}{7}\bigl(R_b^2-R_b/2-12b(b,-)\bigr)
\]
by interpolation. In fact \(4b(b,-)\) is the projection onto the
eigenvalue \(2\) of \(R_b\). The expression in parentheses acts by
\(0\) there, by \(0\) on the \(0,1/2\) spaces and by \(-7/256\)
on the \(1/16\) space. Taking its pairing on \(a\) uses
\((a,R_b^2a)=(ab,ab)\) and \((a,R_ba)=(a^2,b)=2(a,b)\).
Thus we may use
\begin{equation}\label{eq:v}
 v=256+\frac{524288}{7}\bigl((ab,ab)-(a,b)-12(a,b)^2\bigr).
\end{equation}

\subsection{Products of two primary vectors}
We identify \(S_r=\Sym^r P\) with the space of homogeneous
polynomials on \(P\) by \(x(q)=(x,q^{\otimes r})\). Let \(\cP_r\)
be the polynomials of degree at most \(r\). Consider the map
\[
   m:S_2\longrightarrow V_4,\qquad
   m(x\odot y)=\tfrac12(x_{-1}y+y_{-1}x).
\]
Here \(\odot\) denotes the symmetric tensor product with averaging.
Let \(W_2=\ker m\) and let \(W_r\subset S_r\) consist of the tensors
whose contractions in any \(r-2\) positions belong to \(W_2\).
We shall use \(Z=W_4\). Notice that \(W_r\) can be defined without
any information on the automorphism group of \(V\).

\begin{lemma}\label{lem:product-mode}
Let \(x,y\in P\). Then
\begin{equation}\label{eq:gram-mode}
 (x_{-1}x,y_{-1}y)
       =\tfrac73(x,y)^2+(x*y,x*y)+(x^2,y^2).
\end{equation}
In the last term the squares are taken in \(B\).
\end{lemma}
\begin{proof}
Using invariance we have to compute \(x_3 y_{-1}y\).
Since \((x_0y)_2=[x_1,y_1]-(x_1y)_1\), the commutator formula gives
\[
 x_3 y_{-1}y=2(x,y)y+2(xy)y+x(y^2)-y(xy).
\]
Pairing with \(x\) gives \(2(x,y)^2+(xy,xy)+(x^2,y^2)\).
The contribution of the Virasoro vector to \((xy,xy)\) is
\((x,y)^2/3\).
\end{proof}

\subsection{Interpolation on the Ising vectors}

By Zhu's modular invariance theorem \cite{Zhu} and the assumption
\(V_1=0\), the character of \(V\) is \(j-744\). In particular
\(\dim P=196883\) and \(\dim V_4=864299970\).
Since \(Z\) is the kernel of
\(m\otimes 1:S_4\to V_4\otimes S_2\), we already have
\begin{equation}\label{eq:dim-free}
  \dim Z\ \ge\ \binom{196886}{4}-864299970\binom{196884}{2}
       =45\,857\,247\,470\,694\,104\,535>0 .
\end{equation}
Only nonvanishing will be needed in the proof of the main theorem.

Let \(E\) be the restriction of \(\cP_4\) to \(\Axes\). For
\(v\in V_4\) write \(m_v(q)=(v,q_{-1}q)\). Let \(E_0\) be the
restriction of \(\cP_3+\sum_{v\in V_4}m_v S_2\).

\begin{criterion}[Quartic interpolation]\label{thm:interpolation}
At least \(\dim(E/E_0)\) Ising vectors have a commuting partner.
If \eqref{eq:survive} holds, then \(\dim(E/E_0)=\dim Z>0\).
\end{criterion}
\begin{proof}
Write \(a=\omega/48+p\), \(b=\omega/48+q\), and fix \(a\).
We seek an interpolating polynomial in \(u,v\) whose top term in
\(q\) pairs to zero with \(Z\). Put \(r=(p,q)\), \(w=(p*q,p*q)\),
\(c=(a,b)=1/192+r\). The identity
\[
       ab=\tfrac c6\omega+\tfrac1{24}(p+q)+p*q
\]
and the two quadratic equations give, on the points,
\[
      (ab,ab)=\tfrac13c^2+\tfrac1{288}(\rho+r)+\tfrac h6r+w .
\]
Use this polynomial in \eqref{eq:v} to represent \(v\).
Since \(1024^2=2\cdot 2^{19}\), the quadratic part of \(u^2+v\) is
\(\frac{2^{19}}7(w+\tfrac73r^2)\).
By Lemma~\ref{lem:product-mode} and \(p,q\) satisfying
\eqref{eq:primary-axis}, the term \((p^2,q^2)=h^2r+\rho^2/3\)
on the points is affine in \(q\). Thus we may choose the
representative of \(v\) so that
\begin{equation}\label{eq:good-pair}
     [u^2+v]_2=\tfrac{2^{19}}7(p_{-1}p,q_{-1}q).
\end{equation}
This is a matrix coefficient of \(m\). Hence its product with
any quadratic has degree-four term orthogonal to \(Z\).

Give \(u,v\) weights \(1,2\). We want the leading term to be a
multiple of \(u^2(u^2+v)\). The two columns with \(u=4\) suggest a
factor \(u-4\). On the columns \(3A,5A\) one has \(v=u\). These
observations lead to the polynomial
\[
 D(u,v)=(u-4)\big((u-6)(u-13)(5u-384)+(5u+334)(v-u)\big).
\]
Indeed, starting with \(5u-A,5u+B\) in the two parentheses, the
conditions at \(6A,2A\) give \(A-B=50\) and
\(494(160-A)+224(160+B)=0\). Thus \(A=384,\ B=334\).
This proves vanishing on all six off-diagonal columns other than
\(2B,4A\). On the diagonal \(D(256,256)\ne0\).

If \(a\) has no commuting partner, neither exceptional column can
occur in its row. Consequently \(D(u,v)/D(256,256)\) represents the
characteristic function of \(a\) on \(\Axes\). Its degree-four term
is a multiple of \(m_{p_{-1}p}(q)(p,q)^2\) by
\eqref{eq:good-pair}. Thus this function belongs to \(E_0\).
The characteristic functions of all such \(a\) are independent.
Since \(\dim E\le|\Axes|\), this proves the first assertion.

Consider the surjection
\[
  \cP_4\longrightarrow Z^*,\qquad f\longmapsto
                        \big(z\longmapsto(f_4,z)\big).
\]
Its kernel is exactly \(\cP_3+\sum_v m_v S_2\). Indeed the
annihilator of the kernel of \(m\otimes 1|_{S_4}\) is the image
of the transpose, namely the span of the products \(m_v S_2\).
Under \eqref{eq:survive} the surjection factors through \(E\)
and has kernel \(E_0\) there. This proves the second assertion.
\end{proof}

\begin{remark}
For existence it suffices to prove \(E_0\ne E\).
Equivalently it suffices to find one nonzero \(z\in Z\) such that
\((f_4,z)=0\) whenever \(f\in\cI\cap\cP_4\).
Indeed any nonzero functional on \(E/E_0\) pulls back to such a
functional on \(\cP_4\), and conversely.
\end{remark}

\subsection{From two Ising vectors to the Leech lattice}

The following result is due to Abe, Lam and Yamada
\cite[Theorem~A.1]{ALY}. We give a proof using the modular
transformation of the nine branching functions \(B_{kl}\).

\begin{prop}\label{prop:orb}
Suppose \(e,f\) are Ising vectors with \(e_j f=0\) for all \(j\geq0\).
Then \(V\cong\moon\).
\end{prop}
\begin{proof}
All modes of \(e\) commute with all modes of \(f\). The simple
subalgebras therefore generate their tensor product
\(U=U_0\otimes U_0\). Decompose \(V\) over \(U\) as
\[
 V=\bigoplus_{k,l\in\cH} U_k\otimes U_l\otimes C_{kl},\qquad
 B_{kl}(\tau)=\Tr_{C_{kl}}t^{L(0)-e_1-f_1-23/24},\qquad
 t=e^{2\pi\ii\tau}.
\]
The \(C_{kl}\) are simultaneous highest weight spaces. We use only
their graded dimensions. A top in \(V_m\) contributes exponent
\(m-k-l-23/24\), so convergence follows from that of the character
of \(V\).

We claim that under \(\tau\mapsto-1/\tau\) the column \(B=(B_{kl})\)
transforms by \(S_U=S_0\otimes S_0\), where \(S_0\) is the Ising
matrix. Indeed the nine module traces \(Z_U\) satisfy
\[
                  Z_V(u,\tau)=Z_U(u,\tau)\et B(\tau)
                     \qquad(u\in U).
\]
The difference conformal vector \(\omega-e-f\) has zero nonnegative
modes on \(U\), so the Zhu weights agree there. For homogeneous
insertions in the Zhu grading the modular weight factors cancel.
Since \(V\) is holomorphic, the modular representation in Zhu's
theorem \cite{Zhu} (see also \cite[Theorem~2.1]{EMS}) is
one-dimensional. Since \(c=24\), \(T\) acts trivially, and the
relation \(S^2=(ST)^3\) implies that \(S\) does as well. Thus
\(Z_U(u,\tau)\et(S_U\et B(-1/\tau)-B(\tau))=0\) for every \(u\).
To separate the nine entries, use in each factor the three insertions
\(\one,a,a_{-1}a-2a\), where \(a\) is its conformal vector.
Their zero modes on the tops have values \(1,k,k^2\), respectively.
Indeed, on the top of \(U_k\) the zero mode of \(a_{-1}a\)
is \(L^a_0{}^2+L^a_1 L^a_{-1}\), with value \(k^2+2k\).
On the tensor product of two tops only the term of shift zero
in both factors contributes. Removing the leading powers of \(t\)
therefore gives a tensor product of invertible Vandermonde matrices.
This proves the claim near the cusp and hence everywhere.

In the order \(0,1/2,1/16\), let \(D_0=\operatorname{diag}(1,1,-1)\)
and let \(J\) interchange \(0\) and \(1/2\). We have
\[
 S_0=\frac12\begin{pmatrix}1&1&\sqrt2\\
                       1&1&-\sqrt2\\ \sqrt2&-\sqrt2&0\end{pmatrix},
 \qquad S_0D_0S_0=J .
\] The trace of
\(\sigma=\tau_e\tau_f\) is
\((\chi\otimes\chi)\et(D_0\otimes D_0)B\), with \(\chi\) the column
of Ising characters. We obtain
\begin{equation}\label{eq:shift}
 \left.\Tr_V \sigma t^{L(0)-1}\right|_{\tau\mapsto-1/\tau}
      =\sum_{k,l}\chi_{Jk}(\tau)\chi_{Jl}(\tau)B_{kl}(\tau).
\end{equation}
The vacuum moves to weight one. Every other top has original
weight \(m\ge2\) and moves to \(m+(Jk-k)+(Jl-l)\ge1\). All
coefficients on the right are nonnegative. Hence the lowest
exponent is zero. This excludes \(\sigma=1\), for then the
left side would have a pole. Since \(\tau_e,\tau_f\) commute,
\(\sigma\) has order two. By the twisted modular invariance theorem
of Dong, Li and Mason \cite{DLM2} (see also \cite[Theorem~2.3]{EMS}),
the left side is a nonzero scalar multiple of the character of the
unique irreducible \(\sigma\)-twisted module. Its lowest weight is
therefore one.

Recall that an involution has type \(2\{0\}\) if and only if
the lowest conformal weight of its unique irreducible twisted
module belongs to \(\frac12\mathbb Z\)
\cite[Section~3]{EMSdim}. Thus \(\sigma\) has type \(2\{0\}\). Of the three
nonvacuum simple \(V^\sigma\)-modules, the negative eigenspace in
\(V\) starts in weight at least two and both constituents of the
twisted module start in weight at least one. Thus the positivity
hypothesis of the cyclic orbifold theorem is satisfied. By
\cite[Section 3]{EMSdim}, adjoining the integral part of the
twisted module to \(V^\sigma\) gives a strongly rational holomorphic
VOA \(W\) of central charge 24. Its inverse involution \(\zeta\) acts as
\(-1\) on the adjoined part. Hence \(W_1\ne0\) and \(\zeta=-1\)
on \(W_1\), since \(V_1=0\). The bracket on \(W_1\) must vanish,
as it takes values in the fixed subspace. By \cite[Theorem 3]{DM},
\(W\) is the Leech lattice VOA. Here \(\zeta\) sends the Heisenberg
highest weight line of lattice momentum \(\alpha\) to the line
of momentum \(-\alpha\), so it is a lift of negation. All such
lifts are conjugate \cite[Proposition 2.1]{Carnahan}. The inverse
orbifold \cite[Section 3.1]{EMSdim} and the construction in
\cite{FLM} give \(V\cong W^{\mathrm{orb}(\zeta)}\cong\moon\).
\end{proof}

\section{Why a quartic survives restriction}\label{sec:reconstruction}

The issue in \eqref{eq:survive} is cancellation. A quartic in the
ideal \(\cI\) could be the sum of multiples of the defining relations
of much higher degree. Even checking every relation up to degree
eight would leave this possibility open. We use a representation
of the entire polynomial ring to rule it out.

\subsection{A quotient of the polynomials of degree at most four}
Fix an orthonormal basis \((e_i)\) of \(P\) for the invariant bilinear form and put \(t_i(q)=(q,e_i)\). For a functional \(\Lambda_{\le8}\) on
\(\cP_8\), define
\begin{equation}\label{eq:rad}
 K_r=\{f\in\cP_r:\Lambda_{\le8}(f\cP_r)=0\},\quad
 F_r=\cP_r/K_r,\quad \mB([f],[g])=\Lambda_{\le8}(fg)\qquad(r\le4).
\end{equation}
The form \(\mB\) on \(F_r\) is nondegenerate by construction. We
write \(\partial_i\) for a single tensor contraction with \(e_i\).
On \(S_r\) the usual partial derivative is \(r\partial_i\).

Suppose \(K_3\subset K_4\) and \(t_i K_3\subset K_4\). It then makes
sense to regard \(F_3\) as a subspace of \(F=F_4\) and to define
\[
                [p]\longmapsto[t_i p]\qquad(F_3\longrightarrow F).
\]
These assumptions concern two different operations, inclusion and
multiplication. Both will follow from the equations on the eighth
moment. The maps are symmetric when paired against a second member
of \(F_3\), by commutativity of polynomial multiplication.

\subsection{The remaining commutator}
Suppose that \(F=F_3\oplus X\oplus Z\) is an orthogonal decomposition,
\(Y\subset F_3\) is nondegenerate, and \(A_i\in\End F\) are
self-adjoint for \(\mB\), extending multiplication by \(t_i\) on
\(F_3\). Write \(A_i[D,E]\) for the block with output \(D\) and
input \(E\). Assume that
\begin{equation}\label{eq:AA}
 [A_i,A_j]F_3=0,\quad [A_i,A_j][X,X]=0,\qquad
 A_i[F_3,Z]=\alpha I_i,\qquad A_i[X,Z]=\kappa E_i
\end{equation}
where \(\alpha,\kappa\ne0\), \(I_i:Z\to Y\), \(E_i:Z\to X\).
Set \(C_{ij}=[A_i,A_j][X,Z]\). Thus the commutator has image in
\(X\oplus Z\) by skew-adjointness, and its projection to \(X\)
only reads \(Z\).

More explicitly, if \({}^\dagger\) denotes the adjoint for \(\mB\),
the commutator on \(F_3,X,Z\), in this order, has the form
\[
 [A_i,A_j]=\begin{pmatrix}
    0&0&0\\ 0&0&C_{ij}\\ 0&-C_{ij}^\dagger&D_{ij}
 \end{pmatrix},\qquad D_{ij}^\dagger=-D_{ij}.
\]
We use the following consequence of the Jacobi identity. For a family of operators \(M_i\) and any
subspace \(D\) containing the image of every \([M_i,M_j]\), let
\(p\) be a linear map killing \(D\). The Jacobi identity gives
\begin{equation}\label{eq:projected-jacobi}
           \cyc p M_i [M_j,M_k]=0 ,
\end{equation}
because \(p[M_j,M_k]M_i=0\). We will use this observation first
with \(D=Z\), then with \(D\) the space to be added.

Let \(H_i:W_5\to Z\) be a family of linear maps satisfying
\(I_iH_j=I_jH_i\). Put
\begin{equation}\label{eq:psi}
 \Psi_{ij}=E_iH_j-E_jH_i,\qquad
 S=\bigcap_{i,j}\ker\Psi_{ij}\subset W_5 .
\end{equation}
Here \(S\) without a subscript denotes the extra space. For a family
\(D_i:T\to T'\) define the exterior maps
\[
 (\delta_1^D v)_{ij}=D_i v_j-D_j v_i,\qquad
 (\delta_2^D u)_{ijk}=\cyc D_i u_{jk},
\]
from \(\bigwedge^a P\otimes T\) to \(\bigwedge^{a+1}P\otimes T'\)
for \(a=1,2\) respectively. We use the unnormalized cyclic sum,
with \(u_{ij}=-u_{ji}\).

Because \(I_iH_j=I_jH_i\) on \(W_5\) and \(E_iH_j=E_jH_i\)
on \(S\), the composition
\[
 P\otimes S\xrightarrow{\ \delta_1^{H|_S}\ }
 \bigwedge^2 P\otimes Z\xrightarrow{\ (\delta_2^I,\delta_2^E)\ }
 \bigwedge^3 P\otimes (Y\oplus X)
\]
vanishes. The second hypothesis below is exactness at the middle term.
The third tests a different map, with two exterior indices on the added space.

\begin{theorem}\label{thm:extension}
Under these assumptions suppose that the following hold.
\begin{enumerate}
\item There exists \(P_0:Z\to W_5\) such that
\begin{equation}\label{eq:first}
 \kappa\Psi_{ij}P_0=-C_{ij}.
\end{equation}
\item For each \(u\in\bigwedge^2P\otimes Z\) with
\(\delta_2^I u=\delta_2^E u=0\), there is \(w\in P\otimes S\)
such that
\begin{equation}\label{eq:second}
 u_{ij}=H_iw_j-H_jw_i.
\end{equation}
\item The map
\begin{equation}\label{eq:injective}
 \delta_2^{H|_S}:\bigwedge^2P\otimes S\longrightarrow
                          \bigwedge^3P\otimes Z
\end{equation}
is injective.
\end{enumerate}
Then the ideal \(J_4=(K_4)\) satisfies \(J_4\cap\cP_4=K_4\).
Moreover \(\Lambda_{\le8}|_{\cP_4}\) extends to a linear functional
on \(\C[P]/J_4\).
\end{theorem}

\begin{proof}
\emph{Remove the \(X\)-row.}
Extend \(P_0\) by zero on \(F_3\oplus X\) and set
\[
   M_i(f,v)=\big(A_i f+H_i(P_0 f+v),\,0\big)
             \qquad\text{on } F\oplus S .
\]
Modulo \(Z\) the first component of \([M_i,M_j](f,v)\) is
\[
        [A_i,A_j]f+(A_iH_j-A_jH_i)(P_0 f+v).
\]
The \(F_3\)-row vanishes by \(I_i H_j=I_j H_i\). The \(X\)-row is
\(C_{ij}f_Z+\kappa\Psi_{ij}(P_0 f+v)=0\) by \eqref{eq:first} and
the definition of \(S\). Thus the commutator takes values in \(Z\).

\smallskip
\noindent\emph{Remove the \(Z\)-row.}
Write \(u_{ij}=-[M_i,M_j](f,v)\in Z\). Project
\eqref{eq:projected-jacobi} onto \(F_3\oplus X\).
On \(Z\) the two projected rows of \(M_i\) are \(\alpha I_i\) and
\(\kappa E_i\). Hence \(\delta_2^Iu=\delta_2^Eu=0\).
Choose a linear section in \eqref{eq:second} on this common kernel
and write the resulting \(w_i\) as \(L_i'(f,v)\in S\).
Set \(N_i=M_i+(0,L_i')\). The first component of
\([N_i,N_j](f,v)\) is now
\[
                -u_{ij}+H_iw_j-H_jw_i=0.
\]

\smallskip
\noindent\emph{The last row vanishes.}
The new commutator has values in \(S\). Apply
\eqref{eq:projected-jacobi} to \(N_i\) with projection onto \(F\).
If \(T_{ij}\) denotes the \(S\)-row of \([N_i,N_j]\), this gives
\(\cyc H_i T_{jk}=0\). By \eqref{eq:injective} applied to each input,
\(T_{ij}=0\). Thus the \(N_i\) commute.

\smallskip
\noindent\emph{Recover the quartics on the dual.}
The corrections changed the operators by maps with values in
\(Z\oplus S\). Every covector coming from \(F_3\) ignores them.
Let \(\lambda(f,v)=\mB([1],f)\). On the algebraic dual of
\(F\oplus S\) we have
\begin{equation}\label{eq:dual}
          (p(N\tp)\lambda)(f,v)=\mB([p],f)\qquad (\deg p\le4).
\end{equation}
Indeed, for \(\deg r\le3\), the induction step for \(p=t_i r\) is
\[
  (r(N\tp)\lambda)(N_i(f,v))
   =\mB([r],A_i f)=\mB(A_i[r],f)=\mB([t_i r],f).
\]
Only the original \(A_i\) need to be self-adjoint. No form on \(S\)
was used. Commutativity makes
\(\{p:p(N\tp)\lambda=0\}\) an ideal. Its intersection with \(\cP_4\)
is exactly \(K_4\) by \eqref{eq:dual} and nondegeneracy, proving
the first claim. Evaluation at \(([1],0)\) gives the extension.
\end{proof}

\begin{cor}\label{cor:number}
If \(\cI\subset J_4\) in Theorem~\ref{thm:extension}, then
\(\cI\cap\cP_4\subset K_4\) and \(|\Axes|\ge\dim F_4\).
\end{cor}
\begin{proof}
The image of \(\cP_4\) in \(\C[P]/J_4\) is isomorphic to \(F_4\).
The ring is a quotient of \(\C^\Axes\) by Lemma~\ref{lem:reduced}.
\end{proof}

\section{Vacuum functions and the algebra in weight two}\label{sec:trace}

We shall use an Ising vector of \(\moon\) to define a functional on
polynomials for \(V\). There is no map between the two weight two
algebras at our disposal. We first determine which tensors can be
compared without such a map.

By a diagram we mean a contraction of copies of \(C\) by the
invariant form on \(P\). Draw a trivalent vertex for \(C\) and a
line for each contraction. The free ends, called legs, are labelled.
A line with two free ends represents the metric tensor
\(g=\sum_i e_i\otimes e_i\), a circle represents \(n=\dim P=196883\)
and the empty diagram represents \(1\). Thus a tree with end pairs
\(12,34\) is \((x_1*x_2,x_3*x_4)\), and a cycle with one leg at
each vertex is
\[
 H_r(x_1,\ldots,x_r)=\Tr_P L_{x_1}\cdots L_{x_r}.
\]
Cyclic rotation and reversal give the same function. A pair of legs
at the same vertex will be called a fork. We count only trivalent
vertices. A connected diagram with \(r\) legs and \(v\) vertices has
cycle rank \(1+(v-r)/2\), by counting half-edges.

Write \(D_r(m)\) for the span of diagrams on \(r\) legs with at most
\(m\) vertices, and \(\cT_r=D_r(r)\). The empty graph is allowed.
We use the same notation for \(\moon\) and \(V\). By matching we
mean sending a labelled diagram for \(\moon\) to the same diagram
for \(V\). We use tensor products of the invariant \emph{bilinear}
form, also when taking transposes. In particular an upper bound on a
dimension cannot in general be proved by a Gram calculation alone.

\begin{theorem}\label{thm:comparison}
For \(0\le r\le6\), matching gives an isometry of nondegenerate
spaces \(\cT_r\) of respective dimensions \(1,0,1,1,6,26,196\).
It commutes with permutations. The coefficients of vacuum functions
of \(r\) members of \(P\), with any number of Virasoro insertions,
belong to these spaces and correspond under matching.
Moreover \(D_r(10)=\cT_r\) with common reductions in this range.
As operators on \(P^{\otimes3}\), the members of \(\cT_6\) form
an algebra and matching preserves product, transpose and trace.
\end{theorem}

We prove the assertions about vacuum functions and dimensions in this
section and the assertions about contractions in
Section~\ref{sec:diagrams}. The reason the comparison stops at six
is particularly simple. After the higher poles have been prescribed,
the possible numerators for five and six fields have dimensions one
and five. The trace of five products and the \emph{differences} of
traces of six products account for exactly these dimensions.

\subsection{Traces of modes}
Let \(\mathcal V\) denote the vacuum Virasoro subalgebra.
We recall why \(\Tr_B o(u)\), for \(u\) of weight at most eleven,
depends only on its projection to \(\mathcal V\)
\cite{Hoehn}. Here \(o(u)=u_{\wt u-1}\) is extended linearly.
The vacuum module at central charge 24 is nondegenerate in this
range. For a direct check use the ordered monomials
\([a_1,\ldots,a_s]=L(-a_1)\cdots L(-a_s)\one\),
\(a_1\ge\cdots\ge a_s\ge2\). Apply all \(L(m)\), \(1\le m\le k\),
to the columns of weight \(k\), using
\begin{equation}\label{eq:pbw}
 L(m)L(-a)w=L(-a)L(m)w+(m+a)L(m-a)w
                       +2(m^3-m)\delta_{m,a}w .
\end{equation}
For \(k=2,\ldots,11\) the ranks are
\(1,1,2,2,4,4,7,8,12,14\), the numbers of columns. A first vector
in the radical or a first relation would be killed by all these modes.

The orthogonal complement of the vacuum module is stable under
positive Virasoro modes. Up to weight eleven it has a basis
homogeneous for Zhu's grading, since the grading operator is \(L(0)\)
plus strictly lowering modes. To lift a vector of weight \(k\) to
a \(k\)-eigenvector, solve successively in weights \(a<k\) by
division by \(k-a\). There is no weight zero component. The modular
representation is trivial since it has dimension one and \(T=1\).
By Zhu's theorem \cite{Zhu} (see also \cite[Theorem~2.1]{EMS}),
the trace of each such vector is a cusp form. Its vacuum coefficient
vanishes by creation and \(V_1=0\). There are no cusp forms in these weights. This proves
the assertion. On \(\mathcal V\) the traces are the same for our two
VOAs, by commuting Virasoro modes on the primary space \(P\) and
the line \(\C\omega\). The projection to \(\mathcal V\) uses only
its Gram inverse and vacuum matrix elements.

For this paragraph put \(u[m]=u_{\wt u-1+m}\), an ordinary mode
lowering weight by \(m\).

\begin{lemma}\label{lem:trace}
The trace on \(B\) of a product of these modes of total shift zero
and sum of weights at most eleven is a linear combination of vacuum
matrix elements of the same inputs with Virasoro insertions. The
coefficients are common to the two VOAs.
\end{lemma}
\begin{proof}
Induct on the length, using the preceding assertion for length one.
If some shift \(m\) is positive, commute that mode to the right.
A commutator replaces \(u,v\) by \(u_jv\), \(j\ge0\), reducing
length and total weight. In the remaining term take the trace in
the other order on \(V_{2-m}\). It vanishes except for \(m=2\),
when it is a vacuum matrix element. If all shifts are zero, remove
scalar inputs and use
\[
 o(u_{-1}v)=\sum_{m<1-\wt u}u[m]v[-m]
                +\sum_{m\ge1-\wt u}v[-m]u[m].
\]
The term \(m=0\) is \(o(v)o(u)\). Each other term has a positive
shift and was just treated. The left side reduces the length
without raising the total weight. All sums here are finite on the
fixed grade. Expand iterated states in the resulting vacuum
coefficients by the iterate formula. This retains each input once.
\end{proof}

\subsection{The ambiguity in the vacuum function}
For \(x_i\in P\) put
\[
 W(\mathbf z)=(\one,Y(x_1,z_1)\cdots Y(x_r,z_r)\one),\qquad
 \Delta_r=\prod_{i<j}(z_i-z_j).
\]
Locality and creation give a rational function with poles only on
the diagonals. Moving any field to the left and taking its adjoint
gives decay \(O(z_i^{-4})\) at infinity. It is translation invariant
and homogeneous of degree \(-2r\). At \(z_i=z_j\) the coefficients
of poles of orders \(4,3,2\) are given respectively by the metric,
zero and insertion of \(x_i*x_j+(x_i,x_j)\omega/6\).
Virasoro modes can be commuted towards a vacuum which they kill,
using the Virasoro relations and
\[
 [L(m),Y(x,z)]=z^{m+1}\partial_zY(x,z)+2(m+1)z^mY(x,z).
\]
In particular the higher poles are determined at smaller \(r\).

Take the difference of two functions with the prescribed higher
poles. Its product with \(\Delta_r\) is a translation invariant
polynomial of degree \(\binom r2-2r\) and degree at most \(r-5\)
in each variable. This argument works modulo any subspace of tensors.
Also, one may use a common linear section to restore the prescribed
part. After multiplication by \(\Delta_r^4\) the higher-pole map is
a scalar linear map on a finite dimensional polynomial space. Choose
a section on its image, extend linearly, and apply it to the function
variable, leaving the tensor coefficients unchanged.

For \(r\le4\) the difference vanishes. Induction gives common
expansions in forests, since adjoining an edge or splitting a leg by
\(\mu\tp\) preserves forests. By Lemma~\ref{lem:trace} this holds
also for traces of the \(R_x\). It holds for the \(H_r\), as every
path through \(\C\omega\) breaks a cycle into trees. Indeed,
\[
           R_x=\begin{pmatrix}0&(x,-)/6\\2x&L_x\end{pmatrix}
                  \quad\text{on }\C\omega\oplus P .
\]

\subsection{The pair spaces}\label{sec:pairs}
On \(\moon\) we use Norton's trace formulas \cite{No} in the
normalization of Matsuo \cite[Corollary~4.1]{Matsuo}.
On primary arguments the coefficients for the full traces of
lengths two and three are \(4620,900\). At length four they are
\(166,-116,166\) on the three product pairings and \(52\) on each
metric pairing. Removing the paths through \(\C\omega\) gives
\begin{align}
 H_1&=0,\quad H_2=\gamma g,\quad \gamma=13858/3,\quad H_3=899 C,
       \label{eq:short}\\
 H_4(x,y,z,w)&=A(x,y,z,w)+A(x,w,z,y)
                -116(x*z,y*w)+\tfrac{40}3(x,z)(y,w),\label{eq:H4}\\
 A(x,y,z,w)&=\tfrac{496}3(x*y,z*w)+\tfrac{965}9(x,y)(z,w).\nonumber
\end{align}
The two off-diagonal blocks contribute a factor \(1/3\) per visit
to the Virasoro line, giving the subtractions \(2/3\)
and \(1\) for \(H_2,H_3\). For \(H_4\) single visits subtract
\(2/3\) from each adjacent primary product coefficient and two visits
subtract \(1/9\) from each adjacent metric coefficient. Also
\((xy,zw)=(x*y,z*w)+(x,y)(z,w)/3\).

These expansions are unique on the reference side. In fact index
the metric and product pairings by the three pair partitions.
Their Gram matrix divided by \(n\), on the constant line and its
complement in the three labels, is respectively
\[
 \begin{pmatrix}n+s&s\gamma\\s\gamma&\gamma^2+899s\gamma\end{pmatrix},
             \qquad s=2,-1 .
\]
Both determinants are nonzero. The off-diagonal product pairing is
a tetrahedron, evaluated by \(H_3\). In degrees two and three the
squared lengths are \(n,n\gamma\). Thus the common forest expansions
give \eqref{eq:short}--\eqref{eq:H4} also for \(V\), and the same Gram
matrices. We shall use these identities to remove short cycles,
including loops and double edges, in arbitrary contractions.

Put \(\Omega=\sum_i L_{e_i}\otimes L_{e_i}\), and let \(\tau\)
be the flip. The first three identities give
\(\mu g=0,\ \mu\mu\tp=\gamma I,\ \Omega g=\gamma g,\
\Omega\mu\tp=899\mu\tp\). The matrix coefficient of \(\Omega^2\)
from \(x\otimes y\) to \(z\otimes w\) is \(H_4(z,x,y,w)\). Therefore
\begin{equation}\label{eq:omega2}
 \Omega^2=\tfrac{496}3(\Omega+\mu\tp\mu)-116\tau\Omega
               +\tfrac{965}9(I+gg\tp)+\tfrac{40}3\tau .
\end{equation}
The orthogonal complement of \(\C g\perp\im\mu\tp\) is stable
under both operators. There the polynomial in \(\Omega\) has
distinct roots on each flip space. From
\(\Tr\Omega=0,\ \Tr\tau\Omega=n\gamma\) we obtain the following
orthogonal decomposition into nondegenerate spaces. The \(P_j\)
are the corresponding projections.
\begin{equation}\label{eq:om-table}
\begin{array}{c|rrrrrr}
 j&1&2&3&4&5&6\\\hline
 \tau&1&1&-1&1&1&-1\\
 \Omega&\gamma&899&845/3&155/3&-7/3&-1/3\\
 \dim&1&196883&21296876&842609326&18538750076&19360062527
\end{array}
\end{equation}
In particular \(P_1=gg\tp/n,\ P_2=\mu\tp\mu/\gamma\). Set
\[
       Q=P_4,\qquad U=\im Q,\qquad \ell=-7/3 .
\]

\begin{prop}\label{prop:primary4}
On \(S_2\) the kernel of the normal product \(m\) is the
\(-7/3\)-eigenspace of \(\Omega\). Its restriction to \(U\)
is an isomorphism onto \(V_4^{\rm pr}\), and
\((mu,mv)=54(u,v)\) for \(u,v\in U\).
\end{prop}
\begin{proof}
Write \(\nu:S_2\to B\) for the product in \(B\). For \(x\in P\)
we have \([L(k),x_{-1}]=(k+2)x_{k-1}\). Skew symmetry gives
\(x_0y+y_0x=L(-1)(xy)\). Thus
\[
             L(2)m=4\nu,\qquad L(1)m=\tfrac32L(-1)\nu .
\]
Consequently \(\ker m\subset\ker\nu\) and \(m(\ker\nu)\)
consists of primary vectors. In fact \(L(1)\) and \(L(2)\)
generate the positive Virasoro algebra. Polarizing
\eqref{eq:gram-mode} gives
\[
          m\tp m=\Omega+\tfrac73 I+\nu\tp\nu .
\]
By the decomposition above, \(\ker\nu\) is the orthogonal sum of
\(U\) and the \(-7/3\)-eigenspace. Hence \(m|_U\) is injective
and has nondegenerate image with the asserted form.

The dimensions in degrees two, three and four are
\(196884,21493760,864299970\), respectively. The dimension of
\(V_3^{\rm pr}\) is \(21493760-196884=21296876\). The descendants
in degree four consist of the two vacuum descendants, two copies
of \(P\), and \(L(-1)V_3^{\rm pr}\). For completeness the Gram
matrices on the vacuum words \(L(-4),L(-2)^2\) and on
\(L(-2),L(-1)^2\) applied to \(P\) are respectively
\[
  \begin{pmatrix}120&72\\72&384\end{pmatrix},\qquad
  \begin{pmatrix}20&12\\12&40\end{pmatrix}.
\]
The second is tensored with the form on \(P\). In degree three
\(L(-1)V_2\) is nondegenerate since \(L(1)L(-1)|_{V_2}=4I\).
On \(V_3^{\rm pr}\) the corresponding scalar is six. The indicated
families arising from different primary weights are orthogonal
by invariance. Thus
\[
       \dim V_4^{\rm pr}
          =864299970-2-2\cdot196883-21296876
          =842609326=\dim U .
\]
It follows that \(mU=V_4^{\rm pr}\). The other summand of
\(\ker\nu\) maps into this space and is orthogonal to it, hence
maps to zero. This proves the proposition.
\end{proof}

In particular
\begin{equation}\label{eq:W}
 W_r=\{u\in S_r:\Omega_{ij}u=\ell u\ (i<j)\}.
\end{equation}
Every pair of a tensor in \(W_r\) is killed by the metric and
the primary product.

\subsection{Five fields}
Modulo forests the five-point function has the form \(A/\Delta_5\).
Simultaneous permutation of fields and variables shows that \(A\)
is alternating in the fields. The same holds for \(H_5\) modulo
forests by Lemma~\ref{lem:trace}, since the total weight is ten.
Every forest has two interchangeable leaves. Thus
\[
                  H_5=\Phi_5+\Alt H_5
\]
is an orthogonal decomposition with \(\Phi_5\) a sum of forests.
Here and below symmetrization and alternation are averages.

The following table gives the coefficient of each labelled forest
in \(\Phi_5\). Count the indicated pairs which are adjacent in the
cyclic order of \(H_5\).
\[
\begin{array}{l|c|ccc}
 &\text{pairs counted}&2&1&0\\\hline
 \text{edge and cubic}&\text{edge}&-&185/9&10/3\\
 \text{tree}&\text{two forks}&89/3&-22&4
\end{array}
\]
Here is a way to check the table. There are ten choices of the
edge and fifteen choices of the two forks. Pair these 25 forests
against one another and against \(H_5\). Only closed diagrams of at
most eight vertices occur, so \eqref{eq:short}--\eqref{eq:H4}
suffice. A cubic graph of girth at least five has at least
\(1+3+6=10\) vertices. The forest Gram matrix has rank 25. By
dihedral symmetry one only needs to sum the columns in each of
the five classes and keep a row from each class. In table order
the resulting system, multiplied by \(9/(n\gamma)\), is
\begingroup\small\setlength{\arraycolsep}{3pt}
\[
\left(\begin{array}{rrrrr|r}
1771965&36&91239&99330&107421&37375026\\
36&1771965&107421&99330&91239&7273809\\
91239&107421&281341834&87152440&26950006&6539154291\\
99330&99330&87152440&221139400&87152440&-1928561770\\
107421&91239&26950006&87152440&281341834&10042729
\end{array}\right).
\]
\endgroup
For example the first entry is \(9(n+2)\) from the identical edge
and the two edges sharing one end with it. In particular we can
interchange two attachments of a pentagon by
\begin{equation}\label{eq:pent}
                  H_5+\sigma H_5=\Phi_5+\sigma\Phi_5
             \qquad(\sigma\text{ a transposition}).
\end{equation}
This identity holds with arbitrary tensors attached. In particular
\(H_5=\Phi_5\) when two arguments are equal.

\subsection{Six fields}
There are 175 forests. The components of types \(2+2+2,2+4,3+3\)
give \(15,45,10\) choices. The internal vertices of a tree form a
star or a path, giving \(15,90\) choices. Adjoin the 15 pentagons
with a fork, one for each choice of the fork, with the other four
labels increasing around the cycle. Write \(U_6\) for the resulting
span. By \eqref{eq:pent} it contains all \(15\cdot 4!/2=180\)
orders of such pentagons. After removing short cycles the only
remaining generators of \(\cT_6\) are the 60 hexagons.

We first give the dimension argument, treating the fifth and sixth
vacuum functions in order. For five fields at most one new tensor
is needed by the simple-pole argument. Once that tensor has been
recovered, the higher poles at six fields belong to \(U_6\), since
splitting a leg of a pentagon creates a fork. The remaining numerator
modulo \(U_6\) is then a square-free cubic in the six variables.
Translation invariance gives
\[
 \sum_{i<j<k}u_{\{i,j,k\}}z_i z_j z_k,\qquad
                 \sum_{k\notin\{i,j\}}u_{\{i,j,k\}}=0.
\]
The fifteen equations on the twenty coefficients are independent.
Indeed if \(a_{ij}+a_{ik}+a_{jk}=0\) on every triple, fixing \(k,l\)
shows that the four differences \(a_{ik}-a_{il}\) for
\(i\notin\{k,l\}\) add to zero in every pair. They vanish. Thus all
entries are equal and hence zero.

The weight of six zero modes is twelve. For an interchange of
neighbours use instead
\[
                   [x_1,y_1]=(x_0y)_2+(x_1y)_1.
\]
With four other fields the weight is at most eleven. By
Lemma~\ref{lem:trace} the differences of adjacent orders of \(H_6\)
belong, modulo \(U_6\), to the span of the five coefficient tensors
just found. Paths through the Virasoro line contribute only forests.
Since adjacent interchanges suffice, adding one hexagon gives the
upper bound \(190+5+1=196\).

\begin{lemma}\label{calc:gram6}
The 25 forests and one pentagon on five legs have nonsingular Gram
matrix. On six legs a basis with nonsingular Gram matrix consists
of the 190 diagrams defining \(U_6\) and the first six hexagons in
lexicographic order, with first letter 1 and second letter smaller
than the last.
\end{lemma}

\begin{proof}
A pairing joins equal labels and evaluates a closed diagram on at
most twelve vertices. Each component has a cycle of length at most
five, since girth six requires \(2(1+2+4)=14\) vertices by starting
at an edge. In girth five the five outside neighbours of a pentagon
are distinct, and two are adjacent. Otherwise their ten remaining
half-edges would have to meet at most two further vertices. Use
\eqref{eq:pent} to bring the adjacent neighbours to consecutive
positions on the pentagon. This creates a four-cycle and every
correction term lowers the number of vertices. Thus the pairings
are common to the two VOAs.

We give small determinants for the independence assertion. For a
partition \(\lambda\) of \(r\) fill its tableau by rows with
\(1,\ldots,r\), and put
\[
 Y_\lambda=\sum_{\pi\in C_\lambda,\ \rho\in R_\lambda}
           \operatorname{sgn}(\pi)\pi\rho,\qquad
 b_\lambda(g,h)=(g,Y_\lambda h).
\]
Here \(R_\lambda,C_\lambda\) are the row and column groups. Recall
that the Young symmetrizer has rank one on the irreducible
\(\sg r\)-module of shape \(\lambda\), of dimension \(f_\lambda\),
and is zero on other types. Apply this fact to the span in question
modulo the radical of its invariant pairing. Thus an invertible
matrix \((b_\lambda(g,h))_{g,h\in L_\lambda}\) gives a contribution
at least \(f_\lambda|L_\lambda|\) to the rank of the pairing.

For five arguments \(a,b,c,d,e\) take as shapes \(1,2,3\)
\[
 (a,b)C(c,d,e),\qquad C(a*b,c,d*e),\qquad H_5(a,b,c,d,e).
\]
For six arguments use the shapes
\[
\begin{array}{rlrl}
1&(a,b)(c,d)(e,f)&2&(a,b)(c*d,e*f)\\
3&C(a,b,c)C(d,e,f)&4&C(a*b,c*d,e*f)\\
5&((a*b)*c,d*(e*f))&6&H_5(a,b,c,d,e*f)\\
7&H_6(a,b,c,d,e,f).
\end{array}
\]
A subscript specifies the labels in the displayed order. Omit
the subscript for the identity labelling. The last column gives
the determinant modulo 37. All denominators in the pairings
are prime to 37.
\[
\begin{array}{c|r|l|r}
\lambda& f_\lambda&L_\lambda&\det b_\lambda\\\hline
5&1&1,2&1\\
41&4&1,2_{12534}&12\\
32&5&1,2&16\\
221&5&2&34\\
11111&1&3&7\\\hline
6&1&1,2,3,4,5&11\\
51&5&2,5_{123645}&9\\
42&9&1,2,2_{123546},3,4,5,5_{123546},5_{125634}&28\\
411&10&5_{123546}&9\\
321&16&2,5,5_{126435}&13\\
3111&10&5_{125436},6_{145623}&24\\
222&5&1,2,4,5&29\\
21111&5&6_{134526}&30
\end{array}
\]
For example the row \(411\) uses just one diagram. Permute its
labels \(1,2,3,4\) in the second copy, alternate the labels
\(1,5,6\), and pair with the first copy. The resulting sum is
\(9\bmod37\). This rule for each entry gives the table
(\code{young.py}). The sums of \(f_\lambda|L_\lambda|\) are
\(26\) and \(190\). For the first sum the last shape contributes
one and all other entries are forests. This proves the five-leg
assertion and nondegeneracy of \(U_6\). On five legs one also finds
\((\Alt H_5,\Alt H_5)=35907160628196973440\) by pairing \(H_5-\Phi_5\)
with \(H_5\).

Put \(H=7_{123456}\). Appending \(H\) to \(L_6,L_{222}\) gives
determinants \(29,21\bmod37\), respectively. This accounts for
\(1+5=6\) more dimensions. To see which hexagons we can take, let
\(d_\lambda(g)\) be the determinant after appending row \(H\)
and column \(g\), divided by the determinant after appending
\(H\) on both sides. For \(\lambda=6,222\) it annihilates
\(U_6\), since \(Y_\lambda L_\lambda\) spans \(Y_\lambda U_6\)
by equality in the rank bound.

Use \(d_6\) and \(g\mapsto d_{222}(\pi g)\) for the five
permutations with lists of images
\[
 123456,\quad123546,\quad132456,\quad153426,\quad135426 .
\]
On the first seven hexagons the same pairing rule gives
\begin{equation}\label{eq:hexsmall}
 \begin{pmatrix}
 1&1&1&1&1&1&1\\
 1&1&-3&2&-3&2&1\\
 -3&2&1&1&2&-3&2\\
 -3&-3&6&-3&6&-3&2\\
 -3&2&6&-8&-3&6&-3\\
 6&-3&-8&6&2&-3&-3
 \end{pmatrix}.
\end{equation}
The determinant of the first six columns is \(-2268\). Thus the
first six hexagons complete the indicated basis. Since the total
rank is at least 196 and the dimension is at most 196, the pairing
is nondegenerate.
\end{proof}

\begin{remark}\label{rem:young}
One can recover coordinates in \(U_6\) by the same small matrices.
For \(u\in U_6\), solve
\(b_\lambda(g,u)=\sum_{h\in L_\lambda}a_h b_\lambda(g,h)\)
for \(g\in L_\lambda\). Then \(Y_\lambda u=\sum_h a_h Y_\lambda h\).
Recover \(u\) by applying this rule to the right side of
\[
 u=\sum_{\lambda}\left(\frac{f_\lambda}{6!}\right)^2
        \sum_{\pi\in\sg6}\pi Y_\lambda\pi^{-1}u .
\]
Indeed the inner sum is central, and \(Y_\lambda\) has trace
\(6!/f_\lambda\) on one copy of its own type. This gives the
formula by Schur's lemma.
\end{remark}

\subsection{Recovery of the coefficients}
For precision we describe how to use the rank computation without
assuming that the five-point coefficient has already been identified.
First use the five-leg part of Lemma~\ref{calc:gram6}. Choose a
common linear section for the higher poles. Applying
Lemma~\ref{lem:trace} to \(H_5\) gives an equality
\(H_5-D=cA\), where \(D\) is a common sum of forests and \(A\) is
the unknown coefficient after subtracting the section. The rank
26 gives \(c\ne0\). This proves membership and matching for every
five-point coefficient and justifies the six-point argument above.

At six legs do the same with the adjacent differences \(B_i\).
For a fixed basis of the five possible scalar remainders we obtain
\[
                   B_i-D_i=\sum_{\nu=1}^5 a_{i\nu}A_\nu
\]
with common scalars and matching \(D_i\in U_6\). Modulo \(U_6\)
the left sides span at least five dimensions by the rank 196,
since one more hexagon suffices. A common nonsingular minor therefore
recovers the five \(A_\nu\) in the actual tensor spaces. Every
remaining diagram has matching coordinates by the common Gram
calculation. This proves the vacuum and dimension assertions of
Theorem~\ref{thm:comparison}.

\subsection{How many fields test the singular vector?}
To use the last equation of \eqref{eq:ising} we must test it
against all of \(V_6\). For this the following consequence of the
trace vanishing is useful.

\begin{lemma}\label{lem:span}
For \(d=0,2,3,4,5,6\), \(V_d\) is spanned by words of modes on
\(\one\) with at most \(0,1,2,2,3,3\) inputs from \(P\), respectively,
and arbitrary Virasoro modes.
\end{lemma}
\begin{proof}
We give the details since we have made no generation assumption on
\(V\). For dual bases \(b_i,b^i\) of \(B\) put, in the mode notation
of Lemma~\ref{lem:trace},
\[
  \kappa_k=\sum_i(b_i)_{3-k}b^i,\qquad
  U(j)=\sum_i b_i[-j]b^i[j].
\]
For \(w\in V_k\), invariance and skew symmetry give
\[
  (\kappa_k,w)=\sum_i(b^i,(b_i)_{k-1}w)=(-1)^k\Tr_B o(w).
\]
The translation terms pair to zero since \(L(1)B=0\). Hence
\(\kappa_k\in\mathcal V\) for \(k\le11\). Starting with
\(\kappa_0=196884\one,\ \kappa_1=0\), their coefficients in the
vacuum basis are determined by
\begin{equation}\label{eq:kappa}
 L(m)\kappa_k=(m+k-2)\kappa_{k-m}
 +\delta_{m,2}L(2-k)\one
 +\delta_{m,k-2}\binom{m+1}3\omega,\qquad 1\le m\le k .
\end{equation}
Indeed for \(b\in B\) the commutator is
\([L(m),b_s]=(m+1-s)b_{m+s}
 +\binom{m+1}3(\omega,b)\delta_{m+s,1}I\).
Acting on the second factor gives the middle term of
\eqref{eq:kappa}.

Work modulo \(\sum_{a>0}L(-a)V_{d-a}\) in \(V_d\). The zero mode
of a vacuum word acts there by a scalar. Prepending \(L(-m)\),
\(m\ge2\), to a word of weight \(b\) multiplies this scalar by
\((-1)^m((m-1)d+b)\). To see this, the shifted modes of
\(L(-1)^{m-2}\omega/(m-2)!\) are \(\binom{-2-j}{m-2}L(j)\).
In the normal product only \(j=0,-1\) contribute modulo descendants.
For \(j\le-m\) a negative mode is on the left, the intermediate
binomials vanish, and for \(j>0\) a word of positive net degree
acts last, giving descendants after commuting negative modes to
the left. The term \(j=-1\) uses
\([u[1],L(-1)]=b\,o(u)\) for the word \(u\) of weight \(b\).

Let \(z_k(d)\) be the scalar for \(\kappa_k\). For ease of
verification, solving \eqref{eq:kappa} using \eqref{eq:pbw}
and applying the multiplier from right to left gives
\[
\begin{array}{c|rrrr}
 k &[d]z_k &[d^2]z_k &[d^3]z_k &[d^4]z_k\\\hline
 2&32814&0&0&0\\
 4&30041&2542&0&0\\
 6&24869&7192&124&0\\
 8&42265/2&61099/6&712&13/3
\end{array}
\]
For instance \(\kappa_4=8319[4]+2542[2,2]\), giving
\(3\cdot8319d+2542(d+2)d\).

On the other hand normal ordering \(L(-1)^s b_i/s!\) with
\(b^i\), for \(s=0,2,4\), gives
\[
 o(\kappa_{s+4})=o(\kappa_2)+(s+1)U(0)+
   \sum_{j\ge1}\left(\binom{j+1+s}s+\binom{j-2}s\right)U(j).
\]
Indeed the shift \(m\) on the first field has coefficient
\(\binom{-m-2}s\), with polynomial binomials. The shift \(-1\)
requires reordering. Its commutator gives
\(o(\kappa_3)+2o(\kappa_2)=o(\kappa_2)\), since
\(\kappa_3=L(-1)\kappa_2/2\). Eliminate \(U(0)\) to get, modulo
descendants,
\begin{align*}
 (z_6-3z_4+2z_2)I&\equiv\sum_{j\ge1}j^2U(j),\\
 (z_8-6z_6+13z_4-8z_2)I&\equiv
                   \sum_{j\ge2}j^2(j^2-1)U(j)/12 .
\end{align*}
The first scalar is \(564\) at \(d=3\), the second is
\(54,335,1119\) at \(d=4,5,6\). Each \(U(j)\) factors through
\(V_{d-j}\) and adds at most one primary input on the way back.
Descendants add none. Induction proves the lemma.
\end{proof}

\section{Contractions on at most six arguments}\label{sec:diagrams}
\subsection{One relation}\label{sec:six}
We give the relations that will be used inside larger tensors.
Let \(D_1,\ldots,D_{196}\) be the last basis of
Lemma~\ref{calc:gram6} and \(D_{197}\) the next hexagon. Thus the
seven hexagons in order are
\[
 123456,\quad123465,\quad123546,\quad123564,\quad
 123645,\quad123654,\quad124356 .
\]
Order the forks lexicographically. The order of the 175 forests
does not matter. With \(G_{ij}=(D_i,D_j)\) for \(i,j\le196\)
and \(v_i=(D_i,D_{197})\), put
\begin{equation}\label{eq:rel6}
         R_6=D_{197}-\sum_{i=1}^{196}(G^{-1}v)_iD_i=0.
\end{equation}
The dimension bound and the nonsingular Gram matrix give the equality.
Alternatively, the kernel of \eqref{eq:hexsmall} is spanned by
\[
                 (125,99,-125,-225,55,-55,126)\et .
\]
Form the corresponding sum of hexagons divided by 126. It belongs
to \(U_6\). Subtract its expansion there, as given by
Remark~\ref{rem:young} and \eqref{eq:pent}, to obtain exactly
\(R_6\).

There are \(175+180+60=415\) labelled diagrams before interchanging
attachments. On this list we use the space \(\mathcal R_6\) of
relations of dimension \(415-196=219\). One way to form a basis is
to interchange consecutive attachments in each pentagon by
\eqref{eq:pent}, keeping independent rows, and then take permuted
copies of \eqref{eq:rel6}. The first step gives \(180-15=165\)
rows. In the second step the first 81 permutations in lexicographic
order supply the remaining 54 by row reduction. Equivalently one
can express each of the 219 nonbasis diagrams directly by its
pairings with the basis. We distinguish the single relation
\(R_6\) from the space \(\mathcal R_6\).

\begin{lemma}\label{lem:eight-vertices}
For \(r\le6\) we have \(D_r(8)=\cT_r\), with common reductions.
\end{lemma}
\begin{proof}
Remove closed components, isolated edges and short cycles. For a
shortest cycle of length \(l\ge5\), the \(s\le8-l\) outside vertices
form a forest with \(a\) components and \(b\) edges to the cycle.
Each outside vertex meets the cycle at most once by minimality of
\(l\). Counting free ends gives \(r=l+s+2a-2b\). Only \(b>a\)
needs attention. For \(l=5\) any adjacent vertices attached to the
cycle allow \eqref{eq:pent} to create a short cycle. Thus for a
pentagon only a path of three outside vertices with its ends
attached remains. For \(l=6\) two outside vertices must join opposite
points. In particular all remaining cases have six legs.

The graphs are three paths between two vertices of lengths
\((1,4,4),(2,3,4),(3,3,3)\). Denote the first and last by
\(T(abc,def)\) and \(D(ij,kl,mn)\), listing the free labels along
each path in a common direction. Work modulo the diagrams already
reduced. By \eqref{eq:pent}, \(T\) alternates on each triple and is
symmetric between the triples. The middle graph with strings
\(a,bc,def\) equals \(-T(abc,def)\). In the pentagon with cyclic
attachments \((l',b,c,r',a)\), where \(l',r'\) lead to the longest
path, interchange \(r'\) and \(a\).

Apply \(\Omega_{13}\) to \eqref{eq:rel6}. Forest terms have at most
six vertices after this operation. A term with a fork reduces by
removing the fork, using the result just proved for five legs, and
restoring it. Write \(T_{abc}\) for the increasing triples starting
with the indicated triple and use its complement for the other.
We obtain
\begin{equation}\label{eq:rails}
 0\equiv91D(13,24,65)-19T_{123}-3T_{134}+3T_{135}-17T_{136}.
\end{equation}
For a short check, the nonzero contributions before multiplication
by 91, in fork order and then hexagon order, are
\[
\begin{array}{c|l}
 \text{terms}&\text{sum}\\\hline
 \text{forks }12,23&(5-2)T_{123}/39\\
 \text{forks }14,34&(23-26)T_{134}/91\\
 \text{forks }15,35&(-2+5)T_{135}/91\\
 \text{forks }16,36&(-12-5)T_{136}/91\\
 \text{first six hexagons}&(-125+99-125+225-55-55)T_{123}/126\\
 \text{seventh hexagon}&D(13,24,65)
\end{array}
\]
Subtracting \eqref{eq:rails} from its translate by \((2\,6)(4\,5)\)
gives \(2(T_{123}-T_{136})\equiv0\). But \((2\,6)\) alone sends
\(T_{123}\) to \(-T_{136}\). With the internal transpositions this
makes \(T\) alternating in all six arguments. Interchanging the
triples is odd and fixes it. Thus \(T\equiv0\), and then \(D\equiv0\).
\end{proof}

\begin{proof}[Completion of the proof of Theorem~\ref{thm:comparison}]
We first join two six-leg diagrams along three wires. Expand the
second in the basis above, labelling its inputs \(1,2,3\). At most
two new vertices can be joined directly by
Lemma~\ref{lem:eight-vertices}. In a four-vertex tree with two
inputs at the same vertex join that vertex first. The resulting
five legs have at most seven vertices, reducible to five. We can
now join the other three vertices. If two inputs are at adjacent
vertices, join those first, reduce to six vertices, and join the
remaining two. This covers every path. A star with one input
at each outer vertex will be treated last.

For a pentagon with two inputs at the fork, first join the fork.
We are left with two five-leg diagrams joined along two wires.
If either is a forest there are at most eight vertices. Otherwise
make the attachments consecutive on each pentagon by
\eqref{eq:pent}. This creates a four-cycle, and each correction
has at most eight vertices. In every other basis pentagon the first
two single leaves are inputs, by our increasing order. Join their
adjacent vertices and reduce. The part still to be joined is a
four-vertex path. The first six hexagons also start with two
adjacent inputs and the same argument applies. If the second diagram
is an exceptional star, transpose the product and expand the other
factor. Two exceptional stars have just eight vertices together.
Thus composition closes, with common coefficients. Transpose is a
permutation of labels and trace is pairing with the identity.

For nine vertices and at most five legs, remove a vertex bearing a
leg. This leaves at most six legs and eight vertices. Reduce and
restore, then use Lemma~\ref{lem:eight-vertices} again. The same
argument now works for ten vertices on at most four legs. Closed
components and isolated edges may always be removed first. For ten
vertices on six legs remove a fork or two adjacent vertices bearing
legs if possible. These leave five legs and nine vertices or six
legs and eight vertices, respectively. Otherwise the six vertices
bearing legs are independent. Their twelve other ends fill the four
remaining vertices. Suppressing the six gives a cubic graph on four
vertices, necessarily \(K_4\), since a loop or parallel edges would
have given a short cycle. One vertex of \(K_4\) with its three
subdivisions leaves a hexagon. Use the composition just proved for
this star and hexagon.
\end{proof}

We shall also compose maps between smaller tensor powers. For
\(0\le a\le3\) define \(J_a:P^{\otimes a}\to P^{\otimes3}\) by
\begin{equation}\label{eq:padding}
 J_0(1)=C,\quad J_1(x)=x\otimes g,\quad
 J_2=\mu\tp\otimes I,\quad J_3=I,\qquad
 J_a\tp J_a=d_a I,\quad (d_a)=(n\gamma,n,\gamma,1).
\end{equation}
For \(R\in\cT_{a+b},\ S\in\cT_{b+c}\) with \(a,b,c\le3\),
viewed as maps from \(b\) to \(a\) and \(c\) to \(b\) positions,
we have
\[
          RS=\frac{J_a\tp(J_aRJ_b\tp)(J_bSJ_c\tp)J_c}{d_a d_b d_c}.
\]
Each parenthesis is in \(\cT_6\). Reduce their product before
removing \(J_a,J_c\), so at most eight vertices occur in the last
step. Thus \(RS\in\cT_{a+c}\) with matching coordinates.

\subsection{Closed contractions}
In the subsequent Gram calculations closed diagrams with fourteen
vertices occur. We give a reduction to the preceding rules.
For a pentagon with no adjacent outside neighbours the ten remaining
half-edges meet the four other vertices. Some vertex meets three
neighbours. Arrange the corresponding three attachments consecutively
on the pentagon by at most one interchange. The first two, together
with their common neighbour and the corresponding cycle vertices,
form a new pentagon. Two of its outside neighbours are adjacent, by
the third attachment. Thus \eqref{eq:pent} again gives a short cycle
with lower order corrections.

In girth at least six there must be a hexagon, since the ball of
radius three in girth seven has 22 vertices. The six outside
neighbours of the hexagon are distinct. They can be adjacent only
opposite one another on the hexagon. Their twelve free ends must
include at least three mutual edges since only two other vertices
remain. Thus the three opposite edges occur, and the last two
vertices meet alternate triples. This determines the Heawood graph.
Insert \eqref{eq:rel6} in cyclic order at this hexagon. Only the
first hexagon in the list preserves the three opposite pairs.
Its coefficient is \(125/126\). Every other term either has fewer
vertices or has a cycle of length at most five. This determines
the closed value, namely \(157036919740266730200321584/2187\).
Only diagrams of at most twelve vertices were used to find \(R_6\).

\section{Identities on the primary spaces}\label{sec:suppose}

We give the three statements about \(P\) and \(V_4^{\rm pr}\)
needed for Theorem~\ref{thm:extension}. The first gives the two
successive quotients, the second gives the initial multiplication
operators, and the third permits us to correct their commutators.
We prove them in Sections~\ref{sec:moments}--\ref{sec:rigid},
using the two algebras of Section~\ref{sec:algebra}.

\subsection{Two successive extensions}
For \(x\in S_4\) put
\(D^{[1]}_i x=\frac14\sum_{a=1}^4 L_{e_i}^{(a)}x\), with
the indicated action on the \(a\)-th position. Write
\(Y=W_3\), and let \(Y_+\subset S_3\) be the
eigenspace of \(\Omega_{12}+\Omega_{13}+\Omega_{23}\)
of eigenvalue \(73\). We use orthogonal projections in the tensor
form unless the form \(\mB\) is specified.

\begin{prop}[The moment spaces]\label{prop:quotient}
There is a functional \(\Lambda_{\le8}\) as in \eqref{eq:rad} with
\(K_3\subset K_4,\ t_i K_3\subset K_4,\ \cI\subset(K_4)\).
The natural maps give orthogonal decompositions for \(\mB\)
\[
 F_3=F_2\perp Y_+\perp Y,\qquad F_4=F_3\perp X\perp Z
\]
where \(X\subset S_4\), and \(Y_+,Y,X,Z\) are nondegenerate
for both forms. For each such summand \(A\) in degree \(d=3,4\)
there is a nonzero scalar \(\lambda_A\) such that
\begin{equation}\label{eq:bridge}
   \mB([f],x)=\lambda_A(f_d,x),\qquad x\in A,\quad f\in\cP_d .
\end{equation}
Every slice of \(X\) belongs to \(Y_+\oplus Y\), and the product
and metric on any pair of \(X\) vanish.
\end{prop}

Put \(I_i=\partial_i|_Z,\ H_i=\partial_i|_{W_5}\) and
\begin{equation}\label{eq:E}
      E_i=\pr_X D^{[1]}_i|_Z,\qquad
      B_i=\pr_{Y_+}\partial_i|_X .
\end{equation}
\begin{prop}[The ninth moment]\label{prop:nine-short}
There is an extension \(\Lambda_{\le9}\) to degree nine satisfying
\(\Lambda_{\le9}(K_4\cP_5)=0\). Define \(A_i\) by
\[
     \mB([f],A_i[g])=\Lambda_{\le9}(t_i f g)
                   \qquad(f,g\in\cP_4).
\]
Then \(A_i[X,Z]=\kappa E_i\), where \(\kappa=5/3328\), and
\([A_i,A_j][X,X]=0\).
\end{prop}

It follows directly that \(A_i\) is self-adjoint and
\(A_i[f]=[t_i f]\) for \(f\in\cP_3\). Pairing with \([g]\in F\)
gives the same value \(\Lambda_{\le9}(t_i t_j f g)\) for both
orders of \(A_i,A_j\) on such an \(f\). By \eqref{eq:bridge},
\[
 A_i[F_3,Z]=(\lambda_Z/\lambda_Y)I_i,\qquad
 A_i[Y_+,X]=(\lambda_X/\lambda_{Y_+})B_i .
\]
These give all the hypotheses in \eqref{eq:AA}.

\subsection{Two pairs of weight-two vectors}
For \(y\in Y_+\) and \(x\in X\) put
\[
       j(y)=Q_{12}y,\qquad qx=Q_{12}Q_{34}x .
\]
For \(s\in U\), let \(R_s\) denote contraction of two arguments
of a cubic with \(s\). Then \(j(y)(s,k)=(R_sy)_k\) and
\begin{equation}\label{eq:slice}
       (R_s B_i x)_k=x(s,i,k),\qquad (qx)_{st}=x(s,t).
\end{equation}
Indeed the \(Y\) part of the slice pairs to zero with \(s\).
Here \(i,k\) stand for basis vectors and \(s,t\) for arbitrary
members of \(U\). Set
\[
 D=j(Y_+)^\perp\subset U\otimes P,\qquad
 \cD=\{a\in\Sym^2 U\otimes P:
                  a(\cdot,t,\cdot)\in j(Y_+)\text{ for all }t\in U\}.
\]
In products of two pairs, label the two pairs \(01,23\). Denote
by \(\mu_{02}\) the operation which multiplies one member of each
pair using the primary product.

\begin{prop}[The pair identities]\label{prop:local}
The following assertions hold.
\begin{enumerate}
\item
The map \(q:X\to\Sym^2 U\) is injective. A tensor in \(U\otimes W_2\) is zero
if each slice in one of the last two positions is in \(j(Y_+)\).
\item
There are maps \(D'_i:Y\to Y_+\), \(b:Y\to\Sym^2U\) and an
isomorphism \(\mathsf e:Z\to\cD\) such that, writing \(\mathsf e_k\)
for a slice in the last position, we have
\begin{align}
 B_i E_a+D'_i I_a&=B_a E_i+D'_a I_i,\label{eq:diamond}\\
 d_t&=\sum_{a,b}t_{ab}(B_aE_b+D'_a I_b),\nonumber\\
 (\mathsf e_k z)_{st}&=(R_s d_t z)_k,\label{eq:ee}\\
 \mathsf e_k=qE_k+b I_k,\qquad
 \mu_{02}\mathsf e_k&=(800/4617)I_k,\qquad\mu_{02}q=0 .
 \label{eq:eb}
\end{align}
\item
Let \(u_{ij}=-u_{ji}\in Z\) satisfy
\begin{equation}\label{eq:cycles}
 \cyc I_i u_{jk}=\cyc E_i u_{jk}=0.
\end{equation}
For \(t\in U\) define \(V_t\in Z,\ J_{tj}\in X\) by
\begin{equation}\label{eq:J}
 I_j V_t=-\sum_{a,b}t_{ab}I_a u_{bj},\qquad
 J_{tj}=\sum_{a,b}t_{ab}E_a u_{bj}+E_j V_t .
\end{equation}
Then \(J_{tj}(s,r)\) is symmetric in \(s,t,r\in U\).
\end{enumerate}
\end{prop}

We verify that \(V_t\) in \eqref{eq:J} is defined. The first
cycle implies \(I_i u_{bj}-I_j u_{bi}=I_b u_{ij}\). Thus the
difference of the two orders of slicing the proposed tensor is
\(-\sum t_{ab}\partial_a I_b u_{ij}=0\), since \(t\perp W_2\).
It follows that the tensor is symmetric. All its first slices
are in \(Y\), so it belongs to \(Z\). The same argument applies
with an additional coefficient space throughout.

\section{The third and fourth symmetric powers}\label{sec:algebra}
For an operator on a tensor power put
\(\langle T\rangle_r=\ssym r T|_{S_r}\), where \(\ssym r\)
denotes the symmetric average. Write
\[
  \ZZ r=\langle\Omega_{12}\rangle_r,\qquad
  \MM r=\langle(\mu\tp\mu)_{12}\rangle_r .
\]
These are averages over all pairs. Composition includes the
symmetric projection at the intermediate positions. An operator
\(T\) on \(S_r\) is specified by \((Tx^{\otimes r},y^{\otimes r})\)
by polarization. The form on operators is \(\Tr(T^\top R)\).

We use the following observation several times. In any unital algebra
of operators matched with the one for \(\moon\) by an isomorphism,
invertibility can be tested on the reference side. The inverse is
a polynomial in the operator. Likewise polynomial identities in
the algebra can be proved on either side. We use the positive
definite invariant real form of \(\moon\) \cite{Miy} for this
purpose. No positivity on \(V\) is involved. To transfer an
identity between maps of different tensor powers we will specify
the space in which the identity is tested.

\subsection{Three inputs}
The algebra \(\cA_3=\ssym3\cT_6\ssym3\) on \(S_3\) is matched by
Theorem~\ref{thm:comparison}. For
\(a=x*x,\ b=x*y,\ c=y*y,\ t=(x,y)\) a basis \(u_i\) is given
below. The number alongside is the size of the orbit of a diagram
under the two permutations of triples.
\[
\begin{array}{r|l|r@{\qquad}r|l|r}
 i&\text{polynomial}&\#&i&\text{polynomial}&\#\\\hline
 0&(x,x)(y,y)t&9&8&t(a,c)&9\\
 1&C(a,b,c)&9&9&(y*a,y*b)&18\\
 2&(y,y)(a,b)&9&10&t^3&6\\
 3&(x*a,y*c)&9&11&C(b,b,b)&6\\
 4&C(x,x,x)C(y,y,y)&1&12&t(b,b)&18\\
 5&(y*a,x*c)&9&13&(x*b,y*b)&36\\
 6&C(x,x,y)C(x,y,y)&9&14&(x,x)(b,c)&9\\
 7&(x*b,x*c)&18&15&H_6(x,x,x,y,y,y)&18
\end{array}
\]
Indeed the first fifteen orbits account for all 175 forests.
A pentagon has two like single arguments, so \eqref{eq:pent}
applies. Differences of hexagons contribute nothing further.
Modulo \(U_6\) they come from the simple-pole remainder of the
six-point function. Symmetrizing three fields forces alternation
in the corresponding three variables of its numerator, by the
Vandermonde denominator. A multi-affine polynomial alternating
in three variables is zero. The Gram matrix \(G^{(3)}\) of the
listed tensors has rank 16 by the closed contraction rules. One
can also symmetrize the 415 diagrams and their 219 relations.
There are 26 columns and ten independent relations.

Here \(I=u_{10},\ \ZZ3=u_{12},\ \MM3=u_8\). Left multiplication
by \(u_h\), \(h=12,8\), is given by
\[
       L_{u_h}=(G^{(3)})^{-1}\big((u_i,u_hu_j)\big)_{i,j}.
\]
For these entries keep the representative of \(u_j\) fixed
and average \(u_i,u_h\). Both permutations of the triples of \(u_j\)
are absorbed into these two averages. At most fourteen vertices
occur. Applying the two matrices to \(I\) gives a basis of words
\[
 \varnothing,\ 0,\ 1,\ 00,\ 01,\ 10,\ 11,\ 000,\ 001,\ 010,\
 011,\ 100,\ 101,\ 111,\ 0000,\ 0001 ,
\]
where a new letter acts on the left and \(0,1\) mean
\(\ZZ3,\MM3\). Thus expressing \(u_i\) in this basis gives every
left multiplication matrix. As a normalization check,
\(G^{(3)}_{10,10}=\binom{n+2}3\).

We write \(D_r:S_r\to S_{r+1}\) for the split map
\[
 D_r u=\ssym{r+1}(\mu\tp\otimes I^{\otimes(r-1)})u,\qquad
 (D_r u)(x)=u(x*x,x,\ldots,x).
\]
Here \(D_r\) without a vertex bound denotes a map.

\begin{lemma}\label{lem:split}
The map \(D_3\) is injective.
\end{lemma}
\begin{proof}
Keep the split pair fixed and average the pair to be merged.
Of the six choices, one is the same pair, four meet it in one
member and one misses it. Hence
\begin{equation}\label{eq:DD}
        6D_3\tp D_3=\gamma I+4\ZZ3+u_6 .
\end{equation}
Indeed the disjoint choice gives the polynomial
\((x*x,y)(x,y*y)\). Put \(B_0=\mu\otimes I|_{S_3}\). Then
\(u_6=B_0\tp\tau B_0\), so on the real reference space
\(u_6\ge-B_0\tp B_0=-\MM3\). On \(S_2\) the eigenvalues of
\(\gamma I+4\Omega-\mu\tp\mu\) are
\(5\gamma,4\cdot899,\gamma+620/3,\gamma-28/3\), all positive.
Its compression gives a positive lower bound in \eqref{eq:DD}.
The right side belongs to \(\cA_3\), so it is invertible also on
\(V\).
\end{proof}

\subsection{Four inputs}\label{sec:four}
On \(S_4\) we need a particular algebra of contractions. We make
no assertion about the dimension of the space of all diagrams with
eight legs. In addition to left and right multiplication by
\(\ZZ4,\MM4\), denoted by \(Z_y,M_y\) and \(Z_x,M_x\), respectively,
use the operation \(\cS\) exchanging one input and one output,
averaged over the sixteen choices. Its fixed points are the fully
symmetric tensors. Indeed for any auxiliary Hermitian product on
\(P\), all transpositions are unitary on tensor powers. The sum of
the squared lengths of \(w-\tau_{ij}w\) over the exchanges is zero
when \(\cS w=w\).

\begin{prop}\label{prop:A}
There is a matched unital algebra \(\cA_4\subset\End S_4\) of
dimension 146, spanned by diagrams of at most ten vertices. It is
generated by \(\ZZ4,\MM4\) and \(c_1,c_2\) with polynomials
\[
        c_1=tC(b,b,b),\qquad c_2=t(x*b,y*b),\qquad
                    t=(x,y),\quad b=x*y .
\]
Matching preserves multiplication, transpose, trace and \(\cS\).
The trace pairing is nondegenerate.
\end{prop}

\begin{proof}
We first describe the role of the exchange operator. For \(0\le i\le4\)
let \(S^{(i)}\) average interchanges of \(i\) positions on each
side. Thus \(S^{(0)}=I,\ S^{(1)}=\cS\) and \(S^{(4)}\) is transpose.
Counting the possible changes of \(i\) under one interchange gives
\[
 16\cS S^{(i)}=(4-i)^2S^{(i+1)}+2i(4-i)S^{(i)}+i^2S^{(i-1)},
\]
with out of range terms omitted. It follows that \(16\cS\) is
diagonalizable with possible eigenvalues \(16,8,2,-2,-4\), in
this order. On the \(j\)-th space, starting with \(j=0\),
transpose acts as \((-1)^j\). We can therefore prove an identity by
applying arbitrary linear functionals on the five spaces separately.

\smallskip\noindent
\emph{Eight substitutions.}
For \(R\in\cR_6\), \(a=x,y\) and an orthonormal basis \(u_i\) of \(P\),
use the identities
\begin{equation}\label{eq:8sub}
 \sum_i R(Du_i,u_i,x,y,y,a')=0,\qquad
 (a,a')=(x,y),(y,x),
\end{equation}
where, with \(b=x*y\),
\[
 D=L_xL_{a*b},\quad L_xL_a L_b,\quad
 L_xL_aL_xL_y,\quad L_xL_aL_yL_x .
\]
These choices leave four free variables on each side and allow
both ways of multiplying \(x,y\) successively as well as their
product. They furnish all the six-variable identities we shall
use in this calculation.

Take as symbols the terms of \eqref{eq:8sub} on substituting the
415 diagrams for \(R\), the four compositions \(c_i c_j\)
(\(1\le i,j\le2\)) and
\begin{equation}\label{eq:seven}
 (x,x)^2(y,y)^2,\quad (x,x)(y,y)t^2,\quad t^4,\quad
 t^2(x*x,y*y),\quad t(x*x,y)(x,y*y),\quad c_1,\quad c_2 .
\end{equation}
Here a composition uses the average over \(4!\) wirings.
Include the terms obtained by transpose and by \(\cS\), and
on symbols of order at most eight also by \(Z_x,Z_y,M_x,M_y\).
Order is the number of cubic vertices. For instance, for two
occurrences of \(y\) with old edges \(u,v\), insert
\((u,y,i),(v,y,i)\) for \(Z_y\) and \((u,v,i),(y,y,i)\) for
\(M_y\), averaging over the six choices. Repeat on new terms.
Always contract metric edges, use \eqref{eq:short}--\eqref{eq:H4}
on short cycles and replace a pentagon with repeated arguments by
\(\Phi_5\). Collect isomorphic diagrams preserving the free labels.
One can store a diagram as an unordered list of pairs and triples,
each internal label occurring twice. Equality is tested up to
renumbering the internal labels.

Let \(E\) be the space on these symbols and \(E_0\) the part of
order at most eight. Write \(\pi:E\longrightarrow\End S_4\) for
evaluation. The operations on symbols commute with evaluation
wherever defined. We do not need to know \(\ker\pi\).

\smallskip\noindent
\emph{The five spaces.}
Denote the above eigenvalues by \(\lambda_j\).
Let \(B_j\subset E^*\) consist of the rows \(f\) satisfying
\[
 16f\cS=\lambda_j f,\qquad fS^{(4)}=(-1)^j f,\qquad
              f\bigl(\text{left side of \eqref{eq:8sub}}\bigr)=0.
\]
Thus \(B_j\) contains the pullbacks of all linear functionals
supported on the \(j\)-th eigenspace. Put
\[
 N=\{v\in E_0:f(v)=0\text{ for all } f\in B_j,\ 0\le j\le4\}.
\]
Then \(\pi N=0\), so \(Z_yN,M_yN\) also evaluate to zero.
Replace each \(B_j\) by the subspace annihilating both these
images. Repeat once more with the new \(N\). At each step the
assertion about pullbacks still holds.

Here are details of the dimension calculation in
\code{quartic_diagrams} and \code{exchange}. The symbol counts
in orders \(0,2,4,6,8,10\) are \(3,14,36,65,148,872\).
If \(B\) is the matrix of basis rows of the five spaces stacked
vertically, take the kernel of the first 266 columns to find \(N\).
For a matrix \(C\) of basis rows of \(B_j\), multiply \(C\) on the
left by a basis of the left kernel of
\([C Z_y N\ \ C M_y N]\), writing \(N\) also for its basis matrix.
This gives the following table.
\[
\begin{array}{c|rrrrr}
 \lambda_j&16&8&2&-2&-4\\\hline
 \dim B_j\text{ before \eqref{eq:8sub}}&40&101&295&329&195\\
 \dim B_j\text{ after \eqref{eq:8sub}}&34&71&206&212&119\\
 \dim B_j|_{E_0}\text{ initially}&18&23&66&46&40\\
 \dim B_j|_{E_0}\text{ after one step}&15&19&56&32&31\\
 \dim B_j|_{E_0}\text{ after two steps}&15&19&48&30&31
\end{array}
\]
The successive dimensions of \(N\) are \(73,113,123\).
In particular the final \(B|_{E_0}\) has rank 143.

\smallskip\noindent
\emph{The last three columns.}
Write \(E_1,\ldots,E_{143}\) for the first independent columns
in increasing order of the symbols of \(E_0\), identified with the
corresponding diagrams. Adjoin the following three diagrams of order
ten, \(E_{144+r}=q_r\), \(0\le r\le2\):
\[
 q_r=\sum_i\tr\bigl(L_{u_i}L_x^{4-r}L_y^r
                        L_{u_i}L_x^r L_y^{4-r}\bigr).
\]
For clarity, let \(F\) have the 146 columns \(B E_i\).
The remaining column tests are
\[
 \operatorname{rank}F=
 \operatorname{rank}[F\mid B Z_y\mid B M_y\mid B Z_x\mid B M_x
                         \mid B\cS q\mid B S^{(4)}q]=146 ,
\]
where the four multiplication maps have domain \(E_0\) and
\(q=(q_0,q_1,q_2)\). For example the last three coordinates of
\(16 B\cS q\) in \(F\) are
\[
                   \begin{pmatrix}0&1&0\\16&6&8\\0&9&8\end{pmatrix}.
\]
These are the same numbers as for the exchange of a pair in
the two strings of four letters. To check the ranks, solve on
146 independent rows of \(F\) and substitute in the other rows.
Every dependence so obtained is an identity of tensors by the
pullback property. Thus we have all the exchange and transpose
columns and the first 143 columns of the four multiplication maps.
We have not yet used independence of the tensors.

To determine the action on the last three columns, write
\(a_{ij},b_{ij}\) for the known columns of
\(Z_y,Z_x\) respectively. Left and right multiplication commute.
Consequently, for \(j\le143\),
\[
 \sum_{i>143}(a_{ij}Z_x E_i-b_{ij}Z_y E_i)
       =\sum_{i\le143}(b_{ij} Z_y E_i-a_{ij}Z_x E_i).
\]
The matrix of the six unknowns has rank six. Solve on six
independent rows. These are scalar equations with values in the
actual tensor space. Thus the answers are valid linear combinations
even before independence has been proved. Using
\(M_y Z_x=Z_x M_y,\ M_x Z_y=Z_y M_x\) in the same way gives
rank three in each case. The resulting matrices commute on opposite
sides as required.

\smallskip\noindent
\emph{All products and the lower bound.}
Set \(c_0=I\). Starting with \(c_0,c_1,c_2\), apply \(Z_y,M_y\)
successively, keeping independent coordinate columns and treating
each retained column in turn. The columns \(w c_i\) so obtained
have rank 146, where \(w\) is a word in \(\ZZ4,\MM4\).
Their transposes \(c_i w^\top\) also have rank 146. The four
compositions included at the start now give the left action of
\(c_1,c_2\) on the second basis by
\[
                  c_j(c_iw^\top)=(c_jc_i)w^\top .
\]
This proves closure under multiplication, since the first basis
consists of products of the four generators.

Finally compute \(\tr(E_i)\) by the 24 external wirings with
coefficient \(1/24\), using only closed diagrams of order at most
ten. Form the matrix with entries
\[
              (w c_i,E_j)=\tr(c_i w^\top E_j)
\]
by the left actions just found. Multiplication by the inverse
transpose of the word matrix gives the Gram matrix of the 146
diagrams. It is symmetric and has rank 146 modulo \(p_0=1000000007\).
This proves independence in both VOAs and all the assertions.
\end{proof}

\subsection{A representation of degree two}\label{sec:K}
We record the part of \(\cA_4\) that will distinguish the two
copies of a space occurring in the fourth power. Put
\begin{equation}\label{eq:smallrep}
 B_0=\begin{pmatrix}0&697\\1&0\end{pmatrix},\qquad
 D_0=\begin{pmatrix}1422&28560\\31980/697&-1422\end{pmatrix},\qquad
 G=\begin{pmatrix}1&-95/79\\-95/79&697\end{pmatrix}.
\end{equation}
There is a homomorphism \(K:\cA_4\to\operatorname{Mat}_2(\C)\)
with \(K(I)=I_2\) and
\begin{equation}\label{eq:K}
 \begin{split}
 6K(\ZZ4)&=B_0+87I_2,\qquad K(\MM4)=0,\\
 9K(c_1)&=D_0+638I_2,\qquad
 18K(c_2)=\tfrac43 D_0-3B_0+571I_2 .
 \end{split}
\end{equation}
To verify this, evaluate the 146 basis words \(wc_i\) in these
matrices. Let \(D\) be the four-row matrix of the results, in
row-major order, multiplied on the right by the inverse of the
word matrix. For each generator \(a\) the test is
\[
              D L_a=(K(a)\otimes I_2)D,\qquad
                         GK(a)=K(a)\et G .
\]
The two equalities follow by substitution, with \(L_a\) from
Proposition~\ref{prop:A}. They imply multiplicativity and
\(GK(R)=K(R^\top)\et G\) for every \(R\), since the four
generators are self-adjoint.

\section{A functional on polynomials of degree at most eight}\label{sec:moments}
We now prove Proposition~\ref{prop:quotient}. We write \(m_r\)
for the tensor representing the degree \(r\) part of the functional.
The first task is to make the defining equations of an Ising
vector vanish under the functional with sufficiently many polynomial
multipliers.

\subsection{Projection of the powers of an Ising vector}
Choose an Ising vector \(\omega/48+p\) in \(\moon\), for example
a member of a Virasoro frame \cite{DMZ,Miy,LYf}. For \(0\le r\le6\)
project \(p^{\otimes r}\) orthogonally onto \(\cT_r\) and take
its image under matching. This defines \(m_r\in S_r\), since
matching and projection commute with permutations. In particular
\[
 m_0=1,\quad m_1=0,\quad m_2=\rho g/n,\qquad
                          m_3=h\rho C/(n\gamma).
\]
At degree seven we need only the transposes of the two contractions
in \eqref{eq:primary-axis}. Use the subspace
\begin{equation}\label{eq:seven-test}
 L_7=\ssym7\big(g\otimes\cT_5+
                  (\mu\tp\otimes I^{\otimes5})\cT_6\big)
             \subset S_7 .
\end{equation}
It has a common nonsingular Gram matrix by the following small
calculation. Define \(m_7\) by projection onto this subspace and
matching. No comparison of all seven-point functions is required.

For explicit coordinates put \(y=x*x,\ z=x*y,\ a=(x,x),\
b=(x,y),\ c=(y,y),\ d=(y,z)\). The lists in the following table
are polynomials representing fully symmetric tensors.
\[
\begin{array}{c|l}
 r&\text{basis}\\\hline
 2&a\\
 3&b\\
 4&a^2,\ c\\
 5&ab,\ d\\
 6&a^3,\ ac,\ b^2,\ C(y,y,y),\ (z,z),\ H_6(x,x,x,x,x,x)\\
 7&a^2b,\ bc,\ ad,\ C(z,y,y),\ (x*z,z),\ H_6(x,x,x,x,x,y)
\end{array}
\]
Indeed, after symmetrization every pentagon in the preceding bases
has two equal single arguments, also after splitting one leg. List
the remaining forests and the hexagon. In degree seven each forest
has an edge component or a fork, so is obtained in \eqref{eq:seven-test}.
For representatives \(w_i\) before symmetrization take
\[
 G_{ij}=\frac1{r!}\sum_{\sigma\in\sg_r}(w_i,\sigma w_j),
              \qquad b_i=(w_i,p^{\otimes r}).
\]
The ranks are \(1,1,2,2,6,6\) by the closed contraction rules.
The coefficients are \(G^{-1}b\). Pruning a forest of order \(v\)
gives \(h^v\rho^{(r-v)/2}\). The two remaining entries are
\(H=\Tr L_p^6\) and \(hH\). Indeed \(L_p p=hp\), and on \(p^\perp\)
in \(P\) the eigenvalues are \(-1/24,11/24,1/48\) by
\eqref{eq:ising-spectrum}, since \(R_{\omega/48+p}=L_p+I/24\)
there. Dimension, \(\Tr L_p=0,\ \Tr L_p^2=\gamma\rho\) give
multiplicities \(96255,4371,96256\), so \(H=8608943893/95551488\).

\begin{lemma}\label{lem:lower}
For \(2\le r\le7\) we have
\begin{equation}\label{eq:lower}
           g\tp_{12}m_r=\rho m_{r-2},\qquad
                   \mu_{12}m_r=h m_{r-1}.
\end{equation}
Every scalar coordinate of the singular-vector equation in
\eqref{eq:ising} belongs to \(K_3\).
\end{lemma}
\begin{proof}
Both contractions land in the corresponding smaller spaces by
Theorem~\ref{thm:comparison}, since at most eight vertices occur.
Pair with a diagram in that smaller space and transpose the
contraction. The symmetrized test belongs to the projection space
by definition, including when \(r=7\). Thus in \(\moon\) we may
replace the projected power by the actual power of \(p\).
Now use \eqref{eq:primary-axis} and nondegeneracy.

Test the singular state by a word of modes as in Lemma~\ref{lem:span}
with \(a\le3\) primary inputs. Its degree \(b\) coefficient in \(q\)
is a tensor \(T_b\in\cT_{a+b}\) common to both VOAs. Indeed moving
the modes across the form gives vacuum functions with at most six
primary inputs. Multiplication by a monomial of degree \(c\le3\)
requires the identity
\[
                  \sum_{b=0}^3 T_b\mathbin{\lrcorner_b}m_{b+c}=0
                            \quad\text{in }\cT_{a+c}.
\]
Here \(b\) positions are contracted. Membership follows from
\eqref{eq:padding}. Pair the sum with a diagram in \(\cT_{a+c}\).
Moving the contraction to the test side gives, again by
\eqref{eq:padding}, a test in \(\cT_{b+c}\). Hence in \(\moon\)
the projected power may again be replaced by \(p^{\otimes(b+c)}\).
The sum is zero there by the singular-vector equation. Matching
and nondegeneracy give the assertion, since the words used span
\(V_6\).
\end{proof}

\subsection{The cubic quotient}
Within products of total degree at most seven, \eqref{eq:lower}
allows us to replace \(1\) by \((q,q)/\rho\) and a positive degree
form \(u\in S_r\) by \(D_r u/h\), provided the new degree stays
within the bound. Indeed their differences are multiples of the
quadratic equations. Thus \(F_2,F_3\) have homogeneous
representatives in \(S_2,S_3\), and one may test against homogeneous
representatives on the other side as well.

On \(S_2\) the operator \(m_4\) is invertible. In fact write
\(m_4(x)=\alpha a^2+\beta c\) in the table above, so
\[
 \frac n3\begin{pmatrix} n+2&2\gamma\\2\gamma&\gamma^2+1798\gamma\end{pmatrix}
 \binom{\alpha}{\beta}=\binom{\rho^2}{h^2\rho}.
\]
The operator is
\(\big(\alpha(gg\tp+2I)+\beta(\mu\tp\mu+2\Omega)\big)/3\),
nonzero on each of the four spaces by \eqref{eq:om-table}.
Thus \(F_2=S_2\), and \(K_2\) consists of the span of the quadratic
equations. In particular \(K_2\subset K_3\).

Let \(T_3\) be the operator \(m_6\) on \(S_3\).
We identify \(F_3=S_3/\ker T_3\) with \(\pi S_3\), where
\(\pi\) is the spectral projection onto the nonzero part of \(T_3\).
Here are the calculations justifying the identification.
The operator \(T_3\) is real and self-adjoint on the reference
space and belongs to \(\cA_3\), so is diagonalizable also for \(V\).
In the basis \(u_i\) its coordinates are
\[
              (G^{(3)})^{-1}\big((u_i,p^{\otimes6})\big)_i ,
\]
by the same pruning rule. For \(A=T_3,\ZZ3\), compute
\(I,A,\ldots\) by left multiplication until the first dependence,
of degrees 7 and 11 respectively. For the monic dependence \(f\)
and a simple root \(b\), use
\(h_b(A)/h_b(b)\), \(h_b(t)=f(t)/(t-b)\), for the projector.
Subtract the zero projector for \(T_3\) from \(I\) to obtain
\(\pi\). Taking trace by row 10 of \(G^{(3)}\) gives
\(\Tr\pi=1146137035400435\). The following are the entries needed
for the specified eigenspaces of \(\ZZ3\). Verify the last column
by multiplying the projector by \(T_3\).
\begin{equation}\label{eq:third}
\begin{array}{c|r|r|r}
 &\ZZ3&\text{dimension}& T_3\\\hline
 Y_+&73/3 &36173193327999 &23/109225499755806720\\
 &41/3&125510727015275 &0\\
 Y&-7/3&1109944460516150 &51/8325410314720378880
\end{array}
\end{equation}

For either nonzero entry let \(p'\) be the corresponding projector.
Then \(g^\top_{12}p'=\mu_{12}p'=0\). These are identities in
\(\cT_4,\cT_5\). For a direct check, adjoin a metric to each of
the six four-leg diagrams or split a given leg in each of the 26
five-leg diagrams. The pairing of every resulting six-leg diagram
with \(p'\) is zero. Also the last eigenspace is \(W_3\).
Indeed on the real reference space \(\ell\) is the least pair
eigenvalue on symmetric tensors, so an eigenvector with average
\(\ell\) has every pair eigenvalue \(\ell\). The identity
\((\Omega_{12}-\ell I)p'=0\) for this projector transfers in
\(\cT_6\). The reverse inclusion is immediate.

The inclusion of \(F_2\) is represented by \(\pi D_2/h\). Both
spaces \(Y_+,Y\) are orthogonal to it in the tensor form and
in \(\mB\), since \(D_2\tp\) kills them and \(T_3\) acts by
scalars there. Adding dimensions gives
\[
                       F_3=F_2\perp Y_+\perp Y .
\]
The same argument gives \eqref{eq:bridge} in degree three.

\subsection{The eighth moment}
We no longer start with a projection. Instead we ask that the
two quadratic equations and the kernel of the third moment pairing
remain relations when tested in degree eight. Write \(T=m_8\)
as an operator on \(S_4\) and put
\[
 G_2:S_2\longrightarrow S_4,\quad u\longmapsto\ssym4(g\otimes u),
 \qquad \widehat a=\ssym4(I\otimes a)|_{S_4}\quad(a\in\cA_3).
\]
Seek \(T\in\cA_4\) with \(\cS T=T\) satisfying
\begin{equation}\label{eq:m8}
 \MM4 T=h(D_3\otimes I)m_7,\qquad
 G_2G_2\tp T=\rho(G_2\otimes I)m_6,\qquad
                        \widehat{I-\pi}\,T=0.
\end{equation}
Group the moments on the right as \(3+4\) and \(2+4\).

\begin{calculation}\label{calc:m8}
The fixed space of \(\cS\) in \(\cA_4\) has dimension 16.
The three equations \eqref{eq:m8} have cumulative ranks
\(12,14,16\) there and have a common solution.
\end{calculation}
\begin{proof}
All terms are obtained by the construction of
Proposition~\ref{prop:A}. Adjoin a through edge to the cubic
basis to form \(\widehat a\). For \(G_2G_2\tp\) use one edge
of each colour and two through edges. To compute the first
right side choose one of seven legs of a representative of \(m_7\)
to split into two \(y\)'s. Colour two of the other six legs \(y\)
and the rest \(x\), averaging over \(7\binom62=105\) choices.
For the second adjoin a \(y\) edge and average the \(\binom62=15\)
choices of two further \(y\)'s.

Let \(N\) be a basis matrix of \(\ker(\cS-I)\) in the 146
coordinates and \(d,b\) the two columns before the factors
\(h,\rho\). The full test, including the consistency column, is
\[
 \left(\begin{array}{c|c}
  L_{\MM4}N&hd\\
  L_{G_2G_2\tp}N&\rho b\\
  L_{\widehat{I-\pi}}N&0
 \end{array}\right).
\]
Taking the first 146, 292 and 438 rows gives ranks \(12,14,16\)
both with and without the last column. Solve on sixteen independent
rows and multiply by \(N\) to get \(T\). As a check \(\Tr T=\rho^4\).
\end{proof}

\begin{lemma}\label{lem:inclusion}
The identities \eqref{eq:lower} hold for \(r=8\), and \(I-\pi\)
kills \(m_8\) on each triple. Thus
\(\Lambda_{\le8}(K_3\cP_5)=0\). In particular \(K_3\subset K_4\),
\(t_iK_3\subset K_4\) and \(\cI\subset(K_4)\).
\end{lemma}
\begin{proof}
We must remove the averages in \eqref{eq:m8}. Let \(B_k\) send
entries indexed by \(k\)-subsets of an \(N\)-set to their sums
inside each \((k+1)\)-subset. Counting entries gives
\[
             B_k\tp B_k-B_{k-1}B_{k-1}\tp=(N-2k)I .
\]
Thus \(B_k\) is injective for \(N>2k\), first over the reals by
taking the ordinary inner product, hence also on complex
vector-valued entries. Since the tensor is fully symmetric, the
first equation of \eqref{eq:m8} holds on every four-subset of the
eight positions. Up to a common factor it sums the entries
\[
           (\mu\tp\mu)_{ij}m_8-h(\mu\tp)_{ij}m_7
\]
over pairs in that subset. Here a split places its outputs at
\(i,j\). The sum map \(B_3B_2/2\) is injective. Cancel \(\mu\tp\)
using \(\mu\mu\tp=\gamma I\). Likewise cancel \(g\) using
\(g\tp g=n\), and apply \(B_3\) alone to the last equation.

Each \(f\in K_3\) can now be made homogeneous of degree three by
the quadratic replacements, without changing its pairing with
any multiplier of degree at most five. Raise the multiplier in
the same way to degree five. The cubic representative is in
\(\ker T_3=\im(I-\pi)\), so the triple assertion gives zero.
This proves the stated inclusions by Lemma~\ref{lem:lower}.
\end{proof}

\subsection{The two new summands}
Let \(q_j\) denote the spectral projections of \(T\) in the following
table. The labels are used only as indices. Put \(X=q_{21}S_4\),
\(Z'=q_{34}S_4\). We shall show that \(Z'=Z\).
\begin{equation}\label{eq:eight}
\begin{array}{r|r|r}
 j&\lambda_j&\Tr q_j\\\hline
 0&0&14978977756420843620\\
 1&20287315/29359814334360846336&1\\
 2&8089537/1078973176787761102848&196883\\
 4&4181/19573209556240564224&842609326\\
 5&1626535/30690792584185204703232&18538750076\\
 9&215/117439257337443385344&36173193327999\\
 14&31/155949149309884170240&1109944460516150\\
 21&19/2007508672434929664000&251098487132187500\\
 34&1/51151320973642007838720&47377503606648784400
\end{array}
\end{equation}
For this calculation form \(W=(I,T,\ldots,T^8)\) and
\(C_{kj}=\lambda_j^k\), \(0\le k\le8\). The columns
\(q_j\) of \(W(C\et)^{-1}\) satisfy \(Tq_j=\lambda_jq_j\)
by multiplication in \(\cA_4\), and their traces give the last
column. They sum to \(I\) and are self-adjoint polynomials in \(T\).
Since the \(\lambda_j\) are distinct, these checks prove the
table, including diagonalizability. We write
\(\lambda_X=\lambda_{21},\ \lambda_Z=\lambda_{34}\).

\begin{lemma}\label{lem:blocks}
Let \(s=3\ZZ4,\ f(t)=t^2-87t+1718\). The spaces
\(\ker f(s)\) and \(\ker(s+7I)\) on \(S_4\) are the images of
central self-adjoint idempotents \(z_*,q_{34}\), respectively.
The corresponding ideals have dimensions four and one, and \(K\)
identifies the first with \(\operatorname{Mat}_2(\C)\). We have
\(q_{21}\in z_*\cA_4\) and
\begin{equation}\label{eq:line}
 K(q_{21})=\xi x\et/d_*,\qquad
 x=\binom{47}{221},\quad \xi=G^{-1}x,\quad
 d_*=x\et G^{-1}x=25517/11 .
\end{equation}
\end{lemma}
\begin{proof}
In the left regular representation \(\ker f(L_s)\) has dimension
four. Take a basis matrix \(N\) and the matrix \(D\) for \(K\)
from Section~\ref{sec:K}. The matrix \(DN\) has rank four.
With \(B=N(DN)^{-1}\), the coordinate checks are
\[
 z_*=B(1,0,0,1)\et,\quad z_*^\top=z_*,\quad
 BDq_{21}=q_{21},\quad
 Dq_{21}=\operatorname{vec}(\xi x\et/d_*).
\]
Here \(\operatorname{vec}\) lists the rows in order.
The kernel of \(L_s+7I\) has dimension one and contains \(q_{34}\).
For both \(u=z_*,q_{34}\), multiplying by each of
\(\ZZ4,\MM4,c_1,c_2\) on the left and on the right gives equal
columns. These are all the tests, using \eqref{eq:K} and
Proposition~\ref{prop:A}.

The first regular kernel is a right ideal. On it \(z_*\) acts
by the identity by injectivity of \(K\) there. This proves
idempotence and identifies the ideal. The second is spanned by
\(q_{34}\), and commutation with the generators gives centrality.
The ideals are orthogonal since the polynomials are coprime.
For either polynomial \(a\) and idempotent \(u\), left multiplication
by \(a(s)\) on the complementary ideal is injective, hence invertible.
Apply the inverse to its unit \(I-u\). Thus \(a(s)\) is invertible
on \((I-u)S_4\), proving the asserted kernels on \(S_4\).
\end{proof}

Use the matrix units to write \(z_*S_4=\C^2\otimes E\). The
tensor form is \(G\) times a nondegenerate symmetric form on \(E\).
Indeed, for fixed vectors of \(E\) let \(H\) be the two-by-two
matrix of their pairings in the two copies. The transpose rule for
\(K\) says \(M\et H=HG^{-1}M\et G\) for every \(M\).
Thus \(HG^{-1}\) is scalar. This scalar gives the form on \(E\).
Let \(\iota_\alpha\) insert \(G^{-1}\ve_\alpha\) in the first
factor for the coordinate columns \(\ve_\alpha\), and put
\(\iota=47\iota_1+221\iota_2\). Then
\begin{equation}\label{eq:iota}
\begin{split}
 \iota_\alpha\tp\iota_\beta&=(G^{-1})_{\alpha\beta}I_E,\qquad
 \iota E=X,\qquad \iota\tp\iota=d_*I_E,\\
 a\iota_\alpha&=\sum_\beta K(a)_{\alpha\beta}\iota_\beta
                        \quad(a=a\tp\in\cA_4).
\end{split}
\end{equation}

\subsection{The metric and product on two positions}\label{sec:cut}
\begin{lemma}\label{lem:cutpair}
The metric contraction and the product on any pair vanish on
\(z_*S_4\) and on \(Z'\).
\end{lemma}
\begin{proof}
Both \(G_2G_2\tp\) and \(\MM4\) belong to \(\cA_4\).
Their ranks are at most \(\dim S_2\) and \(n\dim S_2\), respectively.
By Lemma~\ref{lem:blocks}, any element of \(\cA_4\) acting
nontrivially on either of the two summands has rank at least
\(\dim E=\Tr q_{21}>n\dim S_2\). Thus both operators are zero
on these summands. Since \(G_2\) is multiplication by a nonzero
quadratic polynomial, it is injective, proving the metric assertion.

Put \(J=(\mu\otimes I\otimes I)|_{S_4}:S_4\to P\otimes S_2\).
We must justify passing from \(J\tp J=\MM4\) to \(J\).
Write \(\Pi=(I+\tau_{23})/2\) on \(P^{\otimes3}\) and
\(A=I\otimes\mu\) on \(P\otimes S_2\). On this space
\[
        6JJ\tp=\gamma I+4\Pi\tau_{12}\Omega_{12}+A\tp\tau A.
\]
Indeed, after splitting the first factor, the pair to be multiplied
can agree with the split pair, meet it once, or be disjoint from it.
In the middle case \(a\otimes b\otimes c\) gives
\(\sum_i(e_i*b)\otimes(e_i*a)\otimes c\) before averaging, with
\(b,c\) taken symmetrically. Since \(\tau AJ=AJ\), we obtain
\[
  (\gamma I+4\Pi\tau_{12}\Omega_{12}+A\tp A)J=6J\MM4 .
\]
The operator in parentheses belongs to \(\Pi\cT_6\Pi\).
On the positive real form for \(\moon\), it is bounded below by
\((\gamma-4\cdot845/3)I=(10478/3)I\) by \eqref{eq:om-table}.
Its inverse transfers by Theorem~\ref{thm:comparison}. Thus
\(J\) vanishes on both summands, as required.
\end{proof}

\subsection{The fourth quotient}
By \eqref{eq:lower} through order eight every class in \(F_4\)
has a homogeneous representative. We use the unique representative
in \((I-q_0)S_4\), with \(\mB(x,y)=(Tx,y)\) there. The inclusion
of \(F_3\) is represented by \((I-q_0)D_3/h\) on \(\pi S_3\).
It is injective since \(K_4\cap\cP_3=K_3\). By Lemma~\ref{lem:cutpair}
the product and metric kill any pair of \(X,Z'\), and so
\(D_3^\top X=D_3^\top Z'=0\). Hence \(X,Z'\) are orthogonal to
\(F_3\) for \(\mB\). Their dimensions and \(\Tr\pi\) add to the
sum of the eight nonzero ranks in \eqref{eq:eight}, giving
\[
          F_4=F_3\perp X\perp Z',\qquad
                  \dim F_4=47629748230816372335 .
\]
The formula \eqref{eq:bridge} follows for \(X,Z'\) from the
orthogonality to lower degrees and the eigenvalues of \(T\).

The slices of both \(X,Z'\) lie in \(Y_+\oplus Y\). Indeed each
slice belongs to \(\pi S_3\) by Lemma~\ref{lem:inclusion} applied
to the corresponding triple of \(T\). It is orthogonal in the
tensor form to \(D_2S_2\) by vanishing of the product. Within
\(\pi S_3\) this leaves just \(Y_+\oplus Y\), by the dimension
of \(\pi D_2 S_2\) and the cubic decomposition. To finish
Proposition~\ref{prop:quotient} it remains to identify \(Z'\)
with the kernel defined by the normal product.

\subsection{Operators on three positions}\label{sec:trip}
We record a useful way of applying relations in the algebra
\(\cT_6\) on three ordered positions. The tensor being acted
upon may have additional factors. For any linear functional
\(l\) on the whole space, define \(h_l(v)\in\cT_6\) by
\[
 \Tr(D^\top h_l(v))=l((D^\top\otimes I)v),\qquad D\in\cT_6 .
\]
The trace form is nondegenerate. Replacing \(D\) by \(R^\top D\)
gives \(h_l((R\otimes I)v)=R h_l(v)\). Taking \(D=I\) shows
that the maps \(h_l\) separate vectors. Thus any implication
between homogeneous linear equations in these operators can be
proved in the left regular representation. Use the same \(l\)
for all the unknown vectors in a system.

We give the small matrices used below. Let \(s,t,r\) be left
multiplication by \((01),(12),\Omega_{01}\). For a generator \(u\)
the matrix is \(G^{-1}(\Tr(D_i^\top uD_j))_{ij}\), with \(D_i\)
the six-leg basis and \(G\) its Gram matrix. If \(p_i\) are the
spectral projections of \(r\) in the order
\[
 \gamma,\quad899,\quad845/3,\quad155/3,\quad-7/3,\quad-1/3,
\]
their ranks are \(6,26,30,40,39,55\). Take in \(\im p_i\)
the eigenspace of \(p_itp_i\) for each entry in the middle
column. For the star use \(p_itr tp_i\), and in the last row
impose \(t=-I\) on the vector itself.
\begin{equation}\label{eq:triples}
\begin{array}{c|l|c}
 i&\text{eigenvalues}&\text{sizes}\\ \hline
 2& 1/13858,\ 1,\ -7/13858 &6,1,4\\
 2& -5/82,\ 2697/13858,\ 155/13858 &4,6,5\\
 4& 2/3,\ 13/54,\ -1/2,\ -1/18 &4,3,5,3\\
 5& 1,\ (-5/6)^* &1,2\\
 6& -1 &1
\end{array}
\end{equation}
Here and below number the thirteen entries by rows starting
with 1. To reproduce the table, start with a basis matrix \(C\)
of the indicated eigenspace. Successively translate the matrices
retained so far by \(s,t,r\), adjoining a whole translate whenever
the column rank increases. The number of matrices so obtained is
the indicated size \(d\). With \(e\) columns in \(C\), their
concatenation \(H\) has rank \(de\). Solve
\(uH=H(M_u\otimes I_e)\) on the first column of each translate
and check it on all the columns, for \(u=s,t,r\). The juxtaposition
of the thirteen matrices \(H\) has rank 196 and is square.
Here \(e=d\) except in the last entry, where \(e=2\).
These tests justify using \(M_s,M_t,M_r\), again denoted by
\(s,t,r\). No decomposition theorem for \(P^{\otimes3}\) is needed.

\begin{lemma}\label{lem:jmove}
On \(Q_{ab}Y_+\), with the remaining position denoted by \(k\),
\begin{equation}\label{eq:jmove}
 \Omega_{ak}=-\tfrac43I-\tau_{ak}+13\tau_{bk},
 \qquad Q_{ak}=\tfrac{13}{54}\tau_{bk}.
\end{equation}
The projections of types \(1,2,3\) on \(a,k\) vanish there.
\end{lemma}
\begin{proof}
Take \((a,b,k)=(0,1,2)\). Set \(R=trt\) and \(T=tst\).
The simultaneous kernel of \(s-I,t-I,r+R+sRs-73I\)
is zero except in entry 8 of \eqref{eq:triples}, where it is
a line. For a generator \(v\) of this line put \(u=p_4v\).
In this three by three calculation
\[
 (3R+4I+3T)u=39tu,\quad 54tp_4tu=13tu,\quad
 tp_jtu=0\quad(1\leq j\leq3).
\]
This gives the assertions by the separating maps.
\end{proof}

\subsection{Splitting the four positions into pairs}\label{sec:ordered}
We use four positions \(0,1,2,3\). For a pair \(e\) write
\(\bar e\) for its complement and \([e]\) for the partition
\(\{e,\bar e\}\). Suppose first that \(x\in X\) or \(x\in Z'\).
Put
\[
 R_e=\Omega_e,\qquad m_e=Q_ex,\qquad
 n_{[e]}=Q_eQ_{\bar e}x,\qquad m=\sum_e m_e,\quad n'=\sum_p n_p ,
\]
where \(p\) runs over the three partitions. By the slice property,
\(Q_e Y=0\) on a triple and Lemma~\ref{lem:jmove} give
\begin{equation}\label{eq:pairmoves}
\begin{split}
 R_ex&=\ell x+54m_e,\qquad R_em_e=\tfrac{155}3m_e,\\
 R_em_{\bar e}&=\ell m_{\bar e}+54n_{[e]},\\
 R_em_f&=-\tfrac43m_f-m_{e\triangle f}+13m_e
                  \qquad (|e\cap f|=1).
\end{split}
\end{equation}
Indeed in the last line it suffices to apply \eqref{eq:jmove}
to the three positions in \(e\cup f\). Summing over \(f\) gives
\begin{equation}\label{eq:msum}
 R_e m=\ell m+106m_e+54n_{[e]}.
\end{equation}

\begin{lemma}\label{lem:rec}
We have \(Z'=Z=W_4\). If \(u\in U\otimes W_2\) has all its
one-position slices in the last two positions in \(j(Y_+)\),
then \(u=0\). The map \(q=Q_{01}Q_{23}|_X\) is injective.
\end{lemma}
\begin{proof}
For \(x\in Z'\), \(54m=6(\ZZ4-\ell I)x=0\).
By \eqref{eq:msum}, \((106I+54Q_{\bar e})m_e=0\).
Since \(Q_{\bar e}\) is a projection, \(m_e=0\) for every \(e\).
The reverse inclusion follows from
\(Z'=\ker(\ZZ4-\ell I)\).

For the second assertion place the first pair of \(u\) in
positions \(e\), and denote the six resulting tensors by \(u_e\).
They satisfy the last three rules of \eqref{eq:pairmoves}
with \(u_e\) in place of \(m_e\) and \(n_{[e]}=0\).
Consequently for \(v=\sum_e u_e\) we have
\((R_e-\ell I)v=106u_e\) and \(3\ZZ4v=46v\).
But \(3\ZZ4-46I\) has left regular rank 146 in \(\cA_4\).
Thus \(v=0\), whence all \(u_e=0\).

For the last assertion it is convenient to write \(x=\iota\)
as a map on \(E\), and to use the same convention for \(m_e,n_p\).
Use row coordinates relative to \(\iota_1,\iota_2\). Then
\begin{equation}\label{eq:fourrelation}
 x=(47,221),\qquad m=(92,1020),\qquad
 44x-24m+27n'=0.
\end{equation}
For clarity, put \(D=\ssym4R_{01}R_{23}\ssym4\).
The two matrices read off in \(\cA_4\) are
\[
 6K(\ZZ4)=\begin{pmatrix}87&697\\1&87\end{pmatrix},
 \qquad 9K(D)=\begin{pmatrix}-58&58361\\1201/17&7526\end{pmatrix}.
\]
Thus \(54m=6x(K(\ZZ4)-\ell I)\), and
\(27n'=x(K(D)-2\ell K(\ZZ4)+\ell^2 I)/36=(140,14756)\).
Here the metric and product terms drop out on the disjoint
pairs. If \(q\iota a=0\), then \(n_p a=0\) for each \(p\)
by permutation. The two independent rows \(x,m\) in
\eqref{eq:fourrelation} give \(a=0\).
\end{proof}

This completes the proof of Proposition~\ref{prop:quotient}
and of Proposition~\ref{prop:local}(1).

\begin{lemma}\label{lem:ninepositions}
The ten maps \(x,m_e,n_p\) are stable under permutations and
all \(R_e\) in the sense that their span is stable. In addition
to \eqref{eq:pairmoves} we have \(R_en_{[e]}=(155/3)n_{[e]}\)
and, for \(p,q,[e]\) distinct,
\begin{equation}\label{eq:np}
 R_en_p=\tfrac{28}9m_e-3n_{[e]}-\tfrac43 n_p-n_q.
\end{equation}
In particular \(\mu_{02}q=0\) on \(X\).
\end{lemma}
\begin{proof}
Apply \(R_e\) to \eqref{eq:fourrelation} and use
\eqref{eq:msum}. This gives
\[
 R_e(n_p+n_q)=\tfrac{56}9m_e-6n_{[e]}+\ell(n_p+n_q).
\]
It remains to find \(R_e(n_p-n_q)\). Take \(e=01\) and
use the triple \(012\). In the tests of \eqref{eq:triples}
the vector \(u=m_{23}\) satisfies
\[
 su=u,\qquad (r+\tfrac43 I+s)tu=13m_{01}.
\]
By Lemma~\ref{lem:jmove} and its proof the right side is supported
only in entry 8. The entries with \(845/3\) in the spectrum of
\(r\) are \(1,4,5,6,7,9\). In each the two matrices
\(s-I,(3r+4I+3s)t\) have zero common kernel, by substitution
in \eqref{eq:triples}. Hence \(u\) vanishes in all these tests.
Both \(n_p,n_q\) are obtained by permuting \(u\) in the triple
and applying a pair projection there. They vanish in the same
tests. Their difference is alternating in \(0,1\), so \(r\)
acts on it as \(-1/3\). This proves \eqref{eq:np}.

The formulas also show that
\((3R_e-155I)(3R_e+7I)(3R_e+I)=0\) on the span.
Indeed, modulo the \(155/3\)-eigenvectors \(m_e,n_{[e]}\),
the terms in interchanged pairs have diagonal coefficient
\(-4/3\) and off-diagonal coefficient \(-1\), and the
remaining terms have eigenvalue \(\ell\). Thus the projections
\(P_1,P_2\) of \eqref{eq:om-table} vanish on any pair, proving
the last assertion as well.
\end{proof}

\section{Five positions}\label{sec:words5}

We shall extend multiplication by a coordinate from degree three
to degree four. The natural map going up one degree is obtained
by splitting a position by the transpose of the product on \(P\).
The results on three and four positions give most of the relations
on these maps. We need one more relation in the case of \(Z\).

\subsection{A relation on two vectors}
Number the positions from 0 to 4. For \(z\in Z\) put
\[
 s_{ij}(z)(v_0,\ldots,v_4)
 =z(v_i*v_j,v_k,v_l,v_m),\qquad
 \{k,l,m\}=\{0,\ldots,4\}\setminus\{i,j\}.
\]
Put \(f_0=s_{01}\) and successively apply
\(\Omega_{02},\Omega_{03},\Omega_{04},\Omega_{01}\) to obtain
\(f_1,\ldots,f_4\). For \(1\le i\le4\) let \(F_{ji}\) be the
value of \(f_j(z)\) with \(a\) in positions \(0,i\) and \(y\) in
the other three positions.

\begin{lemma}\label{lem:short5}
For \(a,y\in P\) we have \(\sum_{j,i}c_{ji}F_{ji}=0\), where
\begin{equation}\label{eq:wordrow}
 (c_{ji})=
 \begin{pmatrix}
 105&-105&0&0\\
 70&0&-70&0\\
 84&0&-63&-21\\
 90&0&-117&27\\
 0&27&-27&0
 \end{pmatrix}.
\end{equation}
\end{lemma}

\begin{proof}
Write \(x\) four times for contraction with \(z\). Thus an identity
in two of the \(x\)'s may use the fact that the corresponding pair
belongs to \(W_2\). This notation does not require \(z\) to be a sum
of fourth powers of vectors satisfying the pair relations.
Put \(r_i=x*v_i,\ t_i=(x,v_i)\). In order, the five forms before
specializing the \(v_i\)'s are
\begin{align*}
 &(v_0,r_1)t_2t_3t_4,\qquad
 (v_0,r_1*r_2)t_3t_4,\qquad
 (v_0*r_3,r_1*r_2)t_4,\\
 &(v_0*r_4,(r_1*r_2)*r_3),\qquad
 H_6(v_1,x,r_2,r_3,r_4,v_0).
\end{align*}
Indeed \(\Omega_{0i}\) replaces \(v_0,v_i\) by \(e_b*v_0,e_b*v_i\)
and sums over \(b\).

We give the calculation. Set \(r=x*y,\ s=x*a\). Substitute
\((y,a,x,r,r,s)\) for the six arguments of \(27R_6\) of
Section~\ref{sec:six}. The result is the left side of
\eqref{eq:wordrow} contracted with the \(F_{ji}\). Here are details
for making the substitution. In addition to the short cycle
formulas use
\begin{equation}\label{eq:movement}
 (x,x)=0,\quad x*x=0,\quad L_x^2=\ell x(x,-),\quad
 [L_x,L_{x*u}]=\tfrac13\big((x*u)(x,-)-x(x*u,-)\big).
\end{equation}
The first three follow from the pair type. We prove the last
identity directly in the VOA. In the same convention
\(x_jx=0\) for \(j\ge-1\), by the definition of \(W_2\),
skew symmetry and the first two identities. Hence the modes of
the two occurrences of \(x\) commute. On applying the modes
2 and 3 of \(x_{-1}x\) to \(u\), normal ordering gives
\[
 0=2x_0(xu)+2(x,u)L(-1)x,\qquad 0=x(xu)+2(x,u)x .
\]
It follows that
\([x_1,(xu)_1]=(x_0(xu))_2+(x(xu))_1=0\).
On \(B\) this says that \(R_x\) commutes with \(R_{x*u}\).
Taking the primary component on \(P\) gives the last equality
of \eqref{eq:movement}.

We include the collection of terms. If \(b=r\) or \(s\), put
\[
 J(b;u_1,\ldots,u_m)=\Tr([L_x,L_b]D)
              =\tfrac13\{(x,Db)-(b,Dx)\},\qquad
 D=L_{u_1}\cdots L_{u_m}.
\]
After the substitution the hexagon part of \(R_6\) is
\[
 H_6(y,a,r,x,r,s)-H_6(y,a,x,r,s,r).
\]
Move \(L_x\) to the right in both traces and reverse their order.
This gives \(F_{42}-F_{43}\) plus
\[
 \begin{split}
 B={}&J(r;s,y,a,r)+J(s;y,a,r,r)\\
     &-J(r;s,r,y,a)-J(s;r,y,a,r)-J(r;y,a,r,s).
 \end{split}
\]
For a pentagon subtract \(\Phi_5\) first. The alternating part
is zero if there are two \(r\)'s. Otherwise the fork contains
one \(r\). If the fork is \(x*r\) use \(x*r=\ell(x,y)x\).
We may thus put \(x,r\) first, with the sign of the permutation.
For the remaining triple \(u\),
\[
 2(\Alt H_5)(x,r,u)=J(r;u)-\Phi_5(x,r,u)+\Phi_5(r,x,u).
\]
Only trees and their products remain.

Write \(A\) for the sum of the forest and pentagon terms of \(R_6\)
after this substitution. Use the ten \(F_{ji}\) with \(j<4\)
and \(c_{ji}\ne0\) in \eqref{eq:wordrow}, and
\[
              G=(x,y)(x,a)^2(x,y*y),\qquad
              H=(y*r,(r*s)*s).
\]
The entries in the first ten columns stand for the corresponding
\(F_{ji}\).
\[
\setlength{\arraycolsep}{3pt}
\begin{array}{c|rr|rr|rrr|rrr|rr}
 &01&02&11&13&21&23&24&31&33&34&G&H\\\hline
81A&364&-357&336&-189&189&-189&0&243&-324&81&-7&-27\\
81B&-49&42&-126&-21&63&0&-63&27&-27&0&7&27
\end{array}
\]
Here is a way to check the additions. First replace \(x*x,(x,x)\)
by zero and \(x*(x*u)\) by \(\ell(x,u)x\). At any three consecutive
vertices with \(x\) at both ends use
\[
 (x*u)* (x*v)-x*((x*u)*v)
       =\tfrac13\{x(x*u,v)-(x*u)(x,v)\}.
\]
Contract with the remaining argument. Include each new product
and repeat, always making the first replacements. There are
\(3,5,18,46\) distinct products of orders \(1,3,5,7\).
Starting with the twelve indicated above, use a formula as soon as
all but one of its products are known. This gives successively
\(24,12,6,7,5,5,1\) more products, as in \code{check_scalar}.
Adding the rows and dividing by three gives the first four rows
of \eqref{eq:wordrow}. The last row comes from the two traces.
This proves the lemma.
\end{proof}

\subsection{Splitting one position}\label{sec:partact}
We treat \(X\) and \(Z\) together. For \(X\) let \(D_X\) be the
nine-dimensional space on \(x,m_e,n_p\) with the one relation
\eqref{eq:fourrelation}. For \(Z\) take \(D_Z=\C\), with generator
the inclusion of \(Z\). Write \(D\) for either space. Each \(d\in D\)
gives a map into \(P^{\otimes4}\). We know the action on \(D\) of
all the transpositions and all the \(R_e\). For \(D_Z\) these act
as \(1,\ell\), respectively. For \(D_X\) use
\eqref{eq:pairmoves} and \eqref{eq:np}. In particular
\[
 \iota_1=(1020x-221m)/27608,\qquad
 \iota_2=(47m-92x)/27608 .
\]

Write \(\sigma_{ij}d\) for the map obtained by splitting the first
position of \(d\) into \(i,j\) by \(\mu^\top\), putting the other
three positions in increasing order. Thus, suppressing the argument
in \(E\) or \(Z\),
\[
 (\sigma_{ij}d)(v_0,\ldots,v_4)=d(v_i*v_j,v_k,v_l,v_m),
                 \qquad k<l<m,\quad k,l,m\ne i,j .
\]
For \(D_Z\) we also write \(s_{ij}=\sigma_{ij}1\).

\begin{lemma}\label{lem:fivespan}
The maps \(\sigma_{ij}d\) belong to a space of maps stable under
the permutations and all the \(\Omega_{ij}\). We can take at most
\(419\) generators for \(X\) and \(60\) for \(Z\). On averaging
over positions \(1,2,3,4\) the corresponding bounds are \(28,10\).
\end{lemma}

\begin{proof}
The idea is to determine one more operation on a given list of
maps, by considering the five positions first together and then
in two groups of two and three. We give the construction since
the resulting matrices will also be used for the commutator.

Let \(\mathcal V\) be the space of maps from \(E\) or \(Z\) to
\(P^{\otimes5}\). Write \(G=\mathfrak S_5\),
\(H=\mathfrak S_{\{0,1\}}\times\mathfrak S_{\{2,3,4\}}\),
\(g=(02)(13)\), \(O=\Omega_{01}\), \(O'=gOg=\Omega_{23}\).
Start with a \(G\)-space \(L\) and an equivariant map
\(F:L\to\mathcal V\). The known part of the action of \(O\) is
given by two matrices \(M,N\) with columns in \(L\) such that
\begin{equation}\label{eq:partknown}
                       OFM=FN .
\end{equation}
At first \(L=\bigoplus_e D\) with \(e\) ranging over the ten pairs.
On the \(e\)-summand \(F=\sigma_e\). A permutation sends the
summand to that of the permuted pair, reordering the remaining
three positions of \(d\) accordingly. Take for \(M\) the inclusion
of the summands \(01,23,24,34\). On \(01\) take \(N=899M\).
On the other three take \(N=MR_{12}\), since positions \(0,1\)
are the first two positions after the split argument of \(d\).

There is one more relation which we keep throughout the calculation.
With \(p_2=P_{2,23}\) we have
\begin{equation}\label{eq:splitflip}
 \gamma p_2\tau_{34}\sigma_{23}d
                   =\sigma_{23}(\tau_{03}R_{03}d).
\end{equation}
Indeed merge positions \(2,3\) on the left after the interchange.
On the two affected arguments \(v,w\) the result is the sum of
\(d(e_i*w,\ldots,e_i*v)\) over \(i\). Now use
\(\gamma P_2=\mu^\top\mu\).

We determine linear conditions on the three maps \(F,OF,O'F\).
Write \(\sigma_e\) also for the columns in \(L\) representing
the original maps under \(F\).
\begin{enumerate}
\item For each irreducible \(G\)-module \(A\) form the space of triples
\begin{equation}\label{eq:whole}
 (a,b,gbg),\qquad
 a\in\Hom_G(L,A),\quad b\in\Hom_H(L,A),\quad bM=aN .
\end{equation}
In particular these include \((hF,hOF,hO'F)\) for every
\(h\in\Hom_G(\mathcal V,A)\).
\item On \(01\) take any pair type with root \(\theta\) and flip
sign \(\epsilon\) in \eqref{eq:om-table}. On \(234\) take any entry
\(W\) of \eqref{eq:triples}, with matrices \(s,t,r\). Regard \(W\)
as an \(H\)-module with matrices \(\epsilon I,s,t\). Form the
triples
\begin{equation}\label{eq:parts}
 (c,\theta c,rc),\qquad
 c\in\Hom_H(L,W),\quad cN=\theta cM,\quad cgN=rcgM .
\end{equation}
Impose also
\(\gamma p_2t c\sigma_{23}=c\sigma_{23}\tau_{03}R_{03}\),
using the spectral projection of \(r\) for \(899\).
Projection on \(01\) followed by the separating maps of
Section~\ref{sec:trip} on \(234\) gives maps \(h\) for which
\((hF,hOF,hO'F)\) belong to these spaces. Together they separate
\(\mathcal V\).
\end{enumerate}

We now compare the two lists. For each irreducible \(H\)-module
\(U'\), compose the triples in each list with a basis of all
\(H\)-maps from their targets to \(U'\), using the same map on
the three entries. Retain a triple in the second list only when
each of its compositions belongs to the span obtained from the
first list. Make the same test on the first list using the reduced
second list. Repeat until the first list no longer changes.

To justify the comparison consider the space
\[
 \{(hF,hOF,hO'F):h\in\Hom_H(\mathcal V,U')\}.
\]
It is spanned by the compositions coming from actual maps in
either description. For the first use complete reducibility for
\(G\). For the second embed \(\mathcal V\) in a direct sum of the
targets by the separating maps. An \(H\)-map on this subspace
extends to the sum by complete reducibility for \(H\).
Thus none of the tests removes any actual triple.

For each \(A\) take a basis \((a_i,b_i,gb_i g)\) of the first list
after comparison. Stack the \(a_i\) and the \(b_i\) into matrices
\(K,B\), respectively, with target \(L'=\bigoplus_i A_i\).
We have
\begin{equation}\label{eq:stack}
             F=F'K,\qquad OF=F'B
\end{equation}
for a \(G\)-map \(F':L'\to\mathcal V\). Indeed project \(\mathcal V\)
onto each of its irreducible summands and expand the resulting
triple in the chosen basis. The same coefficients occur in the
first two components, giving \(F'\). Thus we may start again with
\(L',F',K,B\) in place of \(L,F,M,N\), replacing each split column
by \(K\sigma_e\). If \(K\) is onto, a right inverse \(K^+\) gives
\(OF'=F'BK^+\). Conjugation gives the other nine operations.
This proves the assertion as soon as the following dimension
calculations are made.

Use the partitions \(5,41,32,311,221,2111,11111\) in that order.
For example one may use Young's seminormal matrices. On a standard
tableau \(u\), the adjacent transposition acts by
\(d^{-1}u+(1+d^{-1})u'\), where \(d\) is the content of the second
box minus that of the first, omitting a nonstandard \(u'\).
Use the two signs and the partitions \(3,21,111\) for \(H\).
For \(Z\) in the step beginning with dimension 50 impose
Lemma~\ref{lem:short5} on \eqref{eq:whole} before comparison.
Explicitly set
\[
 \ssym{\{0,1\}}\ssym{\{2,3,4\}}
 \left(\sum_{j<4,i}c_{ji}\tau_{1i}a f_j+
              \sum_i c_{4i}\tau_{1i}b f_3\right)=0 ,
               \qquad \tau_{11}=1 .
\]
This is separate polarization in \(a,y\) of that lemma.
The columns \(f_1,f_2,f_3\) are obtained by \eqref{eq:partknown}
and its conjugates at the preceding steps.

Here are the counts. In the middle column count each basis triple
in \eqref{eq:whole} with weight \(\dim A\), before any further
conditions. The last column gives the successive changed counts
after comparison.
\[
\begin{array}{c|r|r|l}
 &\dim L&\text{initial count}&\text{after comparison}\\ \hline
 Z&10&70&20\\
 &20&120&35\\
 &35&185&50\\
 &50&200&81,\ 70,\ 60\\
 &60&160&60\\ \hline
 X&90&630&260\\
 &260&1960&755,\ 530,\ 450,\ 430\\
 &430&2130&434,\ 419
\end{array}
\]
In the last step for \(Z,X\) the ranks of \(K\) are \(60,419\),
respectively. The multiplicities in \(L'\) are
\[
 \begin{array}{c|rrrrrrr}
 Z&5&5&5&0&2&0&0\\
 X&9&19&23&15&18&9&3
 \end{array}
\]
These calculations use just kernels and column spans in
\eqref{eq:whole} and \eqref{eq:parts} (\code{branch.py}).
Only the first two partitions contribute to the invariants
on the last four positions, each once. This proves the lemma.
\end{proof}

Write \(L_X,L_Z\) for the resulting coordinate spaces, with
permutations \(T_{ij}\) and pair operations \(O_{ij}\).
We do not need the coordinate maps to be injective.
For clarity, here is how we apply \(\cA_4\) to the four symmetric
positions. Put \(\Sigma=\ssym{\{1,2,3,4\}}\). Compress \(O_{12}\)
and \(\gamma P_{2,12}\) by \(\Sigma\) to get \(\ZZ4,\MM4\).
For \(c_1,c_2\), act on the symmetric triple \(123\) by entries
\(11,13\) of the cubic table, then average by \(\Sigma\).
Indeed these are the two cubic diagrams with a through edge added.
Use the word bases in Sections~\ref{sec:algebra} and~\ref{sec:four}.
All these operations commute with the evaluation of the columns
as maps, which is all that will be used.

\section{Multiplication by a coordinate}\label{sec:marked}

We now prove Proposition~\ref{prop:nine-short}. There are two
questions. How do we extend multiplication by \(t_i\) from \(F_3\)
to \(F_4\)? Having done this, how do we show that the commutator
has zero \(X,X\) block? We deal with the second question in the
next section.

\subsection{A symmetric lifting problem}
Let \(b=\iota:E\to X\) or \(b:Z\hookrightarrow S_4\), and write
\(\lambda=\lambda_X\) or \(\lambda_Z\), respectively.
We seek a map \(l\) with values in \(P\otimes S_4\) such that
\begin{equation}\label{eq:want}
 \mB(A_i b u,[s])=\lambda(l_i u,s)\qquad (s\in S_4).
\end{equation}
The subscript \(i\) means that the distinguished position is
contracted with \(e_i\). The right side must vanish on \(\ker T\).
Taking \(s=D_3r/h\) and using adjointness on the old space gives
\(D_3^\top l_i=h\partial_i b\). Finally, interchanging \(i\)
with an ordinary position amounts to interchanging two factors
in a product. Thus we solve
\begin{equation}\label{eq:lift}
 S_* l=l,\qquad q_0l=0,\qquad D_3D_3^\top l=hD^{[0]}b,
 \qquad D_i^{[0]}=D_3\partial_i .
\end{equation}
An operator on the four ordinary positions acts as the identity
on the distinguished one. Here \(S_*\) is the average of the four
interchanges with that position. On \(P\otimes S_4\),
\(\ssym5=(I+4S_*)/5\), so the first equation gives full symmetry.
We can cancel \(D_3\) in the last equation by \eqref{eq:DD}.

\subsection{The two lines}
Let \(v,w\) denote solutions of \eqref{eq:lift} for \(X,Z\),
respectively. Recall that \(q_j\) is the spectral projection of
the fourth moment \(T\) for \(\lambda_j\).

\begin{lemma}\label{lem:both}
Both systems have solutions. For \(\kappa=5/3328\),
\begin{equation}\label{eq:mixed}
 q_{34}v=\kappa q_{34}D^{[1]}\iota,\qquad
 q_{21}w=\tfrac{931}{1280}q_{21}D^{[1]}|_Z .
\end{equation}
The maps \(q_{21}v_i\iota^{-1}\) on \(X\) and \(q_{34}w_i\)
on \(Z\) are self-adjoint for the tensor form.
\end{lemma}

\begin{proof}
Use the coordinates \(\Sigma L_X,\Sigma L_Z\) of
Lemma~\ref{lem:fivespan}. In both cases \(D^{[1]}b,D^{[0]}b\)
are simply \(\Sigma\sigma_{01}b,\Sigma\sigma_{12}b\), respectively.
Use \(\Sigma T_{01}\) for \(S_*\). Denote the matrices for \(q_j\)
and \(D_3D_3^\top\) on these coordinates by \(P_j,C_0\).
The latter operator has polynomial
\[
 \tfrac13(x,y)^2(x*x,y*y)+\tfrac23(x,y)(x*x,y)(x,y*y),
\]
since \(D_3^\top x^4=\ssym3(x\otimes x\otimes(x*x))\).
The two homogeneous conditions in \eqref{eq:lift} leave one
column up to scalar.
\[
\begin{array}{c|c|c|c|c}
 &\dim\Sigma L&S_*=I&S_*=I,\ P_0=0&\{j:P_jl\ne0\}\\ \hline
 X&28&9&1&9,14,21,34\\
 Z&10&5&1&14,21,34
\end{array}
\]
Take a generator \(u\) of this line. Divide one coordinate of
\(h\Sigma\sigma_{12}b\) by the corresponding nonzero coordinate
of \(C_0u\), and multiply \(u\) by this scalar. Substitution in
all rows gives \(C_0l=h\Sigma\sigma_{12}b\) and \eqref{eq:mixed}.

We give the extra entries needed below. The first solution has
the particularly useful expression
\begin{equation}\label{eq:shortv}
 v=\sum_{j=9,14,21,34} q_j\Sigma\sigma_{01}d_j,\qquad
 \begin{array}{c|rr}
 j&\iota_1&\iota_2\\ \hline
 9&290250/18701&0\\
 14&184295/46587&0\\
 21&1501/400&-105944/400\\
 34&435/6448&0
 \end{array}
\end{equation}
The row gives \(d_j\) in the indicated coordinates. One checks
this table by multiplying the two columns of
\(P_j\Sigma\sigma_{01}(\iota_1,\iota_2)\) by the row transposed
and comparing with \(P_jv\).

To see adjointness, write \(r=x*y\). Define \(G,G^\top\) by
the two polynomials on \(x^4,a\otimes y^4\)
\[
 (x,y)^2(r*x,y*a),\qquad (x,y)^2(r*y,x*a).
\]
In the five positions these are \(\Sigma\sigma_{01}R_{01}\)
and \(\Sigma\Omega_{12}\sigma_{01}\) on symmetric inputs.
Let \(G_6\) have polynomial \(H_6(a,x,r,r,r,y)\). Its column
on \(Z\) is \(\Sigma T_{01} f_4\) by the formula for \(f_4\)
in Section~\ref{sec:words5}. The same multiplication of columns
gives
\begin{align*}
 q_{21}v&=q_{21}\bigl(-\tfrac{14383}{160000}D^{[1]}
               +\tfrac{1197}{320000}(G+G^\top)\bigr)\iota,\\
 q_{34}w&=q_{34}\bigl(\tfrac{26}{15309}D^{[1]}
                 +\tfrac1{193536}G_6\bigr)|_Z .
\end{align*}
Interchanging \(x,y\) reverses the cycle in \(G_6\). Thus both
compressions are self-adjoint, as desired.
\end{proof}

\subsection{The ninth moment}
Put \(T^+=\sum_{j\ne0}\lambda_j^{-1}q_j\), where
\(\lambda_j\) are the eigenvalues of \(T\) on \(S_4\).
Set
\begin{equation}\label{eq:Ax}
 A_i[f]=[t_i f]\quad(f\in\cP_3),\qquad
 A_i\iota=\lambda_X T^+v_i,\qquad A_i|_Z=\lambda_Z T^+w_i .
\end{equation}
Thus \(T A_i b=\lambda l_i\), which gives \eqref{eq:want}.
In particular, for \(r\in S_3\),
\[
 \mB(A_i b u,[r])=\lambda(l_i u,D_3r/h)
     =\lambda(\partial_i b u,r)=\mB(b u,[t_i r]).
\]
This proves adjointness against the whole of \(F_3\), since the
old against old case is ordinary multiplication. For the two
diagonal blocks use Lemma~\ref{lem:both}. For the mixed blocks
use \(D^{[1]}_i=(D^{[1]}_i)^\top\) and
\[
 \lambda_X/\lambda_Z=12103/25,\qquad
 \kappa\lambda_X/\lambda_Z=931/1280 .
\]
In particular \(A_i[X,Z]=\kappa E_i\).

To see that \([A_i,A_j][r]=0\) for \(r\in S_3\), pair first
with \(F_3\) and use symmetry of the eighth moment. Pairing
\(A_i A_j[r]\) with \(bu\) gives
\(\lambda(l_i u,\ssym4(e_j\otimes r))\), unchanged on exchanging
\(i,j\) since \(lu\in S_5\).
Thus \(\mB([f],A_i[g])\) on quartics defines a symmetric
nine-tensor. Indeed it is symmetric in each group of four,
is unchanged on exchanging the groups and, for \(g=t_j r\),
is unchanged on exchanging \(i,j\). With either factor of degree
at most three we recover the old moments. Consequently
\[
 \Lambda_{\le9}(t_i f g)=\mB([f],A_i[g]),\qquad
 \Lambda_{\le9}(K_4\cP_5)=0 .
\]
It remains to examine the commutator on \(X\).

\section{An alternating product}\label{sec:signed}

We finish the proof of Proposition~\ref{prop:nine-short}. The
use of \eqref{eq:shortv} is that we may leave three of the four
ordinary positions untouched on one side of the scalar product.
The operators on these three positions then act on a space of
dimension nine.

Put \(y_i=A_i\iota\). For two maps \(g,h:E\to P^{\otimes5}\)
write
\[
 \cT(g,h)_{ij}=g_j^\top h_i-g_i^\top h_j ,
\]
where the transpose contracts the last four positions.
In particular
\begin{equation}\label{eq:commalt}
 \lambda_X\cT(v,y)_{ij}=\iota^\top T[A_j,A_i]\iota
\end{equation}
by \eqref{eq:Ax} and self-adjointness. Hence this tensor is
alternating also in the two \(E\) arguments. It suffices to prove
that it is zero since \(\iota E=X\) is nondegenerate.

Take a functional \(\varphi\) on
\(\bigwedge^2P\otimes\bigwedge^2E\), supported on type \(h=3\)
or \(6\) on the first factor. Here and below \(\theta_i\) is the
\(i\)-th root in \eqref{eq:om-table}. Apply the alternating
projection in the two \(E\) arguments before applying \(\varphi\).
Then
\[
 B(g,k)=\varphi(\cT(g,k)),\qquad B(Dg,k)=B(g,D^\top k)
\]
for every operator \(D\) on the ordinary positions. Also \(B\)
is symmetric since \(\cT(k,g)=-\cT(g,k)^\top\).
Pull \(B\) back to \(L_X\) and put
\[
           \beta(d,k)=B(\sigma_{01}d,k),\qquad
                         d\in D_X,\quad k\in L_X .
\]
By \eqref{eq:shortv} the only value we need is
\begin{equation}\label{eq:btest}
       B(v,y)=\sum_{j=9,14,21,34}\beta(d_j,P_jy).
\end{equation}
Indeed \(y\) is symmetric on the ordinary positions, and \(q_j\)
is self-adjoint. The \(P_j\) here are the matrices on \(\Sigma L_X\).

\begin{lemma}\label{calc:skew}
The right hand side of \eqref{eq:btest} is zero.
\end{lemma}
\begin{proof}
Regard \(\beta\) as a map \(L_X\to D_X^*\). It intertwines the
operators \(T_{23},T_{34},O_{23}\) with the transposes of
\(\tau_{12},\tau_{23},R_{12}\), respectively. This follows by
moving each operator across the scalar product. Decompose the
target first. For the matrices \(s,t,r\) of \eqref{eq:triples}
solve the three equations
\[
       \tau_{12}\et J=Js,\qquad \tau_{23}\et J=Jt,\qquad
       R_{12}\et J=Jr .
\]
The four nonzero solution spaces are lines. Juxtaposing their
generators gives an invertible matrix of size nine. Thus
\(\beta=\sum J_\nu B_\nu\), where the three equations on
\(B_\nu\) are, for example, \(B_\nu O_{23}=r B_\nu\) for the
third operator. The dimensions are
\[
\begin{array}{c|rrrr}
 \nu&8&10&11&12\\ \hline
 \text{number of columns of }J_\nu&3&3&1&2\\
 \dim\{B_\nu\}\text{ for the two transpositions}&225&225&85&140\\
 \dim\{B_\nu\}\text{ for all three operators}&20&28&19&47
\end{array}
\]
In particular there are 114 coefficients.

For ordinary words \(C\) we have
\begin{equation}\label{eq:symbeta}
 \beta(d,C\sigma_{01}e)=\beta(e,C^\top\sigma_{01}d).
\end{equation}
Put \(s=T_{12},\,t=T_{23},\,r=O_{12}\) for the rest of this
proof. Transpose means reversing the word. For \(C=s,r,sr,r^2,
rtr,rtsr\) the successive losses in \eqref{eq:symbeta} are
\(10,9,9,10,35,8\), leaving 33 coefficients.

We now give the relations on these coefficients. Take a simultaneous
eigenbasis of \(D_X\) for \(R_{01},R_{23}\). The multiplicities,
with rows and columns in the order \(4,5,6\), are
\[
                         \begin{pmatrix}
                         1&1&0\\1&2&1\\0&1&2
                         \end{pmatrix}.
\]
Take two basis vectors \(d,e\) with the same second type and with
first types \(i,j\), respectively. There are 19 unordered choices
including repetitions. Form the five numbers
\begin{equation}\label{eq:fivevalues}
        \beta(d,C\sigma_{01}e),\qquad C=1,s,r,sr,r^2 .
\end{equation}
Each is obtained by applying the same functional to the
corresponding six-linear form
\[
 \Phi_C(a,b,p,u,q,z)
       =\big((a*p)\otimes u,\ C((b*q)\otimes z)\big).
\]
Indeed contract the last two positions of \(d,e\) against each
other. The first two are \(p,u\) and \(q,z\), respectively.
Splitting the first position produces \(a*p,b*q\) in the
ordinary scalar product. Alternating and applying \(\varphi\)
only affects the two marks and the arguments in \(E\).
Consequently the functional has types \(h,i,j\) on
\(ab,pu,qz\), respectively. This last observation is the reason
for using a pair of splittings.

For precision let \(U_1,U_2,U_3\) be the matrices of \(\Omega\)
on these three pairs in the six-leg basis. The first is the
regular matrix of Section~\ref{sec:trip}. Obtain the others by
interchanging the first pair of arguments with the second or
the third. Write \(N\) for the five columns of the \(\Phi_C\)
in that basis. Take as columns of \(W\) a basis of the common
kernel
\[
      U_1\et-\theta_h I,\qquad
      U_2\et-\theta_i I,\qquad U_3\et-\theta_j I .
\]
Each relation in \(\ker(W\et N)\) holds on \eqref{eq:fivevalues}.
For instance for \((h,i,j)=(6,4,5)\) the fourth value equals
the third plus one third of the first. The ranks of \(W\et N\),
with \(i,j\) as above, are
\[
 \begin{array}{c|c@{\qquad}c}
 h&3&6\\ \hline
 &\begin{pmatrix}1&1&2\\1&1&2\\2&2&2\end{pmatrix}
 &\begin{pmatrix}2&2&4\\2&2&3\\4&3&3\end{pmatrix}
 \end{array}
\]
Use these kernels on the 19 choices. The last calculation, with
one column for each of the 33 coefficients, is as follows.
\[
\begin{array}{c|r|r|r}
 h&\text{rows}&\text{rank}&\text{rank with \eqref{eq:btest} adjoined}\\\hline
 3&67&28&28\\
 6&47&18&18
\end{array}
\]
For the last column use \(y=\sum_{j\ne0}(\lambda_X/\lambda_j)P_jv\).
The equal ranks prove the lemma.
\end{proof}

Since the two projections sum to the identity on
\(\bigwedge^2 P\), all the functionals annihilate \(\cT(v,y)\).
Now \eqref{eq:commalt} gives the assertion.

\section{The pair identities}\label{sec:local}
Recall \(I_i=\partial_i|_Z,\ E_i=\pr_X D_i^{[1]}|_Z\).
In Section~\ref{sec:ordered} we proved part (1) of
Proposition~\ref{prop:local} and \(\mu_{02}q=0\). We now construct
the maps in part (2) and prove part (3). Surjectivity of
\(\mathsf e\) will be proved in Section~\ref{sec:rigid}.

\subsection{The correction to the mixed product}
The two maps which occur in the correction have simple expressions.
For \(y\in Y\) take
\begin{equation}\label{eq:Dprime}
 D'_i y=\frac{160}{2907}\pr_{Y_+}
             \left(\frac13\sum_{\nu=1}^3 L_{e_i}^{(\nu)}y\right),
 \qquad
 b y=\frac{400}{2907} Q_{01}Q_{23}(\mu^\top)_{02}y .
\end{equation}
In the last formula split one position into \(0,2\) and put the
other two in \(1,3\). The result is symmetric in the two pairs.

Use the coordinates \(L_Z\) of Section~\ref{sec:words5}. For a column
\(v\) write \(f_z(v)\) for its tensor on \(z\in Z\). Let \(x\)
be \(q_{21}D^{[1]}|_Z\), with distinguished position 0, obtained
by applying \(q_{21}\) to the average of \(s_{01}\) over the last
four positions. Thus fixing the first argument at \(e_a\) of
\(f_z(x)\) gives \(E_a z\). Write \(P_{j,ab}\) for the matrix
of the pair projector on \(a,b\). These matrices are specified
by \eqref{eq:om-table}. For flip sign \(\epsilon\) multiply
\((I+\epsilon T_{ab})/2\) by the Lagrange polynomial of the
desired root in \(O_{ab}\) on that sign. In particular
\(Q_{ab}=P_{4,ab}\) in these coordinates.

Put \(R=O_{23}+O_{24}+O_{34}\), \(t=T_{01}\), and
\[
  b'=(R+7I)x/80,\qquad
  v=(s_{02}+s_{03}+s_{04})/3,\quad
  P(r)=(r+7)(r-41)(3r^2-3140r+401233).
\]
With positions \(0,1\) evaluated at \(e_a,e_i\) the first column
represents \(B_i E_a z\), since the two possible eigenvalues on
the remaining triple are \(73,-7\). The second represents the
average in \eqref{eq:Dprime} applied to \(I_i z\), with multiplier
\(e_a\). Form
\[
   g'=\frac{160}{2907}\frac{P(R)v}{P(73)},\qquad
   w=b'+t g',\qquad H=Q_{01}Q_{23},\qquad k=Hw .
\]
Here are the column identities, all in sixty coordinates.
\begin{align}
 (R-73I)g'&=0,\qquad tw=w,\qquad T_{02}T_{13}k=k,\label{eq:check60}\\
 k&=HT_{04}x+\tfrac{400}{2907}H s_{02},\qquad
 P_{2,02}k=\tfrac{800}{4617\gamma}s_{02}. \label{eq:check60b}
\end{align}
For a reproduction, start from the ten split columns \(s_{ij}\).
Take the sum defining \(v\) and multiply successively by the
three factors of \(P(R)\). The first identity in \eqref{eq:check60}
verifies the projector on this particular vector, since the triple
is symmetric and \(P(r)/P(73)\) is one at 73. Use the same
matrices \(T_{ab},O_{ab}\) in the three pair projectors above.
Subtracting the two sides in \eqref{eq:check60} and
\eqref{eq:check60b} gives zero columns. In the last comparison
the two terms \(HT_{04}x,Hs_{02}\) have type 2 projections
\(0,\frac{34}{27\gamma}s_{02}\), respectively.

Thus \(g'\) represents \(D'_a I_i z\). The interchange in \(t g'\)
makes \(w\) represent \(B_i E_a z+D'_i I_a z\), proving
\eqref{eq:diamond}. Contracting the first pair with \(t'\in U\)
gives \(d_{t'}z\), in \(Y_+\). Applying \(Q_{23}\) gives
\(j(d_{t'}z)\). The pair interchange in \eqref{eq:check60}
therefore puts \(f_z(k)\) in \(\cD\), defining
\(\mathsf e z=f_z(k)\) and proving \eqref{eq:ee}.
In \eqref{eq:check60b} the first term has the argument of \(E\)
in position 4. In the second term that position passes unchanged
from \(z\). This gives \(\mathsf e_i=q E_i+b I_i\).
Finally \(P_{2,02}=\mu_{02}^\top\mu_{02}/\gamma\), so the last
identity gives \(\mu_{02}\mathsf e_i=(800/4617)I_i\), proving
injectivity.

\subsection{Symmetry in three primary vectors of weight four}
\begin{proof}[Proof of Proposition~\ref{prop:local}(3)]
Use the two cycles in \eqref{eq:cycles}. We describe how to
apply the same operations to the three terms of either cycle.
Starting at \(s_{01}\), close its span under \(T_{ij},O_{ij}\)
away from position 4. This gives 13 columns, each obtained by
fixed operations on \(I_a z\) when \(e_a\) is in position 4.
Similarly, starting at \(T_{01}x\) and using the four positions
other than 1 gives nine columns obtained from \(E_a z\). In each
case adjoin independent translates until the span stabilizes.
Denote the two basis matrices by \(Y[k],X[k]\) when the untouched
argument is moved to \(k\), keeping the order of the other four.
Use \(D[k]=(Y[k],X[k])\) and let \(x[k]\) place position 0 of
\(x\) at \(k\) in the same way.

Number seven positions from 0 to 6. Put
\(\mathcal Q=Q_{01}Q_{23}Q_{45}\). For \(i\ne j\) and \(v\in L_Z\)
form the tensor
\[
   G_{ij}(v)=\mathcal Q\sum_{\alpha,\beta}
      (e_\alpha)_i\otimes(e_\beta)_j\otimes f_{u_{\alpha\beta}}(v).
\]
Place the five remaining arguments in increasing order.
For each pair \(ab=01,23,45\) define \(N_a(v)\) by putting
\(t\) at \(ab\) and \(f_{V_t}(v)\) at the other positions,
summing over an orthonormal basis \(t\) of \(U\), and applying
\(\mathcal Q\). Apply an arbitrary common functional to these
tensors. This gives rows \(G_{ij},N_a\) on \(L_Z\).

We have \(G_{ji}=-G_{ij}\), and \(G_{ab}=0\) on a designated
pair. Exchanging adjacent members of such a pair has no effect
when just one is external. If a designated pair is entirely
internal with local numbers \(c,d\), the row \(l\) must satisfy
\(l(3O_{cd}-155I)=0\). The dimensions of the simultaneous left
kernels are as follows.
\[
\begin{array}{c|r|r}
 \text{rows}&\text{dimension per row}&\text{total}\\\hline
 G_{02},G_{04},G_{24}&10&30\\
 G_{06},G_{26},G_{46}&2&6\\
 N_0,N_2,N_4&2&6
\end{array}
\]
For example the internal pair in \(G_{02}\) has numbers \(2,3\),
and those in \(G_{06}\) have numbers \(1,2\) and \(3,4\).

Let \(r_{ij}(k)\) be the position of \(k\) in the increasing
list after deleting \(i,j\), starting at 0. Impose on these 42
parameters the equations
\begin{align*}
  \cyc G_{ij}D[r_{ij}(k)]&=0
       &&(i,j,k\text{ distinct in }\{0,2,4,6\}),\\
 N_aY[r_{ab}(k)]+G_{bk}Y[r_{bk}(a)]&=0
       &&(ab=01,23,45,\quad k\ne a,b).
\end{align*}
The first are just the two cycles, and the second are
\eqref{eq:J} for \(V_t\). In fact summing \(t\otimes t\) over
the basis inserts \(Q\) on the designated pair.
With the parameters in a row the first matrix has
\(4\cdot22=88\) columns and rank 26. Adding \(3\cdot5\cdot13\)
columns gives rank 32. On the ten basis rows of the left kernel
the three columns
\[
         G_{b6}x[r_{b6}(a)]+N_a x[4],\qquad ab=01,23,45 ,
\]
are identical. Equivalently, adjoining their two differences to
the \(42\) by \(283\) matrix leaves its rank 32. This is a
rational calculation by the displayed placement rules. These are
precisely the three choices of \(t\) in \(J_{tj}(s,r)\), since the
external index \(j\) is in position 6. The functional was arbitrary
and \(s,r\) are interchangeable. This proves the assertion.
\end{proof}

\section{Two pairs and one further position}\label{sec:rigid}
We complete the proof of Proposition~\ref{prop:local} by showing
that \(\mathsf e\) maps \(Z\) onto \(\cD\). We first recover the
four-tensor by taking a product across the two pairs. We then
show that the kernel of this product is zero.

\subsection{The product across the pairs}
Let \(w\in\cD\). Use \(01,23\) for the pairs and \(k=4\).
If \(a,b\) belong to one of the pairs, then
\begin{equation}\label{eq:inputpairs}
 \Omega_{ab}w=\tfrac{155}3 w,\qquad
 \Omega_{ak}w=(-\tfrac43-\tau_{ak}+13\tau_{bk})w,\qquad
 Q_{ak}w=\tfrac{13}{54}\tau_{bk}w .
\end{equation}
Indeed we may contract the other pair with any element of \(U\)
and apply \eqref{eq:jmove}. The metric and product vanish on
\(ab,ak\). In fact every metric contraction vanishes. If \(c\)
belongs to the other pair, contract the second equation with
\(g^\top_{ck}\). The left side is zero since
\((x_c,L_i x_k)=(e_i,x_c*x_k)\) and \(\mu_{ck}w=0\).
For \(v=g^\top_{ck}\tau_{ak}w\) we obtain \(v=13\tau_{ab}v\).
Thus \(v=0\), which gives the remaining contractions.

Write \(d=\mu_{02}w\), with arguments in the order of the product,
\(1,3,k\). Interchanging the two pairs gives
\(d(m,u,v,t)=d(m,v,u,t)\).

\begin{lemma}\label{lem:merge}
The tensor \(d\) belongs to \(Z\).
\end{lemma}
\begin{proof}
We first prove symmetry in the outside arguments. Apply the second
formula of \eqref{eq:inputpairs} to the two edges of the path
of three vertices with inputs \(0,k,2\) in that order. Label the
two ends \(s,v\), and the unused inputs \(1,3\) by \(p,r\).
Evaluating the left edge and then, independently, the right edge
gives
\[
 d(s,p,r,v)-d(v,p,r,s)
   =13\{d(s,p,v,r)-d(v,s,r,p)\}.
\]
For example evaluation at the right edge gives
\(-d(s,p,r,v)+13d(s,p,v,r)\), the identity term having a
product with \(k\). First set \(s=v=x\). Thus
\(d(x,x,y,z)=d(x,x,z,y)\). Next set
\((s,v,p,r)=(y,x,z,x)\). The two differences are now equal,
so that \(d(y,z,x,x)=d(x,x,y,z)\).
Finally set \(p=r=x\). The right side is zero by the two equalities
just proved. Polarization in \(x\) proves the outside symmetry.

It follows, on substituting \((s,v,p,r)=(t,u,u,t)\), that
\(d(t,u,u,t)=d(u,t,t,u)\). Thus \(d\) is also invariant under
interchanging the outside pair and the inside pair. Applying
\(\mu_{02}\) to \eqref{eq:inputpairs} for \(a=1,b=0\) gives
\[
 \Omega_{1k}d=(-4/3-\tau_{1k})d
\]
since the last term has a product with \(k\). The same relation
holds on any inside and outside positions.

We next show that it holds on the two outside positions as well.
For this purpose we use all fifteen placements of the two pairs
and the single position. Write \(W\) for the matrix whose columns
are these tensors. If \(T_{ab}\) permutes the placements, then
\(\tau_{ab}W=WT_{ab}\). Write \(X_0\) for the columns of the unit
matrix for which \(01\) is a pair or contains the single position.
Thus \(\Omega_{01}WX_0=WY_0\) where \(Y_0\) is given by
\eqref{eq:inputpairs}.

Apply the tests \eqref{eq:triples} to positions \(012\).
In test \(\nu\) solve for \(d_\nu\) by \(15\) matrices \(C\)
\[
 sC=CT_{01},\quad tC=CT_{12},\quad rCX_0=CY_0,\quad p_1C=0 .
\]
On \(p_2\) the operator \(p_2tp_2\) represents
\(\tau\Omega/\gamma\) on the product and the third position.
Indeed \(\mu_{01}\tau_{12}\mu_{01}^{\top}=\tau\Omega\).
The first six entries in \eqref{eq:triples} therefore test
pair types \(6,1,5,3,2,4\), respectively. In the remaining
entries \(p_2=0\).

Write \(A,A,B,B,K\) for the arguments contracted with \(w\).
In test 1 we may impose \(p_2 C=0\) on columns starting with
\(A,B,K\), by the outside symmetry. In test 6 impose it on
those starting with \(A,B,A\), by the inside-outside relation.
Here \(A,B\) may be interchanged. The dimensions before and after
these two restrictions are
\[
\begin{array}{c|rrrrrrrrrrrrr}
 \nu&1&2&3&4&5&6&7&8&9&10&11&12&13\\\hline
 &2&0&2&0&0&1&2&4&3&3&1&2&1\\
 &1&0&2&0&0&0&2&4&3&3&1&2&1 .
\end{array}
\]
In particular only type 5 remains on the two outside positions.
This proves the desired relation there, hence on all pairs of \(d\).
For later use, on a column \(c\) starting with \(A,B,A\), the same
matrices give
\[
 p_{2,12}rc=0\quad(\nu=1),\qquad
 p_{2,12}rc=\tfrac{154}{3}p_{2,12}c\quad(\nu=3),
 \qquad p_{2,12}=stp_2ts .
\]
Consequently on this column \(\mu_{12}\Omega_{01}\) gives
\(77/3\) times the sum of \(\mu_{12}\) and its interchange of
the two outputs. Indeed types 6 and 5 are the alternating and
symmetric parts here.

\smallskip
It remains to show that the three ways of grouping four arguments
give the same value. Keep \(b\) fixed and write
\[
 D_x=d(x,y,z,b),\qquad D_y=d(y,x,z,b),\qquad D_z=d(z,x,y,b).
\]
For a column with entries denoted by \(a_0,\ldots,a_4\) we use
the functional
\[
 l(a_0\otimes\cdots\otimes a_4)
      =(a_0,x)(a_1,y)(a_2*a_3,z)(a_4,b).
\]
If \(R\) is a word on the first three positions, set \(F(R)=lRW\),
a row of length 15. For all words at once we have
\begin{equation}\label{eq:pairfunctional}
       F(R)=\sum_{\nu,C} h_{\nu,C} R_\nu C .
\end{equation}
Here \(C\) runs over bases in the last row of the table,
\(h_{\nu,C}\) is a row of length \(d_\nu\), and \(R_\nu\) is the
matrix of \(R\) in test \(\nu\). This follows by decomposing
\(h_l(W)\) of Section~\ref{sec:trip} and taking the trace.
There are \(64\) scalar coefficients.

We describe the comparison explicitly. Put \(r=\Omega_{01}\),
\(u=\Omega_{02}\), \(v=\Omega_{12}\) and \(M_{ij}=\mu_{ij}^\top
\mu_{ij}\). Write \(o_{xy}=-4/3-(x\,y)\) on the three letters.
Denote by \(D(ij;k,m)\) the row obtained by pairing the product
of positions \(i,j\) against \(x\), and positions \(k,m,4\)
against \(y,z,b\), respectively. Each entry is zero or one of
\(D_x,D_y,D_z\). Use the following six rows and the rows with
\(x,y\) interchanged, obtained on the left by replacing \(R\)
by \(sR\).
\begin{align*}
 F(I)&=(x\,z\,y)D(23;0,1),&
 F(u)&=H,& F(ru)&=o_{xy}H,\\
 F(M_{01})&=0,&
 F(M_{02})&=o_{xz}D(02;1,3),&
 F(uM_{01})&=o_{xy}o_{xz}(x\,y)D(01;2,3).
\end{align*}
Here \((x\,z\,y)\) replaces \(x,y,z\) by \(z,x,y\).
To find \(H\) use the path
\((a_0*x,a_2*(a_3*z))\), with factors \((a_1,y)(a_4,b)\).
Apply \eqref{eq:inputpairs} to either end where possible,
reversing the path and interchanging \(x,z\) at the other end.
The only case left is \(A,B,A\). Its entry is
\(77/3\) times the corresponding entry of
\((1+(x\,z))F(I)\), as just proved.
The other rows follow by taking the products first.
For instance \(M_{01}\) gives a product of positions \(2,3\)
of the resulting four-tensor, which is zero. For \(uM_{01}\)
put \(m=a_0*a_1\). The factor in question is
\[
 (x*(y*m),a_2*(a_3*z)).
\]
On any two entries \(a,c\) of \(d\) we have
\(a*(c*z)=-\tfrac43 a(c,z)-c(a,z)\). Applying this twice gives
the displayed formula.

For fixed last letter \(z\), the twelve rows of
\eqref{eq:pairfunctional} give a system on \(64+3\) scalars,
of nullity \(13\). We join the three systems, one for each choice
of last letter, by identifying the three values \(D_x,D_y,D_z\).
To finish we need only two symmetries of the product.
Put \(L(x,y,z)=F(ur)\), \(N(x,y,z)=F(uv)\). Omitting the common
factor \((a_4,b)\), their entries are respectively
\[
 ((a_0*(a_1*y))*x,a_2*(a_3*z)),\qquad
 (a_2*(a_1*y),(a_0*x)*(a_3*z)).
\]
Thus for each ordering of \(x,y,z\),
\begin{equation}\label{eq:treesymmetry}
 L(x,y,z)=L(x,z,y)T_{02}T_{13},\qquad
 N(x,y,z)=N(z,y,x)T_{03}.
\end{equation}
These equations including the identifications have rank \(38\)
on the \(39\) scalars. The kernel projects onto the line
\(D_x=D_y=D_z\). To check the ranks, stack the rows in
\eqref{eq:pairfunctional} for the indicated twelve words after
subtracting their values. Take a kernel basis of this \(180\)
by \(67\) matrix. Evaluate \(ur,sur,uv,suv\) on this basis
for each last letter and use \eqref{eq:treesymmetry}.
This is the calculation in \code{twopairs}.

Hence \(d\) is symmetric, and \(\Omega_{ij}d=\ell d\) on
every pair. By Lemma~\ref{lem:rec} this means \(d\in Z\).
\end{proof}

It follows from \eqref{eq:eb} that
\[
 \eta=\tfrac{4617}{800}\mu_{02}:\cD\longrightarrow Z,\qquad
 \eta\mathsf e=1,\qquad \cD=\mathsf e Z\oplus\cH_0,\quad
 \cH_0=\ker\eta .
\]
Every product of two positions of \(w\in\cH_0\) is zero.

\subsection{Small contractions}
\begin{lemma}\label{lem:smallH}
A contraction with \(w\in\cH_0\) is zero if some part with at most
five cubic vertices has more inputs from \(w\) than other ends.
\end{lemma}
\begin{proof}
In the proof of Lemma~\ref{lem:merge} the three values
\(D_x,D_y,D_z\) vanish. Since the one-dimensional kernel maps
onto the diagonal line, all the functionals in
\eqref{eq:pairfunctional} vanish. In particular the path of
three inputs in \(H\) and the two trees in \eqref{eq:treesymmetry}
give zero for arbitrary test vectors.

Take a connected part with the stated property. Two inputs
on an edge or at a vertex give zero. Short cycles reduce to
smaller cases. On a pentagon there are at least three inputs.
By the pentagon relation we may put a matched pair, or \(K\) and
another input, next to each other, up to sign and terms of lower
order. Now use \eqref{eq:inputpairs}.

A tree with \(m\) vertices has \(m+2\) ends. For \(m\le2\)
there is nothing left. For \(m=3,4\) every vertex bears an input,
so the tree contains a path of three inputs. For \(m=5\) mark
four vertices bearing inputs, leaving the remaining input of \(w\)
free. Unless a path of three marked vertices occurs, removing the
unmarked vertex leaves branches of sizes \(2,2\) or \(2,1,1\).
These give precisely \(L,N\), respectively. If the fifth input was
attached, contract the free position again. This proves the lemma.
\end{proof}

\subsection{Five symmetric positions}
It remains to prove \(\cH_0=0\). We first show that the full
symmetrization of \(w\in\cH_0\) determines \(w\). We shall then
use just one operator on five symmetric positions.

\begin{proof}[Completion of the proof of Proposition~\ref{prop:local}]
Put \(J=Q_{01}Q_{23}|_{S_4}:S_4\to\Sym^2 U\).
Its transpose on \(\Sym^2 U\) is \(\ssym4\). Keep position \(k\)
distinguished and set
\[
 v=J^\top w,\qquad u=S_*v,\qquad H=J^\top J,\qquad \alpha=13/54.
\]
Then
\begin{equation}\label{eq:restore}
 \ssym5w=\tfrac15(v+4u),\qquad Ju=\tfrac13(\alpha+2\alpha^2)w.
\end{equation}
Indeed \(u\) averages the twelve placements of two unordered
pairs with the single position different from \(k\). Four of
these keep one of the original pairs. Projecting on the other
original pair restores it with factor \(\alpha\) by
\eqref{eq:inputpairs}. In the other eight, project first on
the original pair containing the new single position. This
restores that pair with factor \(\alpha\), and restoring the
other gives the same factor again.

In particular \(\ssym5w=0\) implies
\((H+1040I/2187)v=0\). The latter operator is invertible.
Indeed on a symmetric pair
\[
 54 Q=\Omega-\ell I-(\gamma-\ell)P_1-(899-\ell)P_2 .
\]
Use this expression on two disjoint pairs and symmetrize.
The resulting terms of \(H\) belong to \(\cA_4\) by
Section~\ref{sec:four}. On the positive real form of \(\moon\)
we have \(H=J^\top J\ge0\), so the inverse exists there and is
a polynomial in \(H\). Transfer the inverse by
Proposition~\ref{prop:A}. Hence \(v=0\), and then \(w=0\).

\smallskip\noindent
\emph{The five polynomials.}
As before, \(A,A,B,B,K\) mean contraction with the five positions
of \(w\). For \(y\in P\) put \(a=y*A,\ b=y*B,\ k'=y*K,\ c=a*y\)
and \(r=(a,b)\). Consider the row \(F=(f_0,\ldots,f_4)\) of
polynomials of degree five given by
\[
\begin{array}{ll}
 f_0=(A,y)^2(B,y)^2(K,y),&f_1=(A,y)(B,y)(K,y)r,\\
 f_2=(K,y)r^2,& f_3=(A,y)(B,y)C(a,b,k'),\\
 f_4=(K,y)(c*A,b*b).&
\end{array}
\]
We must prove \(f_0=0\). The action of \(\ZZ5\) on \(f_0\)
already explains the choice of \(f_1\). Among ten pairs there
are two matched pairs, four pairs meeting \(K\) and four cross
pairs. By \eqref{eq:inputpairs},
\[
 10\ZZ5 f_0=\bigl(2\cdot155/3+4(-4/3-1+13)\bigr)f_0+4f_1 .
\]
The next identity, which also follows from the calculation below, is
\[
         90\ZZ5 f_1=3467f_0+192f_1+9f_2+36f_3 .
\]

We claim that there are a rational matrix \(T\) of size five and
a column \(d\) such that
\begin{equation}\label{eq:fivepencil}
       \ZZ5 F T=F,\qquad \ZZ5 Fd=0,\qquad
       [T\mid d]\equiv
       \left(\begin{array}{rrrrr|r}
       0&0&0&0&0&1\\
       1&1&10&15&3&2\\
       11&0&14&2&3&6\\
       12&10&14&3&9&1\\
       7&0&4&11&1&10
       \end{array}\right)\pmod {17}.
\end{equation}
To see why this suffices, let \(L\) be the span of the five
polynomials. The first equation gives \(L\subset\ZZ5 L\), so
\(\ZZ5\) acts invertibly on \(L\). Hence \(Fd=0\) and
\(FT=\ZZ5^{-1}F\) on this space. Thus \(FT^i d=0\) for \(i\ge0\).
But \(\det[d,Td,\ldots,T^4d]\equiv13\pmod {17}\).
This proves \(F=0\). In particular \(\ssym5 w=0\), as required.

\smallskip\noindent
\emph{Verification of \eqref{eq:fivepencil}.}
We give the linear equations defining \(T,d\) over \(\Q\).
Use two families of identities. First take the 123 relations
among the 266 symbols in \(E_0\) of Section~\ref{sec:four}.
Polarize in both sets of four positions, multiply by \((A,y)\),
and substitute the following arguments, averaging separately on
each side:
\[
        (y^4\,;\,K B B A),\qquad
        (K y^3\,;\,B B A y),\qquad
        (B y^3\,;\,K B A y).
\]
Here powers mean repeated arguments. Second, for \(R\in\cR_6\)
use
\[
 (B,y)R(a,k',y,y,A,B),\qquad (B,y)R(b,k',y,y,A,A),
\]
and \(R\) at the following eleven lists. The common factor
\(c=(y*A)*y\) takes up two of the five \(y\)'s.
\[
\begin{array}{ll}
 ((c*A)*B,y,y,y,B,K)&((c*B)*y,y,y,A,B,K)\\
 (c*b,y,y,A,B,K)&(c*A,b,y,y,B,K)\\
 (c*A,k',y,y,B,B)&(c*B,a,y,y,B,K)\\
 (c*K,a,y,y,B,B)&(c,a*B,y,y,B,K)\\
 (c,b*y,y,A,B,K)&(c,a,b,y,B,K)\\
 (c,a,k',y,B,B)&
\end{array}
\]
Use the vanishing of all pairwise products and metric contractions
on \(w\), Lemma~\ref{lem:smallH}, the short cycle rules,
\eqref{eq:inputpairs} and the pentagon rule for repeated arguments.
One can interchange \(A,B\).

Keep the terms occurring with nonzero coefficient and the \(f_i\).
On each term of order at most six include the terms of its
\(\ZZ5\)-image, repeating for new terms of order at most six.
As in Section~\ref{sec:four} average over pairs, now with factor
\(1/10\). In \code{rigid} the counts in orders \(0,2,4,6,8,10\)
are \(1,1,7,41,466,403\). The two families of equations have
combined rank 756. In the quotient of dimension \(919-756=163\)
let \(X,Y\) be the columns of the 50 terms of order at most six
and of their \(\ZZ5\)-images, and let \(P_0\) be the five columns
of \(F\). Their ranks are \(7,45,5\), respectively.

Take the kernel in \(h,s,t\) of
\[
             Xh=P_0s,\qquad Yh=P_0t .
\]
It has dimension ten and its image on \(s,t\) has dimension six.
Each solution gives \(\ZZ5 Fs=Ft\), since both equations hold
on evaluation. For a basis \(\binom{D}{E'}\) of the image
with five rows in each block, let \(D_0\) be the first row of
\(D\). The six rows of \(\binom{E'}{D_0}\) are independent.
Thus
\[
                  [T\mid d]=D\binom{E'}{D_0}^{-1}
\]
gives both identities. Reducing these rational entries modulo
17 gives the matrix in \eqref{eq:fivepencil}. This completes
the proof.
\end{proof}

\section{The lifting equations}\label{sec:exterior}

We now prove the two existence assertions in
Theorem~\ref{thm:extension}. We shall use the following consequence
of Proposition~\ref{prop:local}(1). If \(n\ge3\) and
\(L\in U\otimes U\otimes W_n\), then
\begin{equation}\label{eq:product}
      (d\otimes d')\mathbin{\lrcorner} L=0
                 \quad(d,d'\in D)\quad\Longrightarrow\quad L=0 .
\end{equation}
The two contractions use different \(U\) positions and different
ordinary positions. Indeed a tensor in \(U\otimes W_m\), \(m\ge2\),
killed by every \(d\in D\), vanishes by fixing \(m-2\) positions and
applying Proposition~\ref{prop:local}(1). First apply this to the
tensor obtained after contracting with \(d\), and then to \(L\) with
one \(U\) position left as a parameter.

\subsection{The first lifting equation}
Regard \(C_{ij}\) as \(T_{ij}\in X\otimes Z\) using the tensor
form on \(Z\). In this subsection \(\partial_i\) acts on the factor
\(Z\). The Jacobi identity for the \(A_i\) implies
\begin{equation}\label{eq:two}
                 \cyc B_i T_{jk}=0,\qquad
                 \cyc\partial_i T_{jk}=0 .
\end{equation}
For the first identity project to \(Y_+\) on input \(Z\).
Only the \(X\) output of the commutator can contribute.
For the second project to \(X\) on input \(Y\).
The commutator kills \(Y\) and its \(X\) output only reads \(Z\).
Thus \(\cyc C_{jk} I_i\tp=0\), since \(A_i[Z,Y]=I_i\tp\)
for the tensor forms.

For \(t\in U\), put
\[
 \partial_j V_t'=-\sum t_{ab}\partial_a T_{bj},\qquad
 D''_{tj}=\sum t_{ab}B_aT_{bj}-B_jV_t'.
\]
All sums of this kind are over the ordered indices \(a,b\).
The second cycle gives \(V'_t\in X\otimes Z\) by the argument
following \eqref{eq:J}. Using the first cycle we obtain
\[
 \partial_iD''_{tj}-\partial_jD''_{ti}
 =\sum t_{ab}\partial_a(B_b T_{ij}+B_j T_{bi}-B_i T_{bj})=0 .
\]
Consequently \(j\) and the four indices \(I\) of \(Z\) together
give a \(W_5\) factor. Set \(h_{st;k;jI}=(R_s D''_{tj;I})_k\).
The \(V'_t\) term is symmetric in \(k,j\) by \eqref{eq:slice}.
Using \eqref{eq:two} once more gives
\begin{equation}\label{eq:h}
 h_{st;k;jI}-h_{st;j;kI}
 =\sum t_{ab}(R_s(B_kT_{bj;I}-B_jT_{bk;I}))_a
 =(qT_{kj;I})_{st}.
\end{equation}
We claim that \(h\) is symmetric in \(s,t\). In fact the difference
\[
 L_{st;kjI}=h_{st;k;jI}-h_{ts;k;jI}
            =h_{st;k;jI}-h_{ts;j;kI}-(qT_{kj;I})_{st}
\]
is symmetric in \(k,j\) by \eqref{eq:h}, and hence has its six
ordinary indices in \(W_6\). Contract on \(s,k\) and \(t,j\)
against \(d,d'\in D\). The two \(h\) terms on the right vanish
by the definition of \(j(Y_+)\).

To treat the last term we must use the fact that \(T\) is obtained
from a commutator. Define \(\Pi:\cP_5\to F\) and \(\Theta\) by
\[
  \mB(\Pi f,[g])=\Lambda_{\le9}(fg)\quad(g\in\cP_4),\qquad
  \Theta(f,h)=\mB(\Pi f,\Pi h).
\]
Thus \(\Pi(t_i g)=A_i[g]\). Write \(s,t\) also for the quadratic
polynomials they represent, and \(t_I\) for a monomial of degree
four. Since \([st]\) has zero component in \(Z\), we have
\begin{align}
 \lambda_X(qT_{kj;I})_{st}
 &=\mB([st],[A_k,A_j][t_I])\nonumber\\
 &=\Theta(t_k st,t_j t_I)-\Theta(t_j st,t_k t_I).
 \label{eq:Theta}
\end{align}
For \(d=\sum_\nu s_\nu\otimes a_\nu\in D\), the cubic
\(f_d=\sum_\nu s_\nu(a_\nu,\cdot)\) has zero component in \(Y_+\)
by definition and in \(Y\) by \(U\perp W_2\). Thus
\(f_d-l_d\in K_3\) for some \(l_d\in\cP_2\). Moreover
\[
 \Lambda_{\le9}(K_3\cP_6)=0,\qquad \Pi(K_3\cP_2)=0
\]
by \(K_3\cP_1\subset K_4\). In the first term of \eqref{eq:Theta}
the contraction on \(s,k\) allows us to replace \(f_d\) by \(l_d\)
in the first argument. Its degree is now at most four. The two
contractions therefore give
\(\Lambda_{\le9}(l_d f_{d'}t_I)=\Lambda_{\le9}(l_d l_{d'}t_I)\).
In the second term first lower \(f_{d'}\). The result is the same.
This proves the claim by \eqref{eq:product} without a tenth moment.

For fixed \(jI\) we have \(h\in\cD\) in the other positions.
By Proposition~\ref{prop:local}(2) write \(h_{st;k;jI}=
(\mathsf e_k z_{jI})_{st}\), where \(z\in Z\otimes W_5\).
Applying \(\mu_{02}\) to \eqref{eq:h} gives
\(I_k z_{jI}=I_j z_{kI}\). This makes all nine indices symmetric.
The terms with \(b\) cancel in \eqref{eq:h}, so
\[
         qT_{kj;I}=q(E_k H_j-E_j H_k)\partial_I z .
\]
Here \(z\in W_9\), and \(\partial_I\) contracts the indicated
four indices. By injectivity of \(q\), contraction of \(z\) with
the input in \(Z\), multiplied by \(-1/\kappa\), gives \(P_0\)
in \eqref{eq:first}.

\subsection{The second lifting equation}
Suppose \eqref{eq:cycles} holds, and use \(V_t,J_{tj}\) from
\eqref{eq:J}. We have
\[
                 B_iJ_{tj}-B_jJ_{ti}=d_tu_{ij}.
\]
Indeed, substituting \(B_i E_a=B_a E_i+D'_a I_i-D'_i I_a\)
in the first part of \(B_iJ_{tj}-B_jJ_{ti}\) and using the two
cycles gives \(d_tu_{ij}+D'_i I_j V_t-D'_j I_i V_t\).
The last two terms cancel the contribution of \(E_j V_t\)
by \eqref{eq:diamond}.

Put \(g_{ij;k}(s,t)=(R_s B_i J_{tj})_k=J_{tj}(s,i,k)\).
It is symmetric in \(i,k\), and
\[
             g_{ij;k}-g_{ji;k}=\mathsf e_k u_{ij}.
\]
The difference \(L\) under interchange of \(s,t\) is consequently
symmetric also in \(i,j\). The metric and product on \(i,k\)
annihilate \(L\) because \(J_{tj}\in X\). Contraction with \(r\in U\)
gives \(J_{tj}(s,r)-J_{sj}(t,r)=0\) by
Proposition~\ref{prop:local}(3). Thus \(L\in\bigwedge^2U\otimes W_3\).
Contract on \(s,i\) and \(t,k\) against two members of \(D\).
The first kills \(g_{ij;k}(s,t)\) by interchanging \(i,k\),
and the second kills \(g_{ij;k}(t,s)\). By \eqref{eq:product}, \(L=0\).

We can therefore write \(g_{ij;k}=\mathsf e_k z_{ij}\) with
\(z_{ij}\in Z\). It follows that
\[
        z_{ij}-z_{ji}=u_{ij},\qquad \mathsf e_k z_{ij}=\mathsf e_i z_{kj}.
\]
Merging across the pairs gives \(I_k z_{ij}=I_i z_{kj}\).
Thus \(z_{ij}=H_i w_j\) for a tensor \(w_j\in W_5\).
The \(b\) terms cancel once more, giving \(q\Psi_{ki}w_j=0\).
It follows that \(w_j\in S\), and \(u_{ij}=H_iw_j-H_jw_i\)
as required in \eqref{eq:second}.

\section{The last commutator}\label{sec:injectivity}

We prove the injectivity in Theorem~\ref{thm:extension} using the
same two facts that were used to solve the preceding equation.
They are rigidity and the symmetry in three arguments of \(U\).

\begin{lemma}\label{lem:separate}
Let \(a\in qX\otimes P\subset\Sym^2 U\otimes P\). If contraction
against every \(d\in D\) on the first and third factors gives zero,
then \(a=0\).
\end{lemma}
\begin{proof}
For fixed second argument the hypothesis puts the other two slots
in \(D^\perp=j(Y_+)\). Symmetry in the two \(U\) arguments gives
\(a\in\cD\). By Proposition~\ref{prop:local}(2), \(a=\mathsf e z\). But
\(\mu_{02}q=0\), whereas \(\mu_{02}\mathsf e_k z=(800/4617)I_kz\)
by \eqref{eq:eb}. All slices of \(z\) vanish.
\end{proof}

For \(w\in S\) and \(s,t,r\in U\), set
\[
   G(w)(s,t,r)=\sum_{a,b} r_{ab}(q E_aH_b w)_{st}.
\]
We need two properties of this expression.

\begin{lemma}\label{lem:Gs}
The map \(G\) is injective and takes values in \(\Sym^3 U\).
Fixing any argument leaves a member of \(qX\) in the other two.
\end{lemma}
\begin{proof}
Fix an index \(p\). In \eqref{eq:cycles} take
\(u_{ij}=\delta_{jp}H_i w-\delta_{ip}H_j w\).
Both cycles hold since \(I_iH_j\) and \(E_iH_j\) are symmetric
in \(i,j\) on \(S\). The solution in \eqref{eq:J} is
\[
       V_r=\sum_a r_{ap}H_a w,\qquad
       J_{rj}=\delta_{jp}\sum_{a,b}r_{ab}E_aH_b w .
\]
Indeed the term \(\sum r_{ab}I_aH_b w\) vanishes by \(U\perp W_2\),
and the other two terms in \(J_{rj}\) cancel by \(E_aH_j w=E_jH_a w\).
Apply Proposition~\ref{prop:local}(3) with \(j=p\).
This proves symmetry. The assertion about \(qX\) follows at once.

To prove injectivity consider the two free positions of
\[
       F_{ab}=\mathsf e_a H_b w=q E_aH_b w+b'\, I_aH_b w ,
\]
where \(b'\) denotes the map called \(b\) in \eqref{eq:eb}.
This is symmetric in \(a,b\). Its \(U\) component in these two
positions is given by \(G(w)\), since \(I_aH_b w\) has pair type
\(W_2\). We claim that its metric and product contractions are zero.
For the second summand this is clear. For the first use
the definition of \(D^{[1]}_i\) and \eqref{eq:E}. Before projecting to \(X\) we have
\[
 \sum_a D^{[1]}_a H_a w=0,\qquad
 \sum_{a,b} C(e_a,e_b,e_l) D^{[1]}_a H_b w
   =\partial_l\left(\tfrac14\sum_{\nu=1}^4
                           \Omega_{\nu,5}w\right)=\ell H_l w .
\]
The first sum merges the fifth position of \(w\) with each of
the other four. The second equality follows by expanding the two
multiplications defining \(\Omega\), with \(\partial_l\) taken in
position five. Since \(H_l w\in Z\), the last expression projects
to zero in \(X\).

If \(G(w)=0\), the pair \(a,b\) of \(F\) therefore belongs to \(W_2\).
Fix \(t\) in the second \(U\) position. For each \(b\) the \(s,a\)
positions of \(F_{ab}(s,t)\) are in \(j(Y_+)\) by the definition of
\(\mathsf e\). Proposition~\ref{prop:local}(1) now gives \(F=0\).
Injectivity of \(\mathsf e\) gives \(H_b w=0\) for every \(b\).
\end{proof}

\begin{theorem}\label{thm:inject}
The exterior map in \eqref{eq:injective} is injective.
\end{theorem}
\begin{proof}
Let \(w_{ij}=-w_{ji}\in S\) with \(\cyc H_i w_{jk}=0\).
Put \(T_{ij}(s,t,r)=G(w_{ij})(s,t,r)\). Using
\(F_{ab}(w)=\mathsf e_a H_b w=\mathsf e_b H_a w\) and the cycle,
we have
\begin{align*}
 T_{ij}(s,t,r)
   &=\sum_{a,b}r_{ab}(\mathsf e_a H_b w_{ij})_{st}\\
   &=-\sum_{a,b} r_{ab}
       \big(\mathsf e_i H_a w_{jb}+\mathsf e_j H_a w_{bi}\big)_{st}.
\end{align*}
Contract against \(d,d'\in D\) on \(s,i\) and \(t,j\), respectively.
The first summand vanishes under the first contraction, and the
second under the second, by \(\mathsf e Z\subset\cD\).

Fix \(d\) and perform only the first contraction. The remaining
tensor on \(t,r,j\) belongs to \(qX\otimes P\) by Lemma~\ref{lem:Gs}.
It is killed by every \(d'\) on \(t,j\), so Lemma~\ref{lem:separate}
makes it zero. Now fix \(t,j\) and use the same lemma on \(s,r,i\).
It follows that \(T=0\). Lemma~\ref{lem:Gs} gives \(w_{ij}=0\)
for all \(i,j\).
\end{proof}

\subsection{Proof of the main theorem}
\begin{proof}[Proof of Theorem~\ref{thm:main}]
By Propositions~\ref{prop:quotient} and~\ref{prop:nine-short}
we have the moment spaces and operators in
Theorem~\ref{thm:extension}. The two lifting equations follow
from Section~\ref{sec:exterior} and the last injectivity assertion is
Theorem~\ref{thm:inject}. Let \(f\in\cP_4\) be zero on the Ising
vectors. Then \(f\in\cI\) by Lemma~\ref{lem:reduced}. Since
\(\cI\subset (K_4)\), Theorem~\ref{thm:extension} gives \(f\in K_4\).
Consequently
\[
               \lambda_Z(f_4,z)=\mB([f],z)=0\qquad (z\in Z).
\]
This proves \eqref{eq:survive}. By \eqref{eq:dim-free},
\(Z\ne0\). Criterion~\ref{thm:interpolation} gives two commuting
Ising vectors. Proposition~\ref{prop:orb} now implies
\(V\cong\moon\).
\end{proof}

\begin{cor}
There are at least \(47629748230816372335\) Ising vectors in \(V\),
of which at least \(47377503606648784400\) have a commuting partner.
\end{cor}
\begin{proof}
Use Corollary~\ref{cor:number} and Criterion~\ref{thm:interpolation}
with the dimensions of \(F_4\) and \(Z\) from \eqref{eq:eight}.
\end{proof}

\subsection{The module hypothesis}
\begin{cor}\label{cor:regular}
Suppose \(V\) has central charge 24, \(V_1=0\), and \(V\) is
its only irreducible weak module up to isomorphism. Then
\(V\cong\moon\). The same holds if \(V\) is \(C_2\)-cofinite and
is its only irreducible ordinary module.
\end{cor}
\begin{proof}
In either case \(V\) is simple. For the reduction to CFT type,
compare the proof of \cite[Lemma~7.1]{DGL}. For a nonzero lowest
vector \(v\) of negative weight \(n\), the identity
\[
 L(1)L(-1)^jv=j(2n+j-1)L(-1)^{j-1}v
\]
would give a nonzero vector of weight one at \(j=1-n\). Thus there
are no negative weights. If \(L(-1)w=0\) in any weak module, then
\(a_m w=0\) for \(m\ge0\) by descending from large \(m\) using
the translation commutator. The iterate formula then gives
\((a_j b)_{-1}w=a_j b_{-1}w\). Hence \(a\mapsto a_{-1}w\)
is a module map from \(V\). Applying this to \(w\in V_0\) gives
\(V_0=\C\one\), since an endomorphism has an eigenvalue on
\(V_0\) and is scalar by simplicity. In the cofinite case every
irreducible weak module is now ordinary by
\cite[Corollary 5.7]{ABD}.

Let \(w\) be a vector of any weak module \(M\). On
\(M\otimes\C[t,t^{-1}]\) let \(a_j\) act as
\(a_j\otimes t^{\wt a-j-1}\) for homogeneous \(a\). This is a weak
module by equality of shifts in the mode identities. The cyclic
submodule \(N\) generated by \(w\otimes1\) is graded by powers of
\(t\) and has at most countable dimension, by taking words in modes
of a countable homogeneous basis. The operator
\(D=L(0)-t\,d/dt\) preserves \(N\) and commutes with all modes.
For each \(\lambda\) outside the weights of \(V\) we have
\(N=(D-\lambda)N\). Otherwise the nonzero cyclic quotient has a
simple quotient in which the generator is an \(L(0)\)-eigenvector
of weight \(\lambda\), impossible. A maximal proper submodule exists
since a chain of proper submodules omits the generator.

Choose \(w_\lambda\in N\) with
\((D-\lambda)w_\lambda=w\otimes1\). A finite dependence among this
uncountable family, multiplied by the product of the corresponding
\(D-\lambda\), gives a nonzero polynomial killing \(w\otimes1\).
It is nonzero by evaluation at a parameter with nonzero coefficient.
Thus \(L(0)\) is locally finite on \(M\).

Generalized eigenspaces now form an algebraic direct sum and pass
exactly to quotients, by decomposing any lift. Every eigenvalue is
a weight of \(V\) by taking a simple quotient of the module generated
by an eigenvector. In particular \(L(-1)\) kills the generalized
zero space, which therefore generates a sum of copies of \(V\).
The quotient by this sum has no generalized zero space. If nonzero
it would have a nonzero cyclic submodule with simple quotient \(V\),
a contradiction. Thus every weak module is a sum of simple ordinary
modules and hence is semisimple. By \cite[Theorem 4.5]{ABD}, \(V\)
is rational and \(C_2\)-cofinite. Its contragredient is simple,
so is isomorphic to \(V\). Apply Theorem~\ref{thm:main}.
\end{proof}

\section{Verification of the finite calculations}\label{sec:verify}

Two examples illustrate how we use rank computations to prove linear
independence and to deduce identities from known relations.

In Proposition~\ref{prop:A}, the Gram matrix of the \(146\) diagrams
is nonsingular modulo \(p_0=10^9+7\), hence also over \(\Q\).
The diagrams therefore define linearly independent operators in
each realization of \(\cA_4\).

In Lemma~\ref{calc:skew}, the relations among the \(33\) coefficients
have rank \(28\) for \(h=3\) and \(18\) for \(h=6\). In each case,
adjoining the coefficient row of the right-hand side of
\eqref{eq:btest} leaves the rank unchanged. This row is therefore
a linear combination of the given rows, so the stated relations
alone imply the required vanishing.

All finite calculations use exact arithmetic. The code constructs the
matrices from the definitions and constants in the paper and verifies
each reconstructed solution by substitution into the original system
over \(\Q\). For a kernel computation, a nonzero minor modulo a
prime gives a lower bound on the rank. Independent kernel vectors
verified over \(\Q\) give the matching upper bound.

The ancillary files include the Python source and
a guide to the calculations by section. In the \code{anc} directory,
run \code{python -B verify.py} with NumPy installed and assertions
enabled. We tested the calculations with Python~3.12.14 and
NumPy~2.3.5.
\bigskip

\noindent
\textbf{Declaration of AI use.}
OpenAI’s ChatGPT is used as an auxiliary tool for mathematical discussions, editorial revision and checks of references.

\end{document}